%% file: Error_of_KCV__v1.6_.tex
\documentclass[11pt,preprint]{imsart}

\usepackage{amsthm,amssymb,amsmath,amsfonts,textcomp} 
\usepackage[normalem]{ulem} 
\usepackage{graphicx,caption,subcaption,stfloats,tikz,epstopdf} 
\graphicspath{{fig/}}

\usepackage{array,enumerate,url,verbatim,xcolor,bbm,bm}

\RequirePackage[round,colon,authoryear]{natbib}
\RequirePackage[colorlinks,citecolor=blue,urlcolor=blue]{hyperref}
\usepackage{color,fancyvrb,mathtools, undertilde}
\newtheorem{theorem}{Theorem}[section]
\newtheorem*{theorem*}{Theorem}

\newtheorem{lemma}{Lemma}
\newtheorem*{lemma*}{Lemma}

\newtheorem{corollary}[theorem]{Corollary}
\newtheorem{remark}{Remark}[section]
\newtheorem{example}{Example}[section]

\newtheorem{assumptionA}{Assumption}

\newtheorem{assumptionB}{Assumption}

\input{custom_symbols}

\begin{document}

\begin{frontmatter}

\title{A Stability Theory of Cross-Validation: Bias and Variance in High Dimensions}

\maketitle


\runtitle{A Stability Theory of CV: Bias and Bariance in HD}
\runauthor{Zou \MakeLowercase{\textit{et al.}}}

\begin{aug}
    \author{\fnms{Haolin} \snm{Zou,}\thanksref{m1,m2}}
    \author{\fnms{Kamiar} \snm{Rahnama Rad,}\thanksref{m3}}
    \and
    \author{\fnms{Arian} 
        \snm{Maleki}\thanksref{m2}}
    \affiliation{
        Department of Statistics, Columbia University\thanksmark{a1}
    }
\address{\thanksmark{m1}
    Chinese University of Hong Kong\\
        \thanksmark{m2}Columbia University\\
        \thanksmark{m3}
        Baruch College, City University of New York
        }
\end{aug}

\begin{abstract}

Cross-validation estimates prediction risk using models trained on subsets of the available observations. In the proportional high dimensional regime, where both the number of observations $n$ and dimension of parameter $p$ grow to infinity with $\gamma_n=n/p\to\gamma\in(0,\infty)$, the resulting discrepancy in training sample size can substantially affect its accuracy as an estimator of the prediction risk of the full-data fit. We develop a general, non-asymptotic stability framework that characterizes the bias and variance of $k$-fold cross-validation through two distinct notions of observation-deletion stability: prediction-risk stability and centered prediction-loss stability. In the proportional high dimensional regime, for a broad class of smooth, strongly convex regularized empirical risk minimizers, we show that the bias and estimation error variance of $k$-fold cross-validation is $\tO(k^{-1})$ and $\tO(n^{-1})$ respectively, yielding a mean squared error of $\tO(k^{-2}+n^{-1})$, where $\tO$ suppresses logarithmic factors. Matching lower bounds for high-dimensional ridge regression demonstrate the sharpness of these polynomial rates. The analysis exploits directional Hessian stability to characterize prediction-risk perturbations despite non-vanishing parameter perturbations, and the requisite conditions are verified for a class of generalized linear models. Unlike in classical fixed-dimensional settings, choosing a dimension-independent $k$ in high dimensions can therefore lead to inconsistent risk estimation even when its estimation-error variance vanishes. Up to logarithmic factors, $\sqrt n$ is the critical polynomial scale of $k$ for attaining the worst-case $n^{-1}$ mean squared error rate. These results clarify the impact of the number of folds in the accuracy of $k$-fold cross validation in high-dimensional settings.
\end{abstract}

\end{frontmatter}

\section{Introduction}
\subsection{Problem Formulation and Main Contributions}\label{sec:prblm-state}

Cross-validation estimates prediction risk by evaluating fitted models on observations excluded from training \citep{stone1974,arlot10survey_CV}. In $k$-fold cross-validation, each model is trained on a fraction $1-1/k$ of the available observations, whereas the final model is typically fitted to the full sample. In practice, a small, fixed number of $k$, such as 5 or 10, is commonly used to balance statistical accuracy and computational cost. When the number of parameters is comparable to the sample size, however, the difference in training size can have a persistent effect on prediction risk. 

This raises the central questions of this paper: how accurately does $k$-fold cross-validation estimate the risk of the full-data fit in high dimensions? How do its bias and variance depend on the number of observations, the parameter vector dimension, and the number of folds? What properties of a learning algorithm determine these rates?

Let $\cD=\{\bz_i\}_{i=1}^n$ consist of independent and identically distributed observations. Let $\hb=\hb(\cD)\in\RR^p$ be a fitted estimator on all observations, and let $\hb_{/I}$ be that fitted on observations whose indices are not in $I\subset [n]$. The $k$-fold cross-validation method partitions the sample into $k$ equally sized folds $I_1,\ldots,I_k$, with $n=km$,
and compute
\[
    \CV^{(k)}:=\frac1n\sum_{i=1}^k\sum_{j\in I_i}
    \phi(\bz_j,\hb_{/I_i}).\label{eq: kcv}\numberthis.
\]
Note that the partition should be deterministic or independent of the observations. 
The case $k=n$ is leave-one-out cross-validation (LOOCV). The target of the risk estimation is the (conditional) prediction risk of the full-data estimator $\hb$:
\begin{equation}\label{eq:OO}
    \OO := \EE\!\left[\phi(\bz_0,\hb)\mid\cD\right],
\end{equation}
where $\bz_0$ is a test observation independent of $\cD$, and $\phi$ is a test loss function. 

Our objective is to characterize the mean and variance of $\CV^{(k)}-\OO$ in the following decomposition:
\[
    \EE[\CV-\OO]^2 = [\EE(\CV-\OO)]^2 + \var(\CV-\OO).
\]
In the rest of the paper, we refer to the left hand side as the mean squared error. We refer to the first term in the right hand side as the bias, and the second term as the estimation-error variance, or variance for short. Note that, since $\OO$ depends on the data and thus random, $\var(\CV-\OO)$ does not equal $\var(\OO)$ in general. Our focus is the former in this paper.

We consider the proportional high-dimensional asymptotic setting (PHAS), in which $n,p\to\infty$ with $p/n\to\gamma\in(0,\infty)$. Removing a fold changes the aspect ratio from approximately $\gamma$ to $\gamma/(1-1/k)$. For fixed $k$, this difference persists as the sample size increases. Since high-dimensional prediction risk can depend on the aspect ratio \citep{dobriban2018high}, the foldwise fits can have systematically different risks from the full-data fit. This mechanism raises the possibility that cross-validation becomes increasingly concentrated without approaching the risk it is intended to estimate.

Our main contributions are threefold.
First, we develop a general, non-asymptotic framework that relates the bias and variance of \(k\)-fold cross-validation to three quantities: prediction-error variability, risk stability, and centered prediction-error stability. The resulting bounds are independent of the dimensionality, model structure, and asymptotic regime.

Second, we characterize these stability quantities for smooth, strongly convex regularized empirical risk minimizers in proportional high dimensions. Our analysis establishes a bias of \(\tO(k^{-1})\) and estimation-error variance of \(\tO(n^{-1})\), yielding a mean squared error of \(\tO(k^{-2}+n^{-1})\). Matching lower bounds for ridge regression demonstrate the sharpness of these rates up to logarithmic factors. Consequently, fixed-fold cross-validation can be inconsistent, while \(k\asymp\sqrt n\) suffices to attain the worst-case polynomial MSE rate.

Third, we verify the required stability conditions for a broad class of generalized linear models. A key technical ingredient is directional Hessian stability, which exploits the structure of observation-deletion perturbations to obtain sharper bounds than those provided by conventional Hessian Lipschitz conditions.

\subsection{Related Work}

Classical analyses of cross-validation quantify its bias, variability, and usefulness for statistical inference; see \citet{arlot10survey_CV} for a survey. Under classical regularity conditions, \citet{burman88} derived bias and variance expansions for $k$-fold cross-validation, with bias of order $(nk)^{-1}$ and variance of order $n^{-1}$, and proposed a bias correction. A separate literature studies the estimation of cross-validation variability: \citet{nadeau2003mljinference} examined variance estimation and the effects of dependence, while \citet{bengio2003no} established the nonexistence of a distribution-free unbiased variance estimator based on a single $k$-fold procedure. Here it is essential to distinguish $\var(\CV^{(k)})$ from $\var(\CV^{(k)}-\OO)$, since the conditional prediction risk $\OO$ is itself random. Our focus is the latter quantity, which enters the mean squared error (MSE) for estimating the risk of the full-data fit.

Algorithmic stability provides a framework for controlling the dependence induced by overlapping training samples. \citet{austern2020asymptotics} and \citet{bayle2020cross} established asymptotic normality results for cross-validation under stability conditions, supporting inference for prediction risk. Notably, the stability condition in \citet{bayle2020cross} is closely related to the centered prediction error stability \eqref{eq: ES} in our paper. These abstract conditions motivate the further task of verifying stability and deriving explicit rates for particular estimator classes.  \citet{bates2024cross} studies the estimand of $\CV^{(k)}$ for high dimensional linear regression. It concludes that cross validation tracks the average prediction risk $\EE\OO$ better than the data-specific risk $\OO$. Closely related to the bias question studied here, \citet{aghbalou23bias} showed that ordinary $k$-fold cross-validation need not consistently estimate generalization risk under general stability assumptions and proposed a debiased alternative. Our paper confirms the inconsistency and provides rate-sharp characterization for the bias and variance in high dimensions.


In proportional high dimensions, \citet{patil2021uniform} established uniform convergence results for LOOCV and generalized cross-validation (GCV) in high-dimensional ridge regression, while \citet{patil2022} studied related prediction-risk quantities. \citet{patil5failures} investigated GCV and LOOCV for least-squares estimators obtained by early-stopped gradient descent. Beyond ridge regression, \citet{rad2020error} analyzed LOOCV accuracy for smooth regularized empirical risk minimizers, and \citet{zou2025consistency} established uniform consistency results allowing more general regularizers and convex constraints. Our focus on fold deletion makes the dependence on $k$ explicit and connects fixed-fold procedures with LOOCV for the smooth, strongly convex estimator class considered here.

Computationally efficient approximations to cross-validation reduce the cost of repeated fitting \citep{beirami2017optimal,rad2018scalable,xu2021consistent,stephenson2020approximate,bellec2023out,auddy2024alo,luo2023iterative,nobel2024randalo}. These methods address a complementary issue to the statistical accuracy of ordinary $k$-fold cross-validation studied here. Our risk-estimation objective also differs from consistency of model selection or the performance of a data-dependent choice of regularization parameter. In particular, \citet{shao93linear} showed that accurate risk estimation and consistent identification of the correct model are distinct goals.


The remainder of the paper is organized as follows. Section \ref{sec: master thm} develops the general stability framework. Section \ref{sec: rerm} establishes the bias and variance bounds in high dimensions, demonstrates their sharpness, and discusses their implications for the choice of the number of folds. Section \ref{sec: glm} verifies the theoretical assumptions for a broad class of generalized linear models. Section \ref{sec: numerical} presents numerical experiments and investigates whether the predicted rates extend beyond strongly convex estimators. Finally, Section \ref{sec: conclusion} concludes with a discussion of limitations and future directions. Technical proofs are deferred to the appendices.

\subsection{Notations}
We adopt the following notational conventions throughout the rest of the paper. We use $[n]:=\{1,2,...,n\}$ for any positive integer $n$. We write $\cD=\{\bz_i: i\in [n]\}$ as the full dataset, and $\cD_{/I} = \{\bz_i: i\notin I\}$. In addition to $\hb$ and $\hb_{/I}$, we also define $\hb_{S}$ be the  estimator trained only on data points $\{\bz_i:  j\in S\}$ using the same learning rule as $\hb$. In particular, $\hb_{i:j} := \hb_{\{i,i+1,...,j\}}$.

For a random variable $Z$, we use $\|Z\|_{L_q}:=(\EE|Z|^q)^{\frac1q}$. For a function of the dataset $\cD$, we use $\EE_j$ and $\var_j$ for the conditional expectation and variance over the randomness of the $j^{\rm th}$ observation $\bz_j$. We also use the following shorthand notations:
\begin{align*}
    \phi_j(\bbeta) := \phi(\bz_j, \bbeta), \quad \ell_j(\bbeta) := \ell(\bz_j, \bbeta),\quad
    R(\bbeta) := \EE_0 \phi_0(\bbeta).
\end{align*}

We use standard asymptotic notation throughout. In addition, $\tO(\cdot)$ suppresses polylogarithmic factors, and $X_n=O_{L_q}(1)$ iff $\|X_n\|_{L_q}=O(1)$.

\section{A General Stability Framework for Cross-Validation}\label{sec: master thm}

We first develop a general framework for studying $\CV$ as an estimator of $\OO$. The framework applies to an arbitrary permutation-invariant learning rule $\hb(\cD)$ and does not require an empirical risk minimization formulation, a parametric model, or a particular dimensional scaling. Its central feature is the separation of two distinct effects of observation deletion: the perturbation of the expected prediction risk, and the perturbation of the centered prediction loss. We show that these two stability quantities, together with the variability of individual prediction losses, determine the bias and variance of the cross-validation estimation error through explicit non-asymptotic bounds.

\subsection{Error Decomposition and Stability Conditions}
To start with, the following decomposition lies in the center of our analysis. Write 
\[
    R(\bbeta) := \EE \phi_0(\bbeta),\quad  g_i(\bbeta):= \phi_i(\bbeta) - R(\bbeta)\label{eq: conditional risk}\numberthis,
\]
and we have
\[
\underbrace{\mathrm{CV}^{(k)}-\mathrm{OO}}_{\text{Risk-estimation error}}
=\underbrace{V_1}_{\text{Validation fluctuation}}
+\underbrace{V_2}_{\text{Training-size discrepancy}},\label{eq: CV-OO decomposition}\numberthis
\]
where
\begin{align*}
    V_1 &:= \frac1n \sum_{i=1}^k \sum_{j\in I_i} \left(\phi_j(\hb_{/I_i}) - R(\hb_{/I_i})\right),\\
    V_2 &:= \frac1k \sum_{i=1}^k \left( R(\hb_{/I_i}) - R(\hb)) \right).
\end{align*}

The term $V_1$ captures the divergence between the fold-wise prediction loss $\phi_j(\hb_{/I_i})$ and its conditional center $R(\hb_{/I_i}) = \EE_0 \phi_0(\hb_{/I_i})$, whereas $V_2$ captures the discrepancy caused by replacing the full-model fit $\hb$ by its leave-out variant $\hb_{/I_i}$ for cross-validation. We capture the bias and variance properties of $V_1$ and $V_2$ through the following conditions. For a fixed pair $(n,p)$, let $\hb_{S}$ be the fitted parameter trained on the subset of data point indexed by $S\subset [n]$. 

Define the following upper bounds $C_0, a_n, b_n$:
\begin{enumerate}
    \item (Prediction-error variability):
    \[
        \EE\var_0(\phi_0(\hb_{S}))\leq C_0, \quad \forall S\subset [n], |S|\geq \lfloor\frac{n}{2}\rfloor.\label{eq: CV}\numberthis
    \]
    \item (Risk Stability)
    \[
        \norm{R(\hb_{S}) - R(\hb_{S\backslash \{i\}})}_{L_2} \leq a_n,\quad \forall i\in S\subset [n], |S|\geq \lfloor\frac{n}{2}\rfloor.\label{eq: RS}\numberthis
    \]
    \item (Centered prediction- error stability)
    \[
        \norm{\phi_0(\hb_{S}) - R(\hb_{S}) - \left( \phi_0(\hb_{S\backslash \{i\}}) - R(\hb_{S\backslash \{i\}}) \right)}_{L_2} \leq b_n, \forall i\in S\subset [n], |S|\geq \lfloor\frac{n}{2}\rfloor.
        \label{eq: ES}\numberthis
    \]
The three bounds above constitute the main components of the bias and variance of $\CV^{(k)}$.
\end{enumerate}

\subsection{Master Theorem and its Implications}

The following theorem connects the bias and variance of the $k$-fold cross-validation to the three bounds in \eqref{eq: CV}, \eqref{eq: RS} and \eqref{eq: ES}.

\begin{theorem}[A non-asymptotic stability bound for cross-validation]\label{thm: master-stability}
    With the upper bounds $C_0$, $a_n$ and $b_n$ defined above, we have
    \[
        \EE V_1 =0,\quad \var(V_1)\leq \frac{C_0}{n} + (1-\frac1k)b_n^2,
    \]
    and 
    \[
        |\EE V_2|\leq  ma_n, \quad \var(V_2) \leq 2n a_n^2 (2-\frac1k)^2.
    \]
\end{theorem}
We postpone the proof to Section \ref{ssec: proof: thm: master}
The bias, variance and MSE of $\CV^{(k)}$ against $\OO$ is then a direct application of Theorem \ref{thm: master-stability}:
\begin{corollary}\label{col: master-bias, variance, MSE}
    With the bounds in \eqref{eq: CV}, \eqref{eq: RS} and \eqref{eq: ES}, we have
    \begin{align*}
        bias &= |\EE [\CV^{(k)} - \OO]|\leq m a_n\\
        variance &= \var(\CV^{(k)} - \OO) \leq \frac{2C_0}{n} + 4na_n^2(2-\frac1k)^2  +2(1-\frac1k)b_n^2\\
        MSE&= \EE [\CV^{(k)} - \OO]^2 \leq \frac{2C_0}{n} + [4n(2-\frac1k)^2 + m^2]a_n^2 + 2(1-\frac1k)b_n^2.
    \end{align*}
    In particular,
    \[
        variance\leq \frac{2C_0}{n} + 16na_n^2 + 2b_n^2,\quad MSE \leq \frac{2C_0}{n} + (16n+m^2)a_n^2 + 2b_n^2.
    \]
\end{corollary}

Theorem \ref{thm: master-stability} reveals two distinct mechanisms through which observation deletion affects cross-validation accuracy. The risk stability quantity $a_n$ controls the accumulation of training-size bias: deleting a fold of size $m$ introduces a bias of at most $ma_n$. Its contribution to the estimation-error variance, by contrast, is of order $na_n^2$.

The centered prediction-loss stability quantity $b_n$ governs the dependence among validation losses associated with different folds. Although the corresponding fitted predictors share a substantial fraction of their training observations, conditional centering eliminates the first-order covariance contributions. The remaining covariance is controlled by the product of two single-observation perturbations, resulting in a contribution of order $b_n^2$ rather than $b_n$.

Consequently, the stability scales $a_n=O(n^{-1})$ and $b_n=O(n^{-1/2})$ are sufficient to preserve an $O(n^{-1})$ estimation-error variance, while the training-size bias remains of order at most $k^{-1}$. The following sections demonstrate that these distinct stability scales arise naturally in proportional high-dimensional estimation.

\subsection{Proof of the Master Theorem }\label{ssec: proof: thm: master}
\paragraph{Centering of $V_1$.}
    It is obvious that $\EE V_1=0$ since the summands in $V_1$ are centered:
    \[
        \EE[\phi_j(\hb_{/I_i}) - R(\hb_{/I_i})] = \EE \EE_j\phi_j(\hb_{/I_i}) - \EE \EE_j \phi_j(\hb_{/I_i})=0.
    \]
\paragraph{Training-size bias accumulation in $V_2$.}
    By telescoping:
    \begin{align*}
        |\EE V_2| &= \left|\EE [R(\hb_{/I_1}) - R(\hb)]\right|\\
        &= \left|\sum_{j=1}^m \EE [R(\hb_{j+1:n}) - R(\hb_{j:n})]\right|\\
        &\leq \sum_{j=1}^m \norm{R(\hb_{j+1:n}) - R(\hb_{j:n})}_{L_2}\\
        &\leq m a_n.
    \end{align*}
    The last step follows from the risk stability bound \eqref{eq: RS}.
\paragraph{Variance of $V_1$.}    
    Write 
    \[
    g_j(\bbeta):=\phi_j(\bbeta) - R(\bbeta)
    \]
    to be the centered prediction risk. 
    Since $V_1$ is centered, its variance equals its second moment:
    \begin{align*}
        \var(V_1) &= \EE V_1^2 \\
        &= \EE \left[ \frac1n \sum_{i=1}^k \sum_{j\in I_i} g_j(\hb_{/I_i}) \right]^2\\
        &= \frac{1}{n^2} \left( \sum_{i=1}^n \sum_{j\in I_i}\EE g_j^2(\hb_{/I_i}) + \sum_{i=1}^k \sum_{j,j'\in I_i} \EE g_{j}(\hb_{/I_i})g_{j'}(\hb_{/I_i}) + \sum_{i\neq i'}\sum_{j\in I_i,j'\in I_{i'}} \EE g_{j}(\hb_{/I_i})g_{j'}(\hb_{/I_{i'}})\right)\\
        &= \frac1n \EE g_1^2(\hb_{/I_1}) + \frac{m-1}{n}\EE g_1(\hb_{/I_1})g_2(\hb_{/I_1}) + \frac{k-1}{k} \EE g_1(\hb_{/I_1}) g_{m+1}(\hb_{/I_2}).
    \end{align*}
    For notational brevity, write $G_j:=g_j(\hb_{/I_i})$ (here $i$ refer to the index of the leave-out fold that observation $j$ belongs to), then
    \[
        \var(V_1)\leq \frac1n \EE G_1^2 + \frac{m-1}{n} \EE G_1G_2 + (1-\frac1k)\EE G_1G_{m+1}.
    \]
    By definition of $g_1$, variance bound \eqref{eq: CV} and symmetry, we have
    \[
        \EE G_1^2 =\EE\var_0(\phi_0(\hb_{/I_1})) \leq C_0.
    \]
    When $m=1$, within-fold covariance do not exist and $\EE G_1G_2$ belongs to the third term (cross-fold covariance). For $m\geq 2$, by conditional independence, 
    \begin{align*}
        \EE G_1G_2 &= \EE \EE_2[ (\phi_1(\hb_{/I_1}) - R(\hb_{/I_1}))(\phi_2(\hb_{/I_1}) - R(\hb_{/I_1})) ]\\
        &= \EE \left[(\phi_1(\hb_{/I_1}) - R(\hb_{/I_1})) \EE_2[ \phi_2(\hb_{/I_1}) - R(\hb_{/I_1}) ]\right]\\
        &=0.
    \end{align*}
    Next we bound $\EE G_1G_{m+1}$. Write $G_1^{(m+1)}:=g_1(\hb_{/I_1\cup\{m+1\}})$ and similarly define $G_{m+1}^{(1)}$. The goal is to peel off mutually independent parts: we claim that
    \[
        \EE G_1G_{m+1} = \EE (G_1 - G_1^{(m+1)})(G_{m+1} - G_{m+1}^{(1)}).
    \]
    Indeed, 
    \begin{align*}
        \EE G_1 G_{m+1}^{(1)} = \EE \EE_1 G_1G_{m+1}^{(1)} =  \EE [G_{m+1}^{(1)} \EE_1 G_1 ]=0,
    \end{align*}
    and likewise $\EE G_1^{(m+1)}G_{m+1} = \EE G_1^{(m+1)}G_{m+1}^{(1)}=0 $.
    We can then use Cauchy-Schwartz and the prediction error stability \eqref{eq: ES} to bound $\EE (G_1 - G_1^{(m+1)})(G_{m+1} - G_{m+1}^{(1)}) $:
    \begin{align*}
        \EE (G_1 - G_1^{(m+1)})(G_{m+1} - G_{m+1}^{(1)})
        &\leq \norm{G_1 - G_1^{(m+1)}}_{L_2} \norm{G_{m+1} - G_{m+1}^{(1)}}_{L_2}\\
        &\leq b_n^2.
    \end{align*}
    We then conclude that
    \[
        \var(V_1) \leq \frac{C_0}{n}+(1-\frac1k)b_n^2.
    \]
\paragraph{Variance of $V_2$.}
    We use Efron-Stein inequality (Lemma \ref{lem: efron-stein}) to bound $\var(V_2)$. For $i\in[n]$, write $\hb^{(i)}, \hb_{/I_j}^{(i)},V_2^{(i)}$ as obtained by the same formulas as $\hb,\hb_{/I_j}$ and $V_2$ except the $i^{\rm th} $ observation $\bz_i$ is replaced by an i.i.d. copy $\bz_i'$. We then have
    \begin{align*}
        \var(V_2) &\leq \frac12 \sum_{i=1}^n \EE [V_2 - V_2^{(i)}]^2\\
        &= \frac{n}{2} \EE [V_2 - V_2^{(1)}]^2\\
        &= \frac{n}{2} \EE \left[ -(R(\hb) - R(\hb^{(1)})) + \frac{1}{k}\sum_{i=2}^k [R(\hb_{/I_i}) - R(\hb_{/I_i}^{(1)})] \right]^2\\
        &\leq \frac{n}{2} \left(\norm{R(\hb) - R(\hb^{(1)})}_{L_2} + (1-\frac1k)\norm{R(\hb_{/I_i}) - R(\hb_{/I_i}^{(1)})}_{L_2}  \right)^2.
    \end{align*}
    The last step uses the arithmetic mean–quadratic mean inequality: $\frac1k \sum_{i=1}^k a_i \leq \sqrt{\frac1k \sum_{i=1}^k a_i^2}$ as well as the triangle inequality. The Risk stability bound \eqref{eq: RS} can then be used to bound the two terms (for simplicity we only show the first term; the second can be bounded in the same manner):
    \[
        \norm{R(\hb) - R(\hb^{(1)})}_{L_2} \leq \norm{R(\hb) - R(\hb_{/1})}_{L_2} + \norm{R(\hb^{(1)}) - R(\hb_{/1})}_{L_2}\leq 2a_n.
    \]
    We then conclude that
    \[
        \var(V_2) \leq 2n a_n^2 (2-\frac1k)^2. \qedhere
    \]
    
The general framework reduces the analysis of cross-validation accuracy to the characterization of single-observation stability. In the following section, we establish the requisite stability rates for regularized empirical risk minimizers in proportional high dimensions.

\section{Bias and Variance of CV estimation error  in high dimensions}\label{sec: rerm}

In this subsection, we provide explicit expressions for the bounds in \eqref{eq: CV}, \eqref{eq: RS} and \eqref{eq: ES} for regularized empirical risk minimization (r-ERM) under proportional high dimensional regime. Consider a sequence of problem instances with sample sizes $n=1,2,3...$, and in each problem, $\bz_i$'s are assumed to have dimension $p = p_n$ that grows proportionally with $n$, that is, $\gamma_n:=p_n/n \to \gamma>0 (n\to\infty)$. The quantity $\gamma$ is often called the \textit{aspect ratio}. 

We study the regularized empirical risk minimization (r-ERM):
\[
    \hb = \hb(\cD)= \underset{\bbeta\in\RR^p}{\argmin}
    \left\{\sum_{j=1}^n\ell(\bz_j,\bbeta)+\lambda r(\bbeta)\right\},
    \numberthis \label{eq: rerm}
\]
and similarly define $\hb_{/I} = \hb(\cD_{/I})$ to be the same estimator fitted without observations whose indices are in $I\subset[n]$.

\subsection{Assumptions}
Below are the assumptions we make, which are then followed by detailed discussions on their validity. In Section \ref{sec: glm},  we show that the main assumptions (Assumptions \ref{assum: smoothness} - \ref{assum: hessian}) are also satisfied by much more generic problem classes, such as the generalized linear models (GLM).

Throughout this section, the objective function is formulated as a sum of observation-wise losses rather than their average. This normalization is particularly convenient in proportional high dimensions, where feature vectors typically have covariance matrices with spectral norm of order $n^{-1}$ and Euclidean norms of constant order. Under this scaling, the objective Hessian $\bH=\nabla^2 L_n$ can have eigenvalues of constant order, while the expected risk Hessian $\nabla^2 R$ has spectral norm of order $n^{-1}$. Deleting a single observation may therefore produce a parameter perturbation of constant Euclidean magnitude, even though its effect on prediction risk vanishes. The following assumptions formalize the geometric and moment conditions needed to characterize these two scales.

\begin{assumptionA}[Smoothness]\label{assum: smoothness}
The loss function $\ell$, regularizer $r$ and the test function $\phi$ have continuous second derivative. All expectations and derivatives regarding these functions are exchangeable. \footnote{A convenient condition for the exchangeability is to assume that, for all compact subset $B\subset \RR^p$, 
\[
\EE_0\sup_{\bbeta\in B}
\left(
|\phi_0(\bbeta)|
+|\nabla\phi_0(\bbeta)|2
+\|\nabla^2\phi_0(\bbeta)\|{\mathrm{op}}
\right)<\infty.
\]
}
\end{assumptionA}

\begin{assumptionA}[Strong convexity]\label{assum: cvx}
    The objective function $L_n$ and all leave-fold-out objectives $L_{n} - \sum_{j\in S}\ell_j, \forall S \subset [n], |S|\leq \frac{n}{2}+1,$ are $\nu$-strongly convex. 
\end{assumptionA}

\begin{assumptionA}[Test function regularity]\label{assum: phi}
    $\exists$ constants $C_R, C_{\phi_1},C_{\phi_2}>0$ such that $\forall t\in[0,1], j\leq \lceil\frac{n}{2}\rceil+1, $, $\bxi_{j}(t):=t\hb_{j:n}+(1-t)\hb_{j+1:n}$, the following hold:
    
    \begin{itemize}
        \item[A3-1] $\|\|\EE_0\nabla^2 \phi_0(\bxi_{j}(t))\|_{\rm op}\|_{L_4}\leq \frac{C_R^2}{n}$.
        \item[A3-2] $\|\|\EE_0 \nabla\phi_0(\bxi_j(t))\nabla\phi_0(\bxi_j(t))^\top\|_{\rm op}\|_{L_2}\leq \frac{C_{\phi1}^2}{n}$
        \item[A3-3] $\EE\var_0(\phi_0(\hb_{j:n}))\leq C_0$.
    \end{itemize}
\end{assumptionA}

\begin{assumptionA}[Regularity on the loss function]\label{assum: ell}
    $\exists$ constants $C_{\ell_1},C_{\ell_2}>0$ such that $j\leq  \lceil\frac{n}{2}\rceil+1$, the following hold:
    \begin{itemize}
        \item[A4-1] $\forall q\leq 2, \norm{\|\EE_j\nabla\ell_j(\hb_{j:n})\nabla\ell_j(\hb_{j:n})^\top\|_{\rm op}}_{L_q}\leq \frac{C_{\ell 1}^2}{n}$,
        \item[A4-2] $ \norm{\|\nabla\ell_j(\hb_{j:n})\|_2}_{L_8}\leq C_{\ell 2}$.
    \end{itemize}
\end{assumptionA}

Write
\[
    \bdelta_j = \hb_{j+1:n} - \hb_{j:n}, \quad \bH_{j:n}(\bbeta) = \nabla^2 \left(\sum_{i=j}^n\ell_i(\bbeta) + \lambda r(\bbeta)\right).
\]
\begin{assumptionA}[Hessian directional stability]\label{assum: hessian}
    Let $\bDelta_{H,j}(t):=\bH_{j+1:n}(\hb_{j:n}+t\bdelta_j) - \bH_{j+1:n}(\hb_{j+1:n})$, and $\tbdelta_j = \bH_{j+1:n}(\hb_{j+1:n})^{-1}\nabla \ell_j(\hb_{j:n})$. Then $\forall t\in[0,1], j\leq  \lceil\frac{n}{2}\rceil+1$,
    \[
        \norm{\|\bDelta_{H,j}(t)\tbdelta_j\|_2}_{L_4}\leq \frac{C_H}{\sqrt{n}}\polylog(n).\numberthis\label{eq: hessian directional stability}
    \]
\end{assumptionA}

Assumption \ref{assum: smoothness} is conventional.
The strong convexity assumption \ref{assum: cvx} is key to bounding the leave-one-out stability $\|\hb_{j:n} - \hb_{j+1:n}\|$. See Lemma \ref{lem: loo param stability} for more details. Note that Assumption \ref{assum: cvx} is trivially satisfied if a small $\ell_2$ penalty is added, for example, the ridge regression (Example \ref{ex: ridge}).
Assumption \ref{assum: ell}-1 assumes the same scaling of the conditional covariance matrix of $\nabla \ell$ to that of of $\nabla\phi$ in Assumption \ref{assum: phi}, despite of the difference that $\ell$ is used to measure in-sample loss, such as $\ell_1(\hb)$ (because $\hb$ is trained with $\bz_1$), but $\phi$ is used to measure out-of-sample loss, such as $\ell_0(\hb)$ where $\hb$ is independent from $\bz_0$. 

Assumption \ref{assum: hessian} captures a geometric property of observation-deletion perturbations that is not adequately described by ordinary Hessian Lipschitz conditions. In proportional high dimensions, deleting a single observation can induce a parameter perturbation whose Euclidean norm does not vanish. Consequently, controlling Hessian variation solely through the distance between parameter vectors may yield bounds that are too crude for prediction-risk analysis.

Rather than requiring the entire Hessian perturbation to be small in operator norm, Assumption \ref{assum: hessian} controls its action on the Newton direction associated with the deleted observation. This directional control exploits the high-dimensional geometry of the deletion perturbation and enables an approximate decoupling between the Hessian and the deleted observation. Section \ref{ssec: proof sketch}  explains how this property leads to the sharper risk stability rate, and Section \ref{sec: glm} verifies it for generalized linear models under explicit distributional and regularity conditions.


\subsection{Bias, Variance and MSE}

With Assumption group A, we are now ready to present our results for convex r-ERM:

\begin{theorem}[Stability of high dimensional r-ERM]\label{thm: main}
Under Assumption Group A, the upper bounds in \eqref{eq: CV}, \eqref{eq: RS} and \eqref{eq: ES} adopt the following forms. For all $i\in S\subset[n]$ with $|S|\geq \lfloor\frac{n}{2}\rfloor$,
\begin{align*}
    \EE \var_0(\phi_0(\hb_S))&\leq C_0 \\
     \norm{R(\hb_{S}) - R(\hb_{S\backslash \{i\}})}_{L_2} &\leq a_n = \frac{C_1\polylog(n)}{n}\\
    \norm{g_0(\hb_{S}) - g_0(\hb_{S\backslash \{i\}}) }_{L_2} &\leq b_n = \frac{C_2}{\sqrt{n}}.
\end{align*}
where $g_0(\bbeta) = \phi_0(\bbeta) - R(\bbeta)$, $C_0$ is the constant in Assumption \ref{assum: phi}-3, and $C_1,C_2>0$ are constants independent of $n,p$ as long as $\nu$ does.

\end{theorem}
The proof and expressions of the constants can be found in Appendix \ref{ssec: proof: thm: main}.
The bias, variance and MSE of $\CV^{(k)}$ against $\OO$ is then a direct result from Theorem \ref{thm: main} and the master theorem \ref{thm: master-stability}.
\begin{corollary}[Bias, variance and MSE of $\CV^{(k)}$]\label{col: erm bias variance MSE}
Under Assumption Group A, the bias, variance and MSE of $\CV^{(k)}$ for high-dimensional r-ERM are bounded by:
\begin{align*}
    |\EE[\CV^{(k)}-\OO]| &\leq \frac{C_1\polylog(n)}{k}\\
    \var[\CV^{(k)}-\OO] &\leq \frac{2C_0 + 16C_1^2\polylog(n) + 2C_2^2}{n}\\
    \EE[\CV^{(k)}-\OO]^2 &\leq \frac{C_1^2\polylog(n)}{k^2} + \frac{2C_0 + 16C_1^2\polylog(n) + 2C_2^2}{n}.
\end{align*}
\end{corollary}
\begin{corollary}
    Under the assumptions of Theorem \ref{thm: main}, assume the fold number $k_n\asymp n^\alpha$ for some constant $\alpha\in[0,1]$, then
    \[
        \EE[\CV^{(k)}-\OO]^2 = \tO(n^{-\min\{2\alpha,1\}}).
    \]
\end{corollary}
Together with the matching ridge regression lower bounds in Theorem \ref{thm: sharpness} below, our theory identifies $k\asymp\sqrt n$ as the smallest polynomial fold-number scale sufficient to attain the $n^{-1}$ worst-case MSE rate, up to logarithmic factors. In particular, the statistical benefits of increasing the number of folds can be substantial when $k$ is small, but diminish at the level of polynomial convergence rates once this critical scale is reached.

This conclusion concerns risk estimation rather than hyperparameter selection, and it does not imply that $\sqrt n$ folds minimize the finite-sample MSE or the computational cost for every learning problem. The optimal finite-sample choice depends additionally on the constants in the bias and variance, the learning algorithm, and its computational complexity.

\subsection{Sharpness of the Bounds}
\label{ssec: sharpness}
Theorem \ref{thm: main} provides upper bounds for the bias, variance and the MSE. The following theorem shows that the polynomial bias and variance rates in Corollary \ref{col: erm bias variance MSE} cannot generally be improved under Assumption Group A.

\begin{example}[High dimensional ridge regression]\label{ex: ridge}
    For each $n\geq 2$, assume we observe i.i.d. data points $(y_i,\bx_i)$ with $y_i = \bx_i^\top \bbeta^* + \epsilon_i$ and $\epsilon_i \sim N(0,\sigma^2)$ independent with $\bX$, for some unknown true parameter $\bbeta^*\in\RR^p$ and unknown variance $\sigma^2>0$. It is also conventional to assume $\bx_i \sim N(0, n^{-1}\II_p)$. \footnote{The reason for the $n^{-1}$ variance is to keep the signal-to-noise ratio bounded. Assume $\bbeta^*$ have $\Theta(1)$ elements on average, and $\|\bbeta^*\|_2=\Theta(\sqrt{p})$. The signal-to-noise ratio (SNR) is:
    \[
        SNR := \frac{\var(\bx_i^\top\bbeta^*)}{\var(y_i|\bx_i)} = \frac{\frac1n \|\bbeta^*\|^2}{\sigma^2}=\Theta(1).
    \]
    See \citet{dobriban2018high} for more details.
    }
    The ridge regression coefficient is defined as
    \[
        \hb^{\rm ridge} = \argmin_{\bbeta}\|\by - \bX\bbeta\|_2^2 + \lambda \|\bbeta\|_2^2 = (\bX^\top\bX+\lambda\II_p)^{-1}\bX^\top\by.
    \]
    In the rest of this section we will also use the $\ell_2$ test function: $\phi(\bz_i, \bbeta) = (y_i - \bx_i^\top\bbeta)^2$.
\end{example}

\begin{theorem}[Sharpness]\label{thm: sharpness}
Suppose $k\to\infty, k=o(n)$, and
\[
\gamma_n:=p/n=\gamma+O(n^{-1}),\qquad
\tau_n:=\|\bbeta^\star\|_2^2/n=\tau+O(n^{-1}), \lambda \in[\lambda_1,\lambda_2]\subset(0,\infty)
\]
then the ridge regression satisfies Assumption group A and attains the rates of the bias and variance in Theorem \ref{thm: main} with matching lower bound
\[
 \EE(\CV^{(k)}-\OO)
=
-\frac{R'(1)}{k}
+
O\!\left(k^{-2}+n^{-1} \right).
\]
Consequently, if $R'(1)\neq 0$,\footnote{See Remark \ref{rmk: R'(1)} for an exact conditions when $R'(1)=0$.},
\[
    |\EE(\CV^{(k)}-\OO)| = \Theta(\frac1k)
\]
Moreover, if $\lambda>1/4$, then there exists $c_0>0$, independent
of $k$, such that uniformly for
\[
2\le k\le n,
\]
\[
\var(\CV^{(k)}-\OO)\ge \frac{c_0}{n}.
\]
\end{theorem}
The proof can be found in Appendix \ref{ssec: proof: thm: sharpness}.
\begin{remark}
    For fixed \(k\), the ridge risk formula in Appendix \ref{ssec: proof: thm: sharpness} gives
    \[
        bias = R(1-\frac1k) - R(1) + O(\frac1n),
    \]
    where $R(\alpha)$ is the limiting prediction risk \eqref{eq: R for ridge} using $\alpha$ proportion of the training set.
    It indicates that for fixed $k$, the bias of cross-validation for ridge regression indeed does not vanish whenever $R(1-\frac1k) \neq R(1)$.
\end{remark}

Theorems \ref{thm: main} and Corollary  \ref{col: erm bias variance MSE} establish the worst-case polynomial rates of the bias and variance over the considered estimator class. Unlike in classical fixed-dimensional settings, the training-size bias can persist for fixed \(k\), even as the estimation-error variance vanishes. 

The squared-bias and variance rates balance at \(k\asymp\sqrt n\), up to logarithmic factors. Increasing \(k\) beyond this scale cannot improve the worst-case polynomial MSE rate, although it may improve finite-sample accuracy.

\subsection{Comparison with Classical Asymptotics}
\label{ssec: comparison_with_low_dim}

In this section, we compare our high dimensional analysis with the classical fixed-$p$ regime (e.g. \citet{burman88}), using the ridge regression (Example \ref{ex: ridge}). The benefit of ridge regression is that it has closed-form expressions for most relevant quantities. Throughout this section, we assume $X_{ij}\sim N(0,p^{-1}), \epsilon\sim N(0,\sigma^2), \frac1p\|\bbeta^*\|^2 = c^2$ for both fixed-dimensional regime and high-dimensional regime.

First of all, the bias has the following simplification:
\begin{align*}
    bias &= \EE [\CV^{(k)} - \OO]\\
    &= \EE \phi(\bz_0,\hb_{/I_1}) - \EE \phi(\bz_0,\hb).
\end{align*}

In the classical fixed-$p$ regime, the scale of $(y,\bx)$ and the regularizer $r$ remains the same for different $n$. If we define $R_n(\alpha):=\EE \phi(\bz_0,\hb_{\alpha|n})$ , where $\hb_{\alpha|n}$ is the fitted parameters trained on a fraction $\alpha$ of the training set, then by definition $\EE \phi(\bz_0,\hb_{/I_1}) = R_n(1-k^{-1})$. Thus we have  $$bias = R_n(1-k^{-1}) - R_n(1).$$
In low dimensions, $R_n(\alpha) = R_{\alpha n}(1)$ as the scaling of the problem do not change across $n$. The limiting risk $R_{\infty}:=\underset{n\to\infty}\lim R_n(1)$ have the following expansion:
\begin{align*}
    R_n(1) &=  \sigma^2+\frac{\sigma^2p}{n}+
    \frac{p\left[\sigma^2(p+1-2\lambda p)+\lambda^2 pc^2\right]}{n^2}
    +o(n^{-2}),
    \\
    R_{\infty} &= \sigma^2.\label{eq: ridge low dim R_n expansion}\numberthis
\end{align*}

To see this, write 
\[
\bS = \bX^\top\bX, \quad \bA = (\bS + \lambda \II_p)^{-1},
\]
so $p\bS \sim Wishart(n, \II_p) $, and
\[
    \hb - \bbeta^* = -\lambda\bA\bbeta^* + \bA\bX^\top\beps.
\]
Using independence and rotational invariance,
\[
R_n(1)
=
\sigma^2+
\frac{\lambda^2c^2}{p}
\EE\operatorname{tr}(\bS+\lambda \II_p)^{-2}
+
\frac{\sigma^2}{p}
\EE\operatorname{tr}
\left[\bS(\bS+\lambda \II_p)^{-2}\right].\label{eq: ridge low dim R_n expansion step 1}\numberthis
\]
Writing the spectral decomposition of $\bS$ as $\bS = \bU \bD \bU^\top$ where $\bU$ is unitary and $\bD$ is diagonal, we have
\begin{align*}
    (\bS+\lambda \II_p)^{-2} &= \bU( \bD + \lambda\II_p )^{-2}\bU^\top,\\
    \bS (\bS+\lambda \II_p)^{-2} &= \bU \bD( \bD + \lambda\II_p )^{-2}\bU^\top.
\end{align*}
Expand $( \bD + \lambda\II_p )^{-2}$ coordinate-wise around $\bD$:
\[
    ( \bD + \lambda\II_p )^{-2} = \bD^{-2} -2\lambda \bD^{-3}+ O(\bD^{-4}),\quad \bD ( \bD + \lambda\II_p )^{-2} = \bD^{-1} -2\lambda \bD^{-2} + O(\bD^{-3}).
\]
By standard Wishart moment bounds,
\begin{align*}
    \EE \tr \bD^{-1} &= \EE \tr \bS^{-1} = 
    \frac{p^2}{n}
    +
    \frac{p^2(p+1)}{n^2}
    +
    O(n^{-3}),\\
    \EE \tr \bD^{-2} &= \frac{p^3}{n^2} + O(n^{-3}), \quad \EE \tr \bD^{-3} = O(n^{-3}).
\end{align*}
Inserting these back to \eqref{eq: ridge low dim R_n expansion step 1} yields the bound in \eqref{eq: ridge low dim R_n expansion}.

Thus the bias of $\CV^{(k)}$ is driven by the change in training sample size:
\[
    R_n(1-\frac1k) - R_n(1) = O(\frac{\sigma^2p}{n(1-k^{-1})}-\frac{\sigma^2p}{n}) = O(\frac{1}{nk}).
\]
This analysis recovers the $O(\frac{1}{nk})$ bias in \citet{burman88}.

The preceding calculation illustrates that, in the classical fixed-dimensional regime, the expected prediction risk approaches a limit that is independent of the training sample size. Its sensitivity to the training size is therefore governed by the vanishing finite-sample correction.

The situation is fundamentally different in proportional high dimensions. 
Unlike in fixed-dimensional asymptotics, the limiting risk curve $R(\alpha)=\lim_{n\to\infty}R_n(\alpha)$ need not be constant in $\alpha$. Reducing the training fraction changes the effective dimensionality of the estimation problem and, potentially, the effective strength of regularization.

For the ridge regression model, the resulting bias admits the expansion
\[
\mathbb E[\mathrm{CV}^{(k)}-\mathrm{OO}]
=-\frac{R'(1)}{k}+O(k^{-2}+n^{-1}).
\]
Thus, whenever $R'(1)\neq0$ and $k=o(n)$, the training-size discrepancy contributes a first-order bias of magnitude $k^{-1}$. The distinction between classical and proportional high-dimensional asymptotics is therefore not merely quantitative: the training-size bias arises from a finite-sample correction in the former regime, but from a change in the limiting prediction risk in the latter.

Despite the difference in training-size bias, the polynomial rate of the estimation-error variance remains $n^{-1}$ in both regimes. The mechanisms controlling this variance, however, are different. In classical regular problems, observation deletion typically induces parameter perturbations of order $n^{-1}$, making the dependence among centered validation losses relatively weak. In proportional high dimensions, observation-deletion perturbations need not vanish in Euclidean norm, and the corresponding centered validation-loss covariances may contribute at the same order as the individual validation variances. Theorem \ref{thm: master-stability} shows that the latter dependence can nevertheless be controlled through centered prediction-loss stability, thereby preserving the classical variance rate. Table \ref{table: comparison} summarizes the comparison between classical (fixed $p$) and high-dimensional regime over key quantities.

\begin{table}[t]
\centering
\small
\setlength{\tabcolsep}{5pt}
\begin{tabular}{|l|r|r|}
\hline
\textbf{Quantity} & \textbf{fixed dimension} & \textbf{high dimension} \\
\hline
$\|\hb - \hb_{/1}\|$ & $O_{L_2}(\frac1n)$ & $O_{L_2}(1)$\\
bias $|\EE (\CV^{(k)}-\OO)|$ & $O(\frac{1}{nk})$ & $\tO(\frac1k)$\\
variance $\var(\CV^{(k)}-\OO)$ & $O(\frac1n)$ & $\tO(\frac1n) $\\
MSE $\EE (\CV^{(k)}-\OO)^2$ & $O(\frac1n)$ & $\tO(\frac1n + \frac{1}{k^2})$\\
Consistency of $\CV^{(k)}$ for fixed k & Typically holds & Can fail\\
Fold number needed for $\frac1n$ MSE rate & Constant & $\sqrt{n}$\\
\hline
\end{tabular}
\caption{Comparison of key quantities between classical and high dimensional regime}
\label{table: comparison}
\end{table}

\subsection{Overview of the Proof Strategy}
\label{ssec: proof sketch}
Theorem \ref{thm: main} follows from establishing the three stability bounds required by the master theorem (Theorem \ref{thm: master-stability}). While the prediction error variability bound follows directly from Assumption \ref{assum: phi}-3, the two stability bounds require a more delicate analysis of single-observation perturbations. Below we outline the key arguments for \(S=[n]\) and \(i=1\); the general case follows analogously. Throughout this subsection, we assume \(\nu^{-1}=O(1)\) to simplify the presentation.
\paragraph{Leave-one-out stability.}
Assumption \ref{assum: ell}-2 combined with \ref{assum: cvx} establishes the leave-one-out parameter stability:
\begin{lemma}[Parameter stability]\label{lem: loo param stability}
Under Assumption \ref{assum: cvx} and \ref{assum: ell}-2, we have $\forall 1\leq q\leq 8$, 
\[
    \norm{\|\hb_{j+1:n} - \hb_{j:n}\|_2}_{L_q} \leq \frac{C_{\ell 2}}{\nu}.
\]
\end{lemma}
Unlike in classical fixed-dimensional settings, deleting a single observation can induce a non-vanishing parameter perturbation in proportional high dimensions. Consequently, controlling the magnitude of the parameter perturbation alone is insufficient to establish the desired risk stability rate.
\paragraph{Directional Hessian stability and Newton approximation.}
As we claimed earlier, the Hessian directional stability condition (Assumption \ref{assum: hessian}) is crucial in high dimensions, and provides sharper bounds than classical assumption of Hessian Lipschitzness:
\[
    \|\bH(\bbeta_1) - \bH(\bbeta_2)\|_{\rm op} \leq L \|\bbeta_1 - \bbeta_2\|_2 , \forall \bbeta_1, \bbeta_2\in\RR^p, \numberthis\label{eq: hessian lipschitzness}, 
\]
First of all, the hessian-Lipschitzness \eqref{eq: hessian lipschitzness} forces the left hand side to vanish as $\bbeta_1-\bbeta_2\to \bzero$, whereas the right hand side of \eqref{eq: hessian directional stability} in Assumption \ref{assum: hessian} does not include $t\in[0,1]$. Assumption \ref{assum: hessian} does not require an operator-norm bound proportional to the distance between the parameter vectors. Instead, it controls the action of the Hessian difference on a particular Newton direction, uniformly along the interpolation path.. Second, the usual Hessian-Lipschitzness applies globally to all $\bbeta_1, \bbeta_2$ (at least in a neighborhood around $\hb$ and its variants), and only guarantees
\[
    \norm{\bDelta_{H,j}(t)\tbdelta_j}_2 = \norm{\left[\bH_{j+1:n}(\hb_{j+1:n}+t\bdelta_j) - \bH_{j+1:n}(\hb_{j+1:n})\right]\tbdelta_j}_2 \leq L (1-t)\|\tbdelta_j\|_2\|\bdelta_j\|_2
\]
Since $\|\bdelta_j\|_2=O_{L_q}(1)$ and $\|\tbdelta_j\|_2 \leq \|\bH_{j+1:n}^{-1}(\hb_{j+1:n})\|\cdot\|\nabla\ell_j(\hb_{j:n})\| = O_{L_q}(1)$, we have $\norm{\bDelta_{H,j}(t)\bdelta_j}_2 = O_{L_q}(1)$. However, for a broad class of models in high dimensions, this quantity can actually be brought down to $O_{L_q}(\frac{1}{\sqrt{n}})$ because $\bdelta_j$ is a special direction for $\bDelta_{H,j}(t)$ (see Theorem \ref{thm: glm}).
This is much stronger than the $O(1)$ bound we can achieve using ordinary Hessian Lipschitzness. 
An important consequence for Assumption \ref{assum: hessian} is a good approximation of the leave-one-out parameter perturbation $\bdelta_j=\hb_{j+1:n}-\hb_{j:n}$ that approximately decouples the Hessian from the gradient:
\begin{lemma}\label{lem: loo approx}
    Define $\tbdelta_j:= \bH_{j+1:n}^{-1}(\hb_{j+1:n})\nabla\ell_j(\hb_{j:n})$, then $\forall 1\leq j\leq m$,
    \[
        \norm{\|\tbdelta_j - \bdelta_j\|_2}_{L_4}\leq \frac{C_H}{\nu\sqrt{n}}\polylog(n).
    \]
\end{lemma}

The proof then aims at establishing the three stability bounds: prediction error variability \ref{eq: CV}, risk stability \ref{eq: RS} and centered prediction error stability \ref{eq: ES}. Note that \ref{eq: CV} is already a part of Assumption \ref{assum: phi}.
\paragraph{risk stability}
A second-order Taylor expansion yields
\[
\begin{aligned}
R(\hb)
-R(\hb_{/1})
=&\nabla R(\hb_{/1})^\top
\bdelta_1
+\frac{1}{2}\bdelta_1^\top
\bar{\nabla^2 R}\bdelta_1,
\end{aligned}
\]
where \(\bar{\nabla^2 R}\) denotes an appropriately weighted average Hessian along the line segment connecting the two estimators. By Lemma \ref{lem: loo param stability} and Assumption \ref{assum: phi}-1, the quadratic term is \(O_{L_2}(n^{-1})\). The linear term requires a more delicate treatment: although Assumption \ref{assum: phi}-2 implies that \(\|\nabla R(\hb_{/1})\|_2=O_{L_4}(n^{-1/2})\), a direct application of Cauchy–Schwarz only yields an \(O_{L_2}(n^{-1/2})\) bound.

To obtain the sharper rate, we exploit the directional Hessian stability through Lemma \ref{lem: loo approx} and approximate \(\bdelta_1\) by
\[
\tbdelta_1
=\bH_{/1}^{-1}(\hb_{/1})
\nabla\ell_1(\hb).
\]
The key observation is that \(\bH_{/1}^{-1}(\hb_{/1})\) and \(\nabla R(\hb_{/1})\) are independent of \(\bz_1\), whereas the dependence of \(\nabla\ell_1(\hb)\) on \(\bz_1\) is controlled through the conditional second-moment bound in Assumption \ref{assum: ell}-1. Conditioning on the remaining observations and applying Assumption \ref{assum: ell}-1 yields
\[
\left\|\nabla R(\hb_{/1})^\top
\tbdelta_1\right\|_{L_2}
=O(n^{-1}).
\]

Moreover, the approximation error in Lemma \ref{lem: loo approx} and the \(O_{L_4}(n^{-1/2})\) bound on the risk gradient jointly imply that replacing \(\bdelta_1\) with \(\tbdelta_1\) incurs only an \(\tO_{L_2}(n^{-1})\) error, establishing the desired risk stability.

\paragraph{centered prediction error stability}
By the integral form of Taylor's theorem and Jensen's inequality,
\[
\begin{aligned}
&\EE\left[g_0(\hb_{/1})
-g_0(\hb)\right]^2\\
&\quad\leq \int_0^1\EE\left[
\bdelta_1^\top
\cov_0\big(\nabla\phi_0(\bxi_1(t))\big)
\bdelta_1\right]dt.
\end{aligned}
\]

Since the parameter perturbation is independent of the test observation, Assumption \ref{assum: phi}-2 bounds the spectral norm of the conditional covariance matrix at the rate \(O_{L_2}(n^{-1})\). Combining this with Lemma \ref{lem: loo param stability} establishes \(b_n=O(n^{-1/2})\).

\section{Application to Generalized Linear Models}\label{sec: glm}
In this section we rigorously show that Assumptions \ref{assum: smoothness} through \ref{assum: hessian} are valid for the high-dimensional GLM:
\[
    \hb^{\rm GLM}:= \argmin_{\bbeta\in\RR^p}L_n^{\rm GLM}(\bbeta) := \sum_{i\in[n]}\ell(y_i, \bx_i^\top\bbeta) + \lambda r(\bbeta).\numberthis\label{eq: GLM}
\]
It is a versatile model that encompasses many popular models including linear, ridge regression and logistic regression, and its asymptotic and non-asymptotic behaviors are relatively well studied in high dimensional statistics (e.g. \citet{wainwright19HDS, patil2021uniform}). We will make some mild assumptions regarding the data $y_i, \bx_i$ and the functions $\ell, \phi, r$. In this section, we use the following simplified notations for partial derivatives:
\begin{align*}
    \dl(y,z) := \frac{\partial\ell(y,z)}{\partial z},\quad
    \dphi := \frac{\partial\phi(y,z)}{\partial z},\quad \ddphi:= \frac{\partial^2\phi(y,z)}{\partial z^2}.
\end{align*}

The following assumptions are taylored for GLM, most of which are mild and transparent.
\begin{assumptionB}[Polynomialy growing loss]\label{assumB: polynomial}
The non-negative loss function $\ell$ and test function $\phi$ satisfy: 
\[
    \max\{\ell(y,z),|\dl(y,z)|,  \phi(y,z),|\dot{\phi}(y,z)|,|\ddot{\phi}(y,z)|\} \leq C(1+ |y|^s + |z|^s),
\]
for some constant $C, s>0$. Moreover, the loss has bounded third derivative: $|\dddl(y,z)|\leq C$.
\end{assumptionB}
This assumption ensures the derivative terms, such as  $\dl_i(\bbeta), \dphi_i(\bbeta)$ evaluated at $\hb$ or its leave-out variants or on the line segment between them, are $O_{L_q}(1)$.  The bounded third derivative guarantees Lipschitzness of $\ddl$ around $\hb$ and its variants. It can essentially be loosened by polynomial growth of $\dddl$, but for simplicity we assume boundedness instead.
\begin{assumptionB}[Bounded moments of $y$]\label{assumB: bounded y}
    $\exists C_y>0$, such that $\forall n, \forall i\leq [n], $ (where $s$ is the degree of the dominating polynomial in Assumption \ref{assumB: polynomial}), 
    \[
        \|y_i\|_{L_q}\leq C_y
    \]
    for a sufficiently large $q$.
\end{assumptionB}

\begin{assumptionB}[Regularity of $\bx$]\label{assumB: x}
$\exists C_x>0$ such that the feature vector $\bx_i$'s satisfy the following conditions for a sufficiently large $q$:
\begin{itemize}
    \item $\forall \|\ba\|_2\leq  1, \|\bx_i^\top\ba\|_{L_q}\leq \sqrt{\frac{C_x}{n}}$,    \item $ \|\|\bX\|_{\rm op}\|_{L_q}\leq C_x$,
    \item $\forall \bA\in \RR^{d\times p}$ with $\|\bA\|\leq 1$, $\norm{\|\bA\bx\|_{\infty}}_{L_q}\leq \sqrt{\frac{C_x}{n}}\polylog(n), \quad d\leq \max\{n,p\}$.
\end{itemize}
\end{assumptionB}

\begin{assumptionB}[Regularity of $r$]\label{assumB: r}
The regularizer is coordinate-wise separable,
\[
r(\bbeta)=\sum_{j=1}^p r_j(\beta_j),
\]
where each $r_j$ is nonnegative and twice continuously differentiable, with $r_j(0)=0$. Moreover, the second derivatives are uniformly Lipschitz: there exists a constant $C_r<\infty$, independent of $n$ and $p$, such that
\[
\lambda|r_j''(u)-r_j''(v)|
\leq C_r|u-v|,
\qquad
\forall u,v\in\mathbb R,\ j\in[p].
\]
    
\end{assumptionB}
The following lemma shows that Assumption \ref{assumB: x} holds for sub-Gaussian and sub-Exponential matrices with independent rows and well-conditioned column covariance.
\begin{lemma}\label{lem: subG and subE}
    Suppose $\bx_i = \frac{1}{\sqrt{n}}\bSigma^\frac12\bz_i$, with $\bz_i$ independent across $i$ and $\|\bSigma\|\leq C_\Sigma$. Moreover, $\bz_i$ have independent, zero-mean, unit-variance coordinates. Then Assumption \ref{assumB: x} holds under either of the two conditions below:
    \begin{itemize}
        \item  $z_{ik}$ are $K^2-$sub-Gaussian for some $K<\infty$, i.e. $K=\inf\{s: \EE {\rm e}^{\lambda(X-\EE X)}\leq {\rm e}^{\frac12 s^2\lambda^2}\}$, or
        \item $z_{ik}$ are $K-$sub-exponential for some $K<\infty$, i.e. $\forall \lambda\leq \frac1a, \EE {\rm e}^{\lambda X}\leq {\rm e}^{a^2\lambda^2}$.\footnote{Here we use the one-parameter definition of sub-exponential variables in \citet{vershynin2018high}, which is slightly stronger than the two-parameter formulation commonly used. Generalization to the two-parameter formuation is straighforward.}
    \end{itemize}
\end{lemma}
The proof can be found in \ref{ssec: proof: lem: subG and subE}.
Assumption Group B is quite general and includes most commonly used GLMs, such as linear and logistic regression with norm-like regularizers such as ridge penalty. 

\begin{theorem}\label{thm: glm}
    For generalized linear model \eqref{eq: GLM}, Assumption Group B together with Assumption \ref{assum: smoothness} (smoothness) and \ref{assum: cvx}(convexity), imply the rest of Assumption Group A.
\end{theorem}
The proof of Theorem \ref{thm: glm} can be found in Appendix \ref{ssec: proof: thm: glm}. The $\tO(\frac1k)$ bias and $\tO(\frac1n)$ variance then follow from Theorem \ref{thm: main}.

\section{Numerical Evidences}\label{sec: numerical}

\subsection{Ridge regression}
We first experiment on high dimensional ridge regression (Example \ref{ex: ridge}), a special case generalized linear models (GLMs). According to Theorem \ref{thm: glm}, it satisfy the assumptions of our main theorems (Theorem \ref{thm: main} ), so that we expect to observe 
\[
    [\EE(\CV-\OO)]^2 \simeq k^{-2}, \var(\CV-\OO) \simeq n^{-1}.
\]

\paragraph{Experiment Setting}

For a parameter dimension $p$ and sample size $n$, we draw $\bx_i\sim N(0,p^{-1}\II_p)$ independently, and sample
\[
    y_i = \bx_i^\top\bbeta^* +\epsilon_i,\qquad  \epsilon_i\sim N(0,\sigma^2),
\]
where the true parameter $\bbeta^*\sim N(0,\II_p)$ and is drawn once for each $(n,p)$ pair and held fixed across all replicates (described below). We take $n$ from a geometric sequence (so that it becomes an equal grid after taking logarithm): $n\in\{100, 150, 225, 338, 506, 759, 1139 \}$, and set $p=\lfloor1.5n\rfloor$ so that the aspect ratio $\gamma\approx 1.5$, corresponding to an overparameterized model. For each $n$ we generate $M=1000$ replicates of the dataset and fit the ridge estimator $\hb=(\bX^\top\bX + \lambda\II_p)^{-1}\bX^\top\by$. We then calculate the true prediction risk $\OO=\EE[(y_0 - \bx_0^\top\hb)^2|\hb]$ and the $k$-fold cross validation error $\CV^{(k)}$ according to \eqref{eq: kcv}. The fold number $k$ is set to be $3n^\alpha$ for $\alpha\in\{0,0.25,0.5,0.75\}$. Note that for ridge regression $\OO$ has the following exact formula:
\begin{align*}
    \OO &=\EE_0(y_0 - \bx_0^\top\hb)^2\\
    &=\EE_0 (\bx_0^\top(\bbeta^*-\hb) +\epsilon_0)^2\\
    &=(\bbeta^*-\hb)^\top\EE_0\bx_0\bx_0^\top(\bbeta^*-\hb) + \EE_0\epsilon_0^2\\
    &=\sigma^2 + p^{-1}\|\bbeta^*-\hb\|_2^2.
\end{align*}

For each $n$, we estimate the bias $\EE(\CV-\OO)$ and variance $\var(\CV-\OO)$ using the sample average and sample variance across all replicates.

\paragraph{Results}

\begin{figure}[t]
\centering
\begin{subfigure}{0.49\textwidth}
    \centering
    \includegraphics[width=\linewidth]{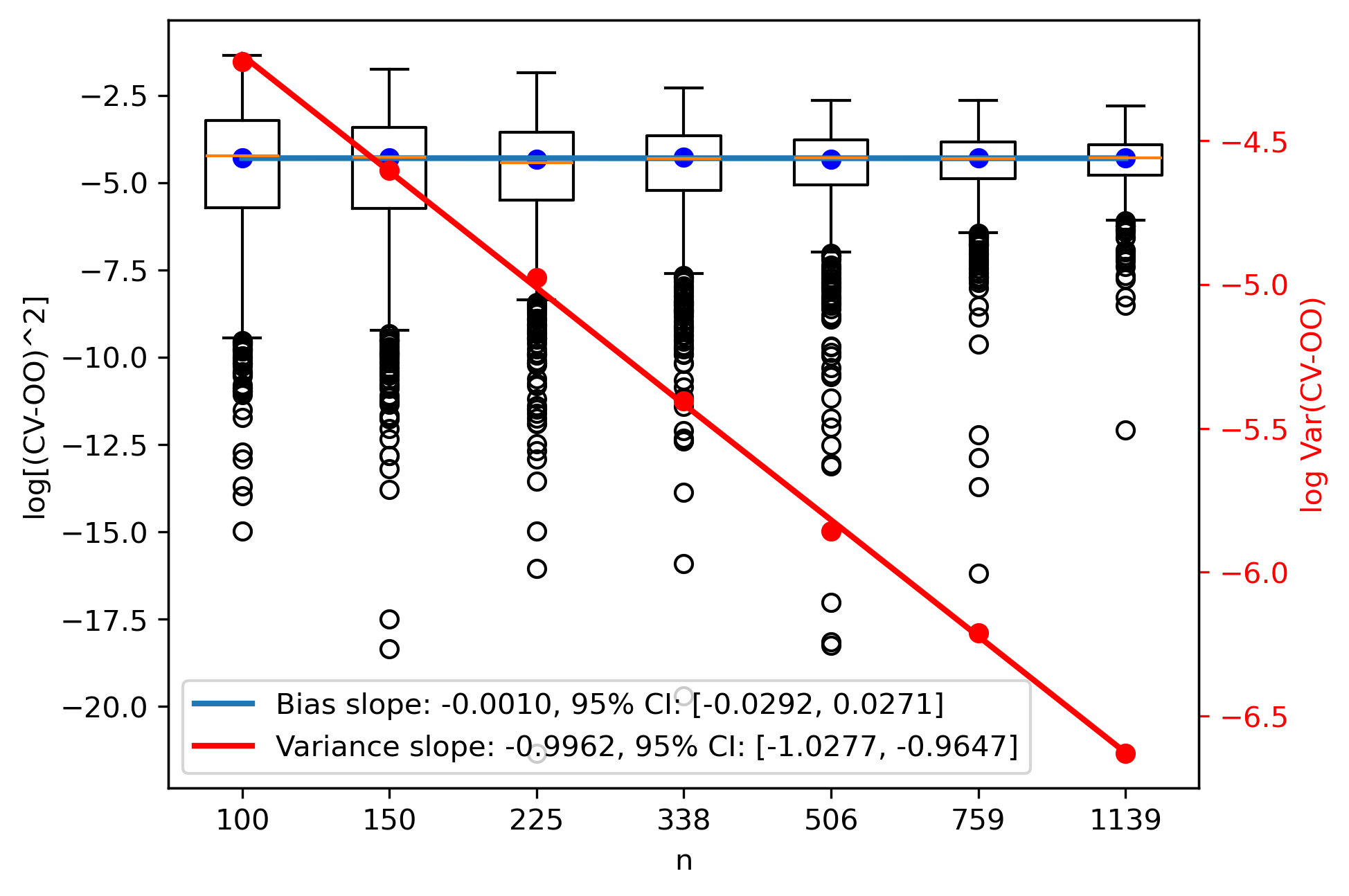}
    \caption{$k=3$}
\end{subfigure}\hfill
\begin{subfigure}{0.49\textwidth}
    \centering
    \includegraphics[width=\linewidth]{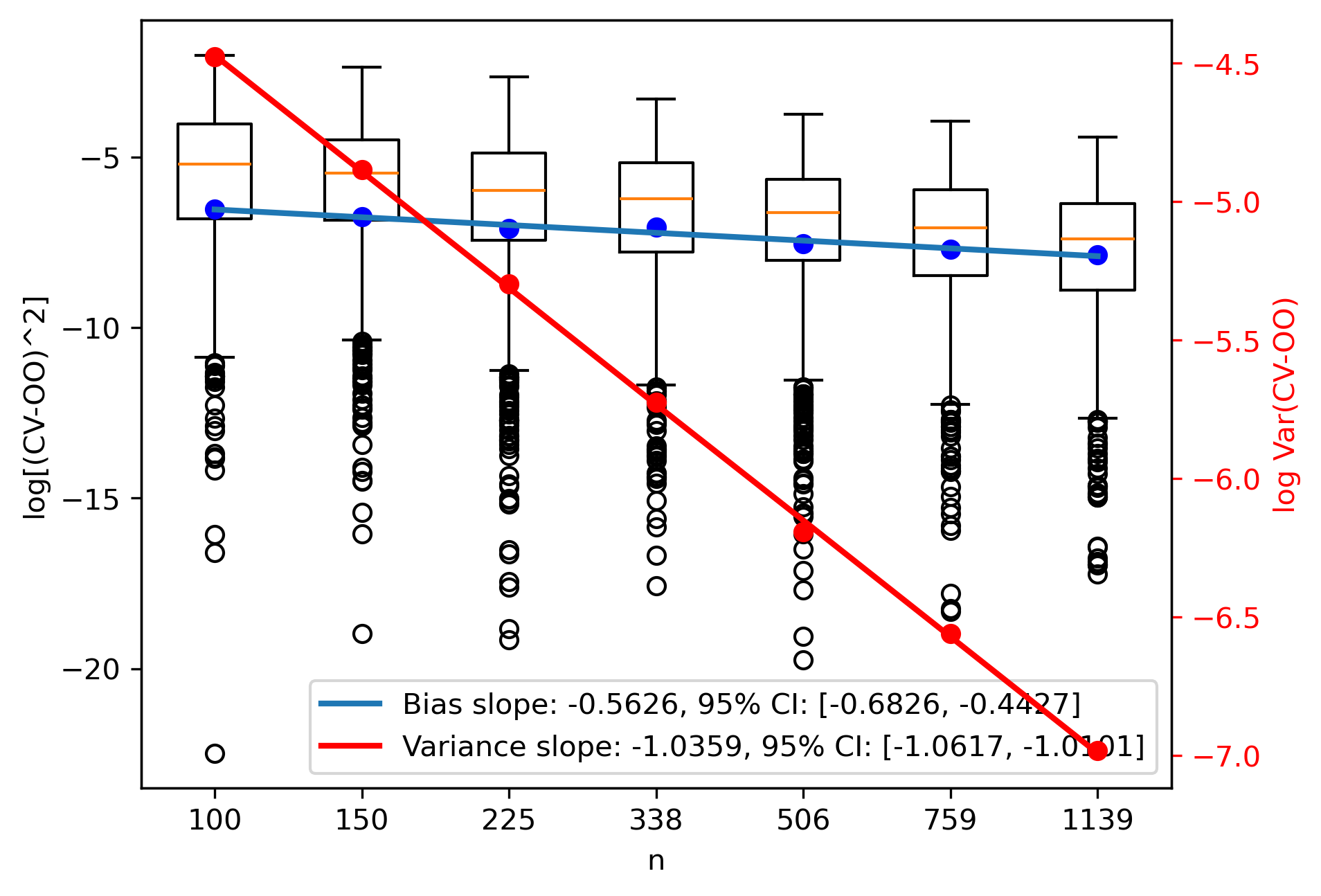}
    \caption{$k=\lceil 3n^{0.25}\rceil$}
\end{subfigure}

\vspace{0.5em}
\begin{subfigure}{0.49\textwidth}
    \centering
    \includegraphics[width=\linewidth]{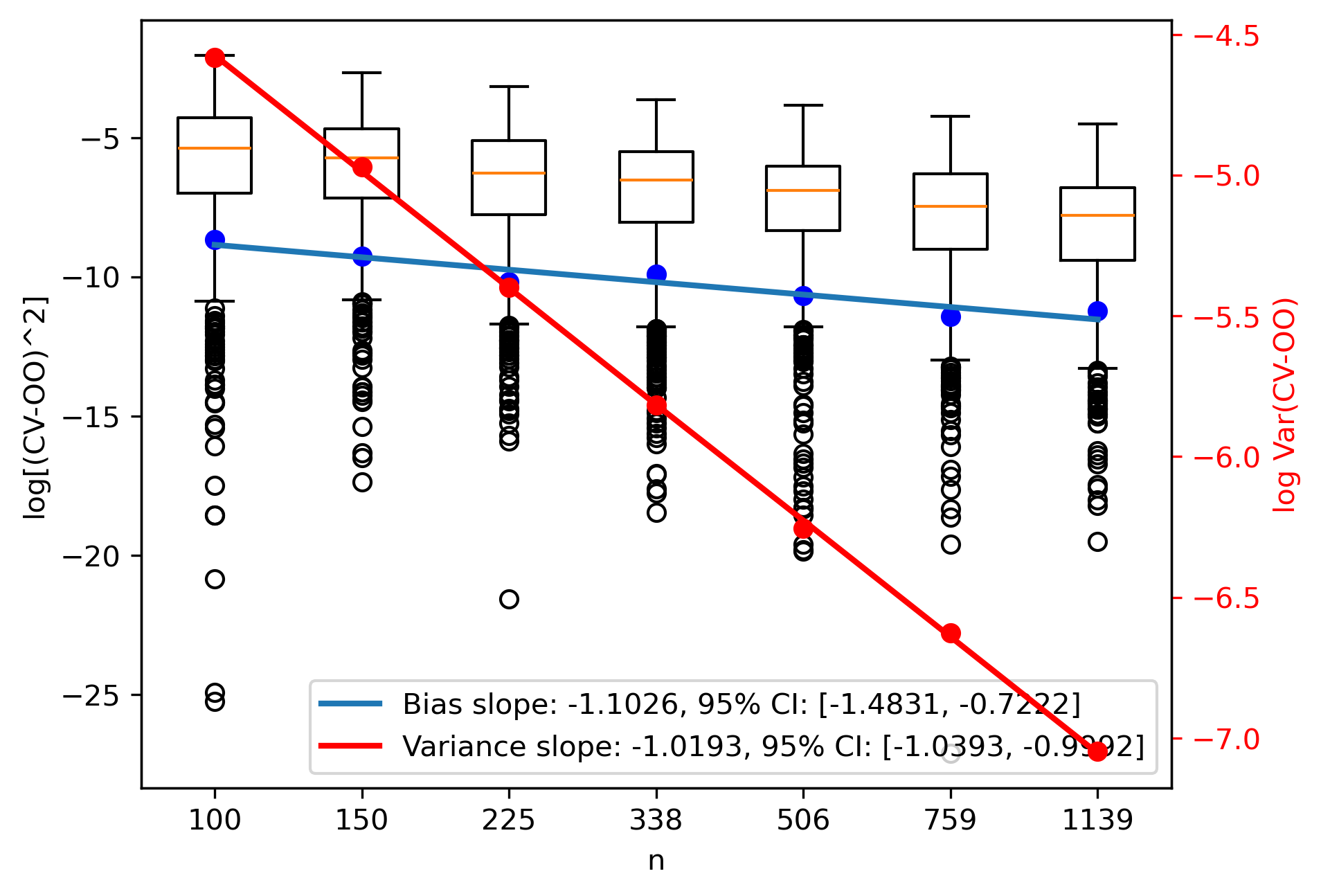}
    \caption{$k=\lceil 3n^{0.5}\rceil$}
\end{subfigure}\hfill
\begin{subfigure}{0.49\textwidth}
    \centering
    \includegraphics[width=\linewidth]{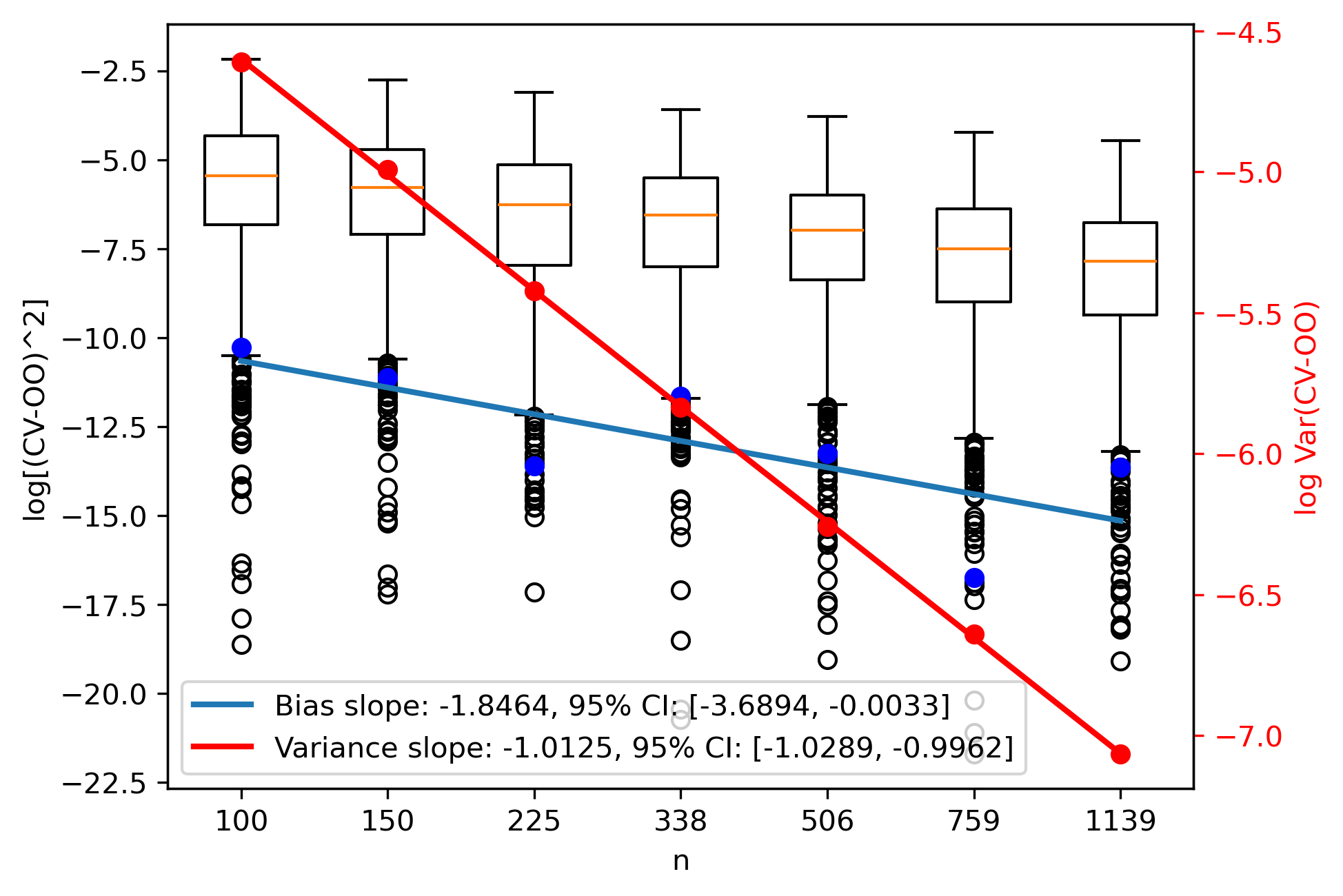}
    \caption{$k=\lceil 3n^{0.75}\rceil$}
\end{subfigure}
\caption{The bias and variance of $\CV$ for ridge regression with various $k$ with $\gamma=1.5, \sigma=0.2, \lambda=1$. Each subplot shows $2\log|\CV^{(k)}-\OO|$ against $n$ over $1000$ replicates at each given $n$ on a log-log scale. Linear trends are fitted for the squared bias (blue) and variance (red) on the log-log scale.}
\label{fig: linear ridge}
\end{figure}

Figure \ref{fig: linear ridge} presents the boxplot of  $\log[(\CV-\OO)^2]$ against $\log(n)$ over the $M=1000$ repetitions of the ridge experiments with $\sigma=0.2, \lambda=1$. Each subplot represents a different choice of $k$: $k=3$(left), $k=3n^{0.25}$(mid-left), $k=3n^{0.5}$ (mid-right), and $k=3n^{0.75}$ (right). The bias (blue) and variance (red) are also plotted with regression line showing their convergence rates.  According to Theorem \ref{thm: main}, the slope of the bias line should be $0, -0.5,-1, -1.5$ for $k=5,n^{\frac14}, n^{\frac12}$ and $n^{\frac34}$ respectively. The slope of the variance line should remain $-1$ regardless of the choice of $k$. The realized slopes in Figure \ref{fig: linear ridge} fits our theoretical results well.

\subsection{Logistic regression}

Our experiment on logistic regression resembles those of ridge regression in the last section.

\paragraph{Experiment Setting.}
The choice of $n,p$ follow the same setting as in the last section: $n\in\{100, 150, 225, 338, 506, 759, 1139 \}, p=\lfloor1.5n\rfloor$. For each $n$ we draw and fix $\bbeta^*\sim N(0,\II_p)$, and then draw $M=100$ replicates of $\by,\bX$:
\[
    y_i\sim Bernoulli(\sigma(\bx_i^\top\bbeta^*)), \sigma(\eta):=\frac{1}{1+e^{-\eta}}.
\]
For each $n$ and replcate we fit the logistic regression with a ridge penalty:
\[
    \hb = \underset{\bbeta\in\RR^p}{\argmin} \sum_{i=1}^n\left[ -y_i\log(\sigma(\bx_i^\top\bbeta)) - (1-y_i)\log(1-\sigma(\bx_i^\top\bbeta))\right] + \lambda\|\bbeta\|^2.
\]
We then calculate $\CV^{(k)}$ using the same entropy loss as the test function $\phi$. The fold number $k$ is set to be $3n^\alpha$ for $\alpha\in\{0,0.25,0.5,0.75\}$ respectively. For $\OO$, under the isotropic Gaussian design, the true and fitted logits are jointly Gaussian. We evaluate $\OO$ by one-dimensional Gauss–Hermite quadrature, using Gaussian integration by parts to reduce the required expectation to one-dimensional integrals.

We then estimate the bias and variance of $\CV-\OO$. Since the bias can be as small as $\sim 1e-10$ in our simulation, here we do not estimate the bias using replicate average. Instead, write $R(\bbeta):=\EE\phi(y_i, \bx_i^\top\bbeta)$ and notice that
\begin{align*}
    bias &= \EE(\CV-\OO) \\
    &= \EE\left[\sum_{i=1}^k  \frac{|I_i|}{n}(R(\hb_{/I_i}) - R(\hb))\right].
\end{align*}
So we compute $\tilde{D}:=\sum_{i=1}^k  \frac{|I_i|}{n}(R(\hb_{/I_i}) - R(\hb))$ for each replicate and then take average to estimate the bias. This method reduces the extra fluctuations in $\CV$ when estimating its bias. The estimation of the variance remains the same as in the last section. To improve stability, we fit the trend lines of the bias and variance on the original scale, using inverse-Monte-Carlo-variance weighted least squares. The confidence intervals are computed using Monte-Carlo over the replicates.

\paragraph{Results.}

\begin{figure}[t]
\centering
\begin{subfigure}{0.49\textwidth}
    \centering
    \includegraphics[width=\linewidth]{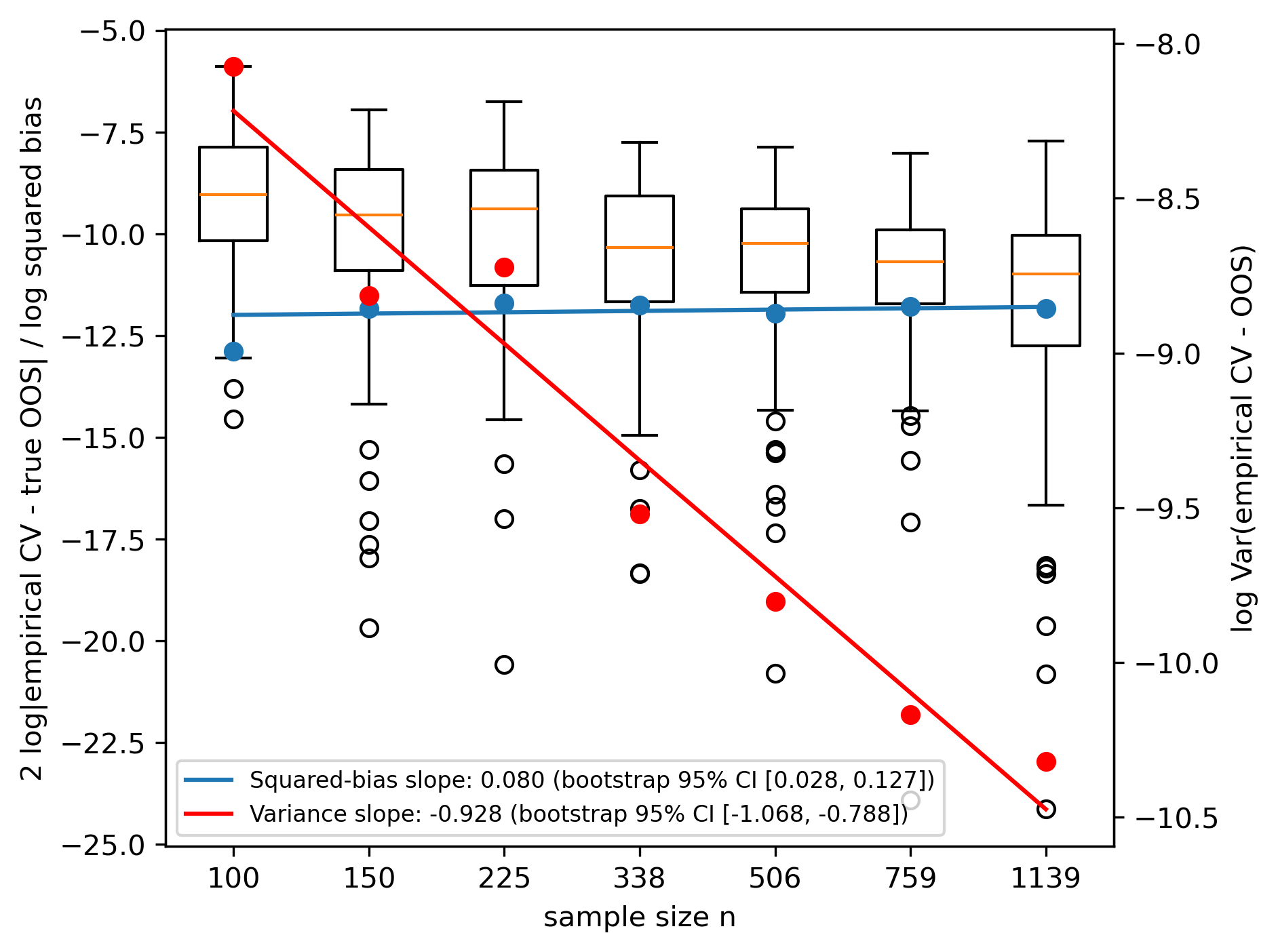}
    \caption{$k=3$}
\end{subfigure}\hfill
\begin{subfigure}{0.49\textwidth}
    \centering
    \includegraphics[width=\linewidth]{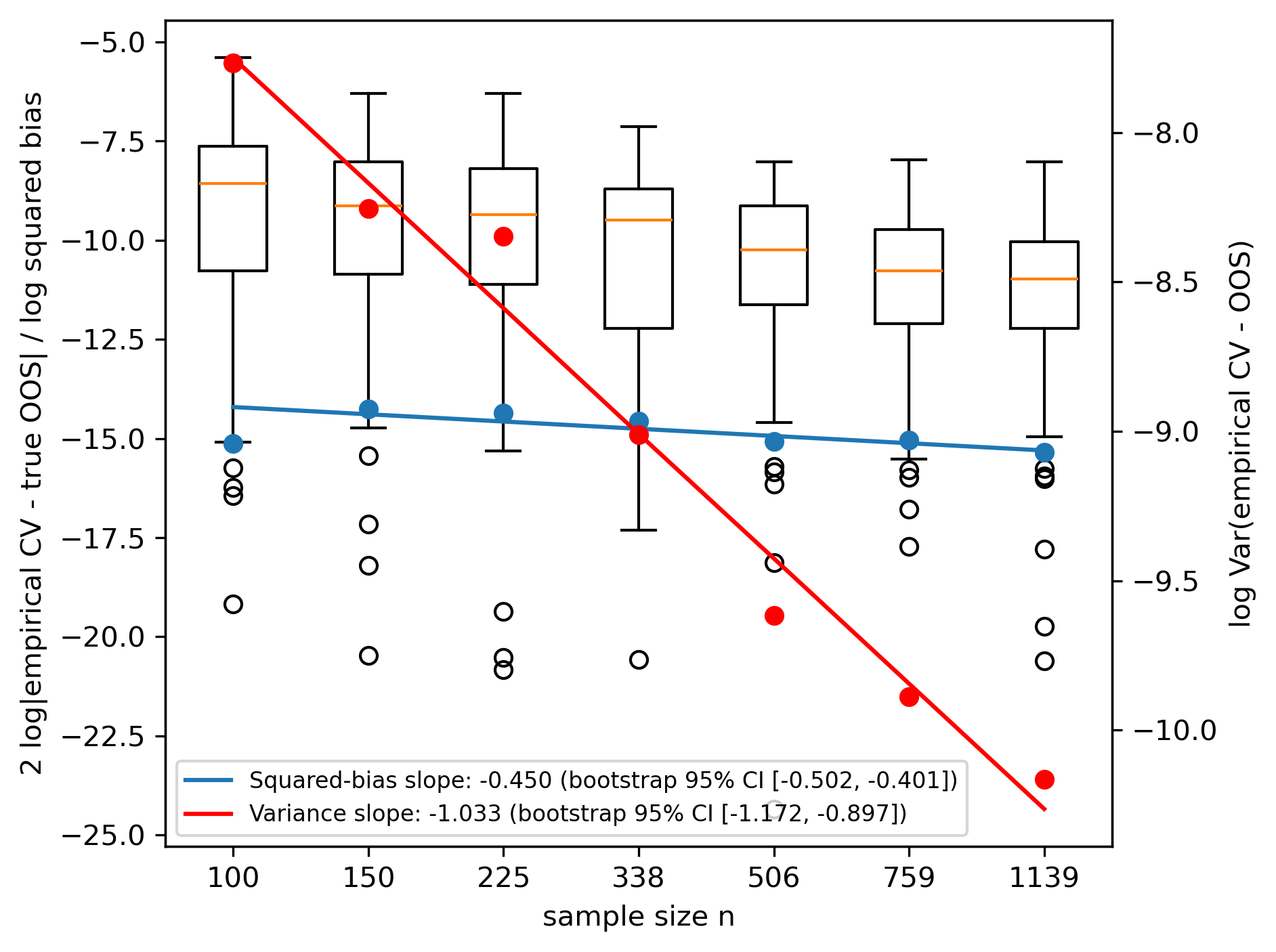}
    \caption{$k=\lceil 3n^{0.25}\rceil$}
\end{subfigure}

\vspace{0.5em}
\begin{subfigure}{0.49\textwidth}
    \centering
    \includegraphics[width=\linewidth]{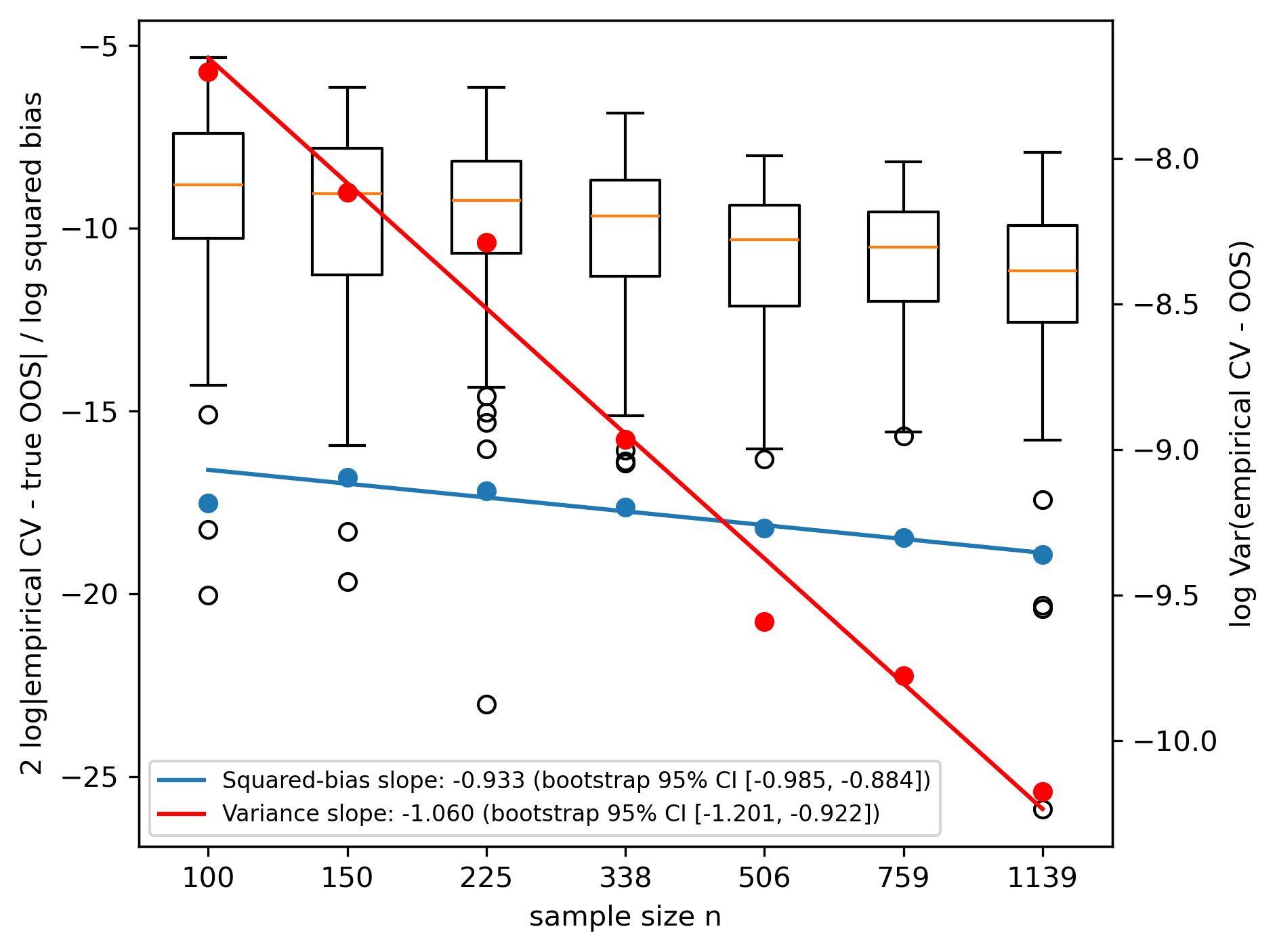}
    \caption{$k=\lceil 3n^{0.5}\rceil$}
\end{subfigure}\hfill
\begin{subfigure}{0.49\textwidth}
    \centering
    \includegraphics[width=\linewidth]{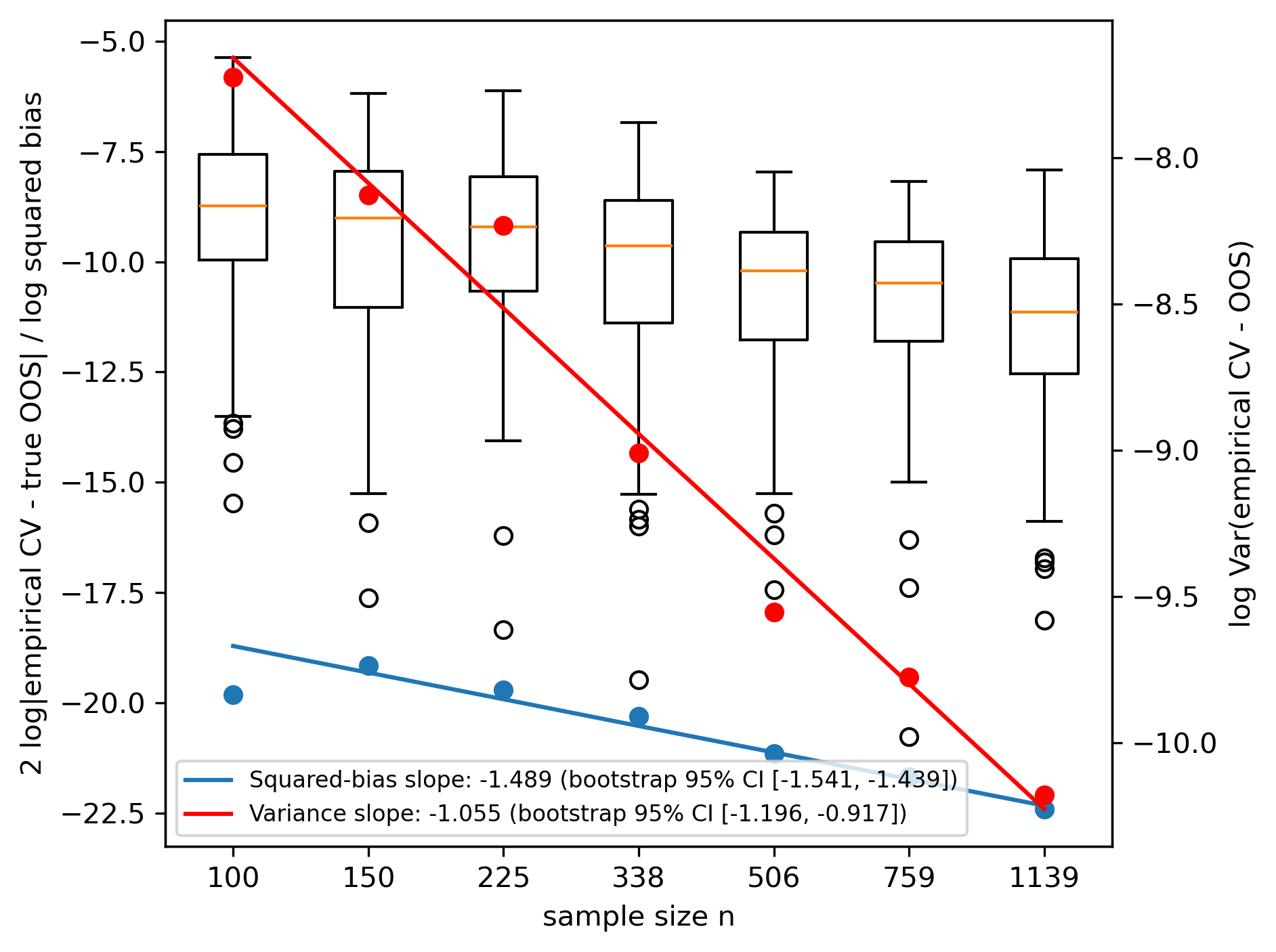}
    \caption{$k=\lceil 3n^{0.75}\rceil$}
\end{subfigure}
\caption{The bias and variance of $\CV$ for logistic regression with $\gamma\approx1.5,\lambda=1$. Each subplot shows $2\log|\CV^{(k)}-\OO|$ against $\log(n)$ over $100$ replicates. Linear trends are fitted for the squared bias (blue) and variance. }
\label{fig: logistic ridge}
\end{figure}

Figure \ref{fig: logistic ridge} resembles \ref{fig: linear ridge} and presents the boxplot of  $\log[(\CV-\OO)^2]$ against $\log(n)$ over the $M=100$ repetitions of the logistic experiments with $\lambda=1$, together with the trend lines of the bias and variance. Again, according to theorem \ref{thm: main}, the slopes of the squared bias line should be $0/-0.5/-1/-1.5$ respectively, and the variance slope should be $-1$ independent of $k$. Again, the slopes in figure \ref{fig: logistic ridge} fits the theory well. 

\subsection{Beyond GLM: neural networks}\label{ssec: NN}

Our theory covers smooth, strongly convex regularized estimators. Neural networks trained by gradient methods fall outside this class: the training objective is nonconvex, there is no explicit penalty, and the fitted parameters depend on the random initialization, on the number of iterations and, for stochastic gradient descent, on the order of the minibatches. We report an exploratory experiment on whether the rates suggested by Theorem~\ref{thm: main} describe $k$-fold cross-validation for a two-layer network in the proportional regime; Appendix~\ref{app: nn} gives the details and additional results.

The bias and variance broadly follow the predicted $k^{-2}$ and $n^{-1}$ rates, except that the SGD bias decreases faster for small $k$.

\paragraph{Experiment Setting.}
We observe $\bz_i=(y_i,\bx_i)$, $i\in[n]$, with $\bx_i\sim N(\bzero,\II_d)$ and $y_i=f(\bx_i;\boldsymbol\theta^*)+\epsilon_i$, $\epsilon_i\sim N(0,\sigma^2)$, where
\[
    f(\bx;\boldsymbol{\theta}) := \mathbf{w}_2^\top\,\mathrm{ReLU}\bigl(\mathbf{W}_1^\top\bx\bigr),
    \qquad
    \mathbf{W}_1\in\RR^{d\times h},\ \mathbf{w}_2\in\RR^{h},
\]
has $p=h(d+1)$ parameters. We take $h=5$ and $\sigma=0.1$, let $d$ double from $40$ to $640$, and set $n=2p$, so that $\gamma=1/2$ and $n\in\{410,810,1610,3210,6410\}$. The true network is drawn once for each $d$, with its output weights rescaled so that the signal variance is the same at every $d$. The fitted network has the same architecture and is trained on the squared error, without penalty, by minibatch stochastic gradient descent (SGD, batch size $16$) or full-batch gradient descent (GD), with step size $0.05$ from a random initial point, and stops once its training mean squared error falls to $(2\sigma)^2=0.04$.

Within a replicate, the full-data fit and the $k$ foldwise fits share the algorithmic randomness $\omega$ (the initial point and, for SGD, the seed of the minibatch order), so that given $\omega$ they apply the same deterministic fitting rule to different samples, and $\OO(\omega,\cD)=R(\hat{\boldsymbol\theta}(\cD,\omega))$ is the target \eqref{eq:OO} for that rule. Risks are estimated on $10n$ fresh test observations shared by all fits of a replicate, and, as in the logistic experiment, the bias is estimated by $\tilde D$, the average over folds of the estimated risk of the foldwise fit minus that of the full-data fit, which has $\EE\,\tilde D=\EE(\CV^{(k)}-\OO)$. We take $k=4$, $\lceil n^{0.25}\rceil$, $\lceil n^{0.5}\rceil$ and $\lceil n^{0.75}\rceil$, and draw $M=100$ independent replicates for each optimizer, $n$ and fold rule. The bias at each $n$ is the average of $\tilde D$, the variance is the sample variance of $\CV^{(k)}-\widehat\OO$, and slopes against $\log n$ are fitted by least squares with $95\%$ bootstrap intervals. If Theorem~\ref{thm: main} carries over, the slope should be $-1$ for the variance and $-2a$ for the squared bias, which, after the rounding in $\lceil n^a\rceil$, gives $0$, $-0.43$, $-0.98$ and $-1.49$.

\newcommand{\nnbvpanels}[1]{%
    \begin{subfigure}{0.48\linewidth}\centering
        \includegraphics[width=\linewidth]{fig/#1_K4.png}
        \caption{$k=4$}
    \end{subfigure}\hfill
    \begin{subfigure}{0.48\linewidth}\centering
        \includegraphics[width=\linewidth]{fig/#1_Kn025.png}
        \caption{$k=\lceil n^{0.25}\rceil$}
    \end{subfigure}\\[6pt]
    \begin{subfigure}{0.48\linewidth}\centering
        \includegraphics[width=\linewidth]{fig/#1_Kn05.png}
        \caption{$k=\lceil n^{0.5}\rceil$}
    \end{subfigure}\hfill
    \begin{subfigure}{0.48\linewidth}\centering
        \includegraphics[width=\linewidth]{fig/#1_Kn075.png}
        \caption{$k=\lceil n^{0.75}\rceil$}
    \end{subfigure}}

\begin{figure}[t]
\centering
\nnbvpanels{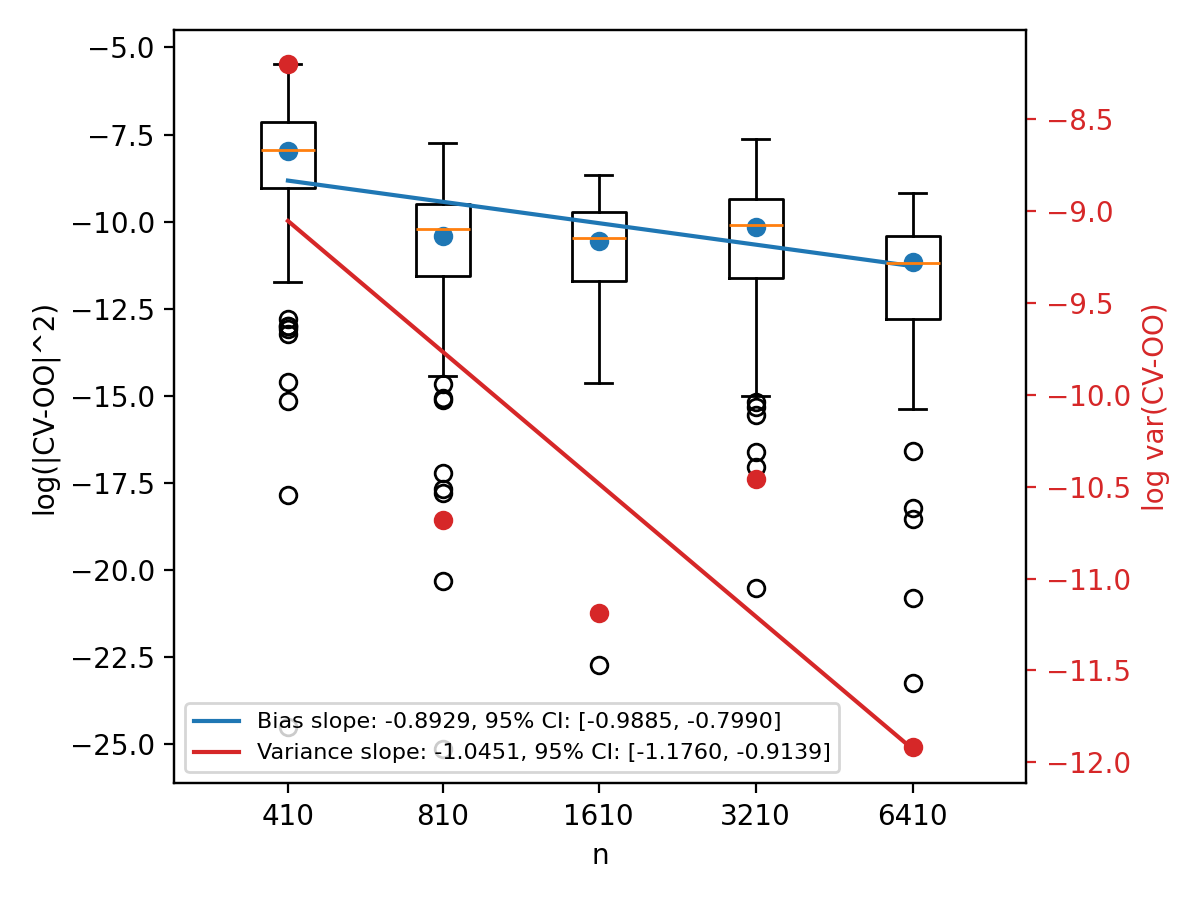}
\caption{The bias and variance of CV for a two-layer ReLU network with $h=5$, $\gamma=1/2$, $\sigma=0.1$, fitted by minibatch SGD with batch size $16$ to a training-loss target with $c=2$. Each subplot shows $2\log|\CV^{(k)}-\OO|$ against $n$ over $100$ replicates at each given $n$ on a log-log scale. Linear trends are fitted for the squared bias (blue), estimated by $\tilde D$, and the variance (red) on the log-log scale. Figure~\ref{fig: nn rates} in Appendix~\ref{app: nn} shows the same for GD.}
\label{fig: nn rates sgd2}
\end{figure}

\begin{table}[t]
\centering
\small
\setlength{\tabcolsep}{5pt}
\begin{tabular}{lc|cc|cc}
\hline
 & & \multicolumn{2}{c|}{Squared bias} & \multicolumn{2}{c}{Variance}\\
Optimizer & $k$ & slope & theory & slope & theory\\
\hline
GD  & $4$                     & $-0.09\ [-0.15,\,-0.02]$ & $0$    & $-0.76\ [-0.94,\,-0.59]$ & $-1$\\
    & $\lceil n^{0.25}\rceil$ & $-0.60\ [-0.66,\,-0.53]$ & $-0.5$ & $-1.18\ [-1.32,\,-1.06]$ & $-1$\\
    & $\lceil n^{0.5}\rceil$  & $-1.11\ [-1.25,\,-0.93]$ & $-1$   & $-1.04\ [-1.17,\,-0.89]$ & $-1$\\
    & $\lceil n^{0.75}\rceil$ & $-1.65\ [-2.13,\,-1.26]$ & $-1.5$ & $-0.97\ [-1.10,\,-0.85]$ & $-1$\\
\hline
SGD & $4$                     & $-0.38\ [-0.44,\,-0.31]$ & $0$    & $-1.16\ [-1.31,\,-1.00]$ & $-1$\\
    & $\lceil n^{0.25}\rceil$ & $-0.89\ [-0.99,\,-0.80]$ & $-0.5$ & $-1.05\ [-1.18,\,-0.91]$ & $-1$\\
    & $\lceil n^{0.5}\rceil$  & $-1.59\ [-3.11,\,-1.03]^{*}$ & $-1$ & $-0.87\ [-1.02,\,-0.73]$ & $-1$\\
    & $\lceil n^{0.75}\rceil$ & $-1.60\ [-2.76,\,0.54]^{*}$ & $-1.5$ & $-0.77\ [-0.92,\,-0.61]$ & $-1$\\
\hline
\end{tabular}
\caption{Slopes of the squared bias and variance lines against $\log n$ for the two-layer network with $\gamma=1/2$, from Figures~\ref{fig: nn rates sgd2} and~\ref{fig: nn rates}, with $95\%$ confidence intervals from $2000$ bootstrap resamples of the replicates within each $n$, and the slopes suggested by Theorem~\ref{thm: main}. ${}^{*}$The bias is not distinguishable from zero at most values of $n$, so this slope is not informative.}
\label{tab: nn slopes}
\end{table}

\paragraph{Results.}
Figure~\ref{fig: nn rates sgd2} shows the results for SGD, and Table~\ref{tab: nn slopes} collects the slopes for both optimizers. The bias is positive: cross-validation overestimates the risk of the full-data fit, as expected when each foldwise fit is trained on only $n(1-1/k)$ observations. For GD, the squared bias follows the suggested rates: for $k=4$ the slope is $-0.09$ and the bias does not vanish, and for $k=\lceil n^{0.5}\rceil$ and $k=\lceil n^{0.75}\rceil$ the intervals contain the targets; only for $k=\lceil n^{0.25}\rceil$ is the slope, $-0.60$, steeper than the target $-0.43$. For SGD, the squared bias decreases faster than suggested for $k=4$ and $k=\lceil n^{0.25}\rceil$, likely because the number of epochs needed to reach the training-loss target falls from about $35$ at $n=410$ to fewer than $2$ at $n=6410$, so the implicit regularization changes with the sample size; for larger $k$ the SGD bias is too small to estimate a slope. The variance decreases at close to the rate $n^{-1}$ in most cases, with flatter slopes for GD with $k=4$ and SGD with $k=\lceil n^{0.75}\rceil$. As for ridge and logistic regression, the squared bias dominates the error when $k$ is fixed, with a share of the mean squared error above $0.9$ at $n=6410$, and is a minor part when $k$ grows with $n$. These results suggest that the training-size mechanism behind the bias extends beyond convex estimators, but the setting is outside our theory and the evidence is limited to one architecture, one aspect ratio and five values of $n$.


\section{Concluding remarks}\label{sec: conclusion}
This paper develops a stability-based framework for understanding the accuracy of cross-validation as an estimator of the conditional prediction risk of the full-data fit. In proportional high dimensions, we establish that, for a broad class of smooth, strongly convex regularized empirical risk minimizers, the bias and estimation-error variance of $k$-fold cross-validation are of order $\widetilde O(k^{-1})$ and $\widetilde O(n^{-1})$, respectively, with matching polynomial lower bounds attained in high-dimensional ridge regression. These results reveal a fundamental distinction between classical and proportional high-dimensional asymptotics: while the estimation-error variance retains its classical $n^{-1}$ convergence rate, the training-size bias need not vanish for a fixed number of folds. Consequently, the conventional practice of using a small, fixed number of folds may warrant reconsideration in high-dimensional risk estimation. Up to logarithmic factors, our results identify $k\asymp\sqrt n$ as the critical polynomial fold-number scale for attaining the worst-case $n^{-1}$ MSE rate, up to logarithmic factors.

Beyond these quantitative results, our analysis highlights the importance of distinguishing parameter stability, prediction-risk stability, and centered prediction-loss stability. In proportional high dimensions, deleting a single observation can induce a nonvanishing parameter perturbation, yet its effects on prediction risk and centered prediction losses occur at two different vanishing scales. By exploiting the directional structure of observation-deletion perturbations, we establish stability bounds that cannot be obtained directly from conventional parameter stability arguments. The general framework developed in Section \ref{sec: master thm} is not restricted to regularized empirical risk minimization or to a particular dimensional regime, and may therefore provide a useful starting point for analyzing cross-validation in other statistical learning problems.

There are several open directions worth exploring in subsequent work. First, extending the analysis to nonsmooth problems, weakly convex objectives, and nonconvex learning algorithms would substantially broaden the applicability of our results. The numerical experiments on neural networks suggest that similar bias and variance behavior may arise beyond the estimator class considered here, although a theoretical explanation remains to be developed. Second, the characterization of training-size bias motivates the development of bias-correction procedures that attain comparable statistical accuracy with fewer model fits. Finally, our analysis concerns prediction-risk estimation for a prescribed fitting rule rather than the selection of data-dependent hyperparameters. Understanding how the identified bias and variance mechanisms affect hyperparameter selection, and how statistical accuracy should be balanced against computational cost when choosing the number of folds are also important directions for future research.

\newpage
\appendix

\section{Detailed Proof}

\subsection{Single-observation perturbation: proof of Lemma \ref{lem: loo param stability} and \ref{lem: loo approx}}
\paragraph{Proof of Lemma \ref{lem: loo param stability}}
\begin{proof}
    By the smoothness we have the first order conditions of $\hb_{j+1:n}$ and $\hb_{j:n}$:
    \begin{align*}
        \sum_{i\geq j+1}\nabla\ell_i(\hb_{j+1:n}) + \lambda \nabla r(\hb_{j+1:n}) &= \bzero,\\
        \sum_{i\geq j}\nabla\ell_i(\hb_{j:n}) + \lambda \nabla r(\hb_{j:n}) &= \bzero.
    \end{align*}
    By subtracting one from the other and using the Leibnitz formula,
    \[
        \bar{\bH}_{j:n}(\hb_{j+1:n} - \hb_{j:n}) = \nabla \ell_{j}(\hb_{j+1:n}),\label{eq: param stability Leibnitz}\numberthis
    \]
    where $\bar{\bH}_{j:n} := \int_0^1 \bH_{j:n}(t\hb_{j+1:n}+(1-t)\bH_{j:n})dt$ is the average Hessian between $\hb_{j+1:n}$ and $\hb_{j:n}$. Since the objective is $\nu$-strongly convex, $\bar{\bH}_{j:n}$ is positive definite with $\lambda_{\min}(\bar{\bH}_{j:n})\geq \nu$. We then have
    \[
        \hb_{j+1:n} - \hb_{j:n} =  \bar{\bH}_{j:n}^{-1} \nabla \ell_{j}(\hb_{j+1:n}) \numberthis\label{eq: leave one out exact},
    \]
    so
    \[
        \norm{\|\hb_{j+1:n} - \hb_{j:n} \|_2}_{L_q} \leq \nu^{-1}\norm{ \|\nabla \ell_{j}(\hb_{j+1:n})\|_2 }_{L_q}\leq \frac{C_{\ell 2}}{\nu}.
    \]
    Note that, if we re-arrange the terms in \eqref{eq: param stability Leibnitz}, we can derive an alternative form for $ \hb_{j+1:n} - \hb_{j:n}$:
    \[
         \hb_{j+1:n} - \hb_{j:n} = \bar{\bH}_{j+1:n}^{-1} \nabla \ell_{j}(\hb_{j:n}) \numberthis\label{eq: bdelta_j alternative},
    \]
    where $\bar{\bH}_{j+1:n} := \int_0^1 \bH_{j+1:n}(t\hb_{j+1:n}+(1-t)\bH_{j:n})dt$. Both expressions will be used in later analysis.
\end{proof}
\paragraph{Proof of Lemma \ref{lem: loo approx}}
\begin{proof}
    By definition and \eqref{eq: leave one out exact}, we have
    \begin{align*}
        \tbdelta_j - \bdelta_j &= \left[\bar{\bH}_{j+1:n}^{-1} - \bH_{j+1:n}^{-1}(\hb_{j+1:n})\right]\nabla\ell_j(\hb_{j:n})\\
        &= \bar{\bH}_{j+1:n}^{-1} \int_0^1 \left[\bar{\bH}_{j+1:n} - \bH_{j+1:n}(\hb_{j+1:n})\right] dt \bH_{j+1:n}^{-1}(\hb_{j+1:n}) \nabla\ell_j(\hb_{j:n})\\
        &= \bar{\bH}_{j+1:n}^{-1} \int_0^1 \bDelta_{H,j}(t)\tbdelta_j dt,
    \end{align*}
    so
    \begin{align*}
        \norm{\|\tbdelta_j - \bdelta_j\|_2}_{L_4} &\leq \nu^{-1} \norm{\| \int_0^1 \bDelta_{H,j}(t)\tbdelta_j dt \|_2}_{L_4}\\
        &\leq \nu^{-1} \int_0^1 \norm{\|\bDelta_{H,j}(t)\tbdelta_j\|_2}_{L_4}dt\\
        &\leq \frac{C_H}{\nu\sqrt{n}}\polylog(n).
    \end{align*}
\end{proof}

\subsection{Proof of Theorem \ref{thm: main}}\label{ssec: proof: thm: main}

It follows from Assumption \ref{assum: phi} immediately that
\begin{align*}
    \|\|\EE_0\nabla \phi_0(\bxi_j(t))\|_2\|_{L_4}
    &= \|\EE_0\nabla\phi_0(\bxi_j(t))^\top \EE_0\nabla\phi_0(\bxi_j(t))\|_{L_2}^{\frac12}\\
    &\leq \|\EE_0\nabla\phi_0(\bxi_j(t)) \nabla\phi_0(\bxi_j(t))^\top\|_{L_2}^{\frac12}\\
    &\leq  \frac{C_{\phi_1}}{\sqrt{n}}.\numberthis\label{eq: nabla R norm}
\end{align*}

Similar to \eqref{eq: nabla R norm}, it follows immediately from Assumption \ref{assum: ell} that 
\[
    \norm{\|\EE_j\nabla\ell_j(\hb_{j:n})\|_2}_{L_4}\leq \frac{C_{\ell 1}}{\sqrt{n}}. \numberthis\label{eq: nabla Eell norm}
\]
These two bounds will be used later.

\paragraph{Conditional Variance}
The conditional variance bound is already in Assumption \ref{assum: phi}-3.

\paragraph{Risk Stability}
Recall the goal is to bound $\norm{R(\hb_S) - R(\hb_{S\backslash \{i\}})}_{L_2}$, where $R(\bbeta) = \EE\phi_0(\bbeta)$ is the expected prediction risk evaluated at $\bbeta$. For notational simplicity we only prove the special case $S=[n], i=1$, while the general cases have almost identical proof. Write $\bdelta_1 = \hb_{/1}-\hb$:

\[
     R(\hb_{/1}) - R(\hb) = \nabla R(\hb_{/1})^\top\bdelta_1 + \frac12 \bdelta_1^\top \bar{\nabla^2 R}\bdelta_1,
\]
where $\bar{\nabla^2 R} = \int_0^1 2(1-t)\nabla^2 R(t\hb+(1-t)\hb_{/1})dt$, so that
\[
    \norm{R(\hb) - R(\hb_{/1})}_{L_2}\leq \norm{\nabla R(\hb_{/1})^\top\bdelta_1}_{L_2} + \frac12\norm{\bdelta_1^\top \bar{\nabla^2 R}\bdelta_1}_{L_2}.
\]
For the linear term, let 
    \[
        \tbdelta_1:=\bH_{/1}^{-1}(\hb_{/1})\nabla \ell_1(\hb),
    \]
    then
    \[
        \norm{\nabla R(\hb_{/1})^\top\bdelta_1}_{L_2}
        \leq \norm{\nabla R(\hb_{/1})^\top\tbdelta_1}_{L_2}
        + \norm{\nabla R(\hb_{/1})^\top(\bdelta_1 - \tbdelta_1)}_{L_2}.
    \]
    By independence,
    \begin{align*}
        \EE [\nabla R(\hb_{/1})^\top\tbdelta_1]^2
        &= \EE \nabla R(\hb_{/1})^\top \bH_{/1}^{-1}(\hb_{/1})[\EE_1 \nabla\ell_1(\hb)\nabla\ell_1(\hb)^\top]\bH_{/1}^{-1}(\hb_{/1})\nabla R(\hb_{/1})\\
        &\leq \nu^{-2} \norm{\|\nabla R(\hb_{/1})\|_2}_{L_4}^2 \norm{\|\EE_1 \nabla\ell_1(\hb)\nabla\ell_1(\hb)^\top\|_{\rm op}}_{L_2}\\
        &\leq \frac{C_{\phi 1}^2C_{\ell 1}^2}{n^2\nu^2}.
    \end{align*}
    The first line uses tower rule, and the last line uses Assumption \ref{assum: phi} to bound $\norm{\|\nabla R(\hb_{/1})\|_2}_{L_4}$ and Assumption \ref{assum: ell} to bound $\norm{\|\EE_1 \nabla\ell_1(\hb)\nabla\ell_1(\hb)^\top\|_{\rm op}}_{L_2}$. Next,
    \begin{align*}
        \EE[\nabla R(\hb_{/1})^\top(\bdelta_1 - \tbdelta_1)]^2
        &\leq \norm{\|\nabla R(\hb_{/1})\|_2}_{L_4}^2  \norm{ \|\bdelta_1-\tbdelta_1\|_2 }_{L_4}^2 \\
        &\leq \frac{C_{\phi 1}^2C_H^2\polylog(n)}{n^2\nu^2},
    \end{align*}
    where the last inequality uses Assumption \ref{assum: phi} again, and Lemma \ref{lem: loo approx} to bound $\norm{ \|\bdelta_1-\tbdelta_1\|_2 }_{L_4}$. 
    For the quadratic term, using Lemma \ref{lem: loo param stability} and Assumption \ref{assum: phi} we have
    \begin{align*}
       \EE\left[
    \bdelta_1^\top
    \bar{\nabla^2R}\bdelta_1
    \right]^2
    \le
    \|\bdelta_1\|_{L_8}^4
    \|\bar{\nabla^2R}\|_{L_4}^2
    \le
    \frac{C_{\ell_2}^4C_R^4}{n^2\nu^4}.
    \end{align*}
    Inserting the linear term and quadratic term back, we have
    \[
        \norm{R(\hb) - R(\hb_{/1})}_{L_2}\leq \frac{C_1\polylog(n)}{n},
    \]
    where
    \[
        C_1 = \nu^{-1}C_{\phi1}(C_{\ell 1} + C_H) + 0.5\nu^{-2}C_{\ell 2}^2 C_R^2,
    \]
    assuming $\polylog(n)\geq 1$.
\paragraph{Centered Prediction error stability}
Recall the goal is to bound $\norm{g_0(\hb_{S}) - g_0(\hb_{S\backslash i})}_{L_2}$ for $i\in S\subset[n]$ with $|S|\geq \lfloor\frac{n}{2}\rfloor$, where $g_0(\bbeta) = \phi_0(\bbeta) - R(\bbeta)$ captures the perturbation of the prediction error around its center. Again we only prove $i=1, S=[n]$ case. Using Taylor expansion,
\begin{align*}
    \phi_0(\hb) - \phi_0(\hb_{/1}) &= \bar{\nabla\phi_0}^\top\bdelta_1,\\
    R(\hb) - R(\hb_{/1}) = \bar{\nabla R}^\top\bdelta_1,
\end{align*}
where $\bar{\nabla\phi_0} = \int_0^1 \nabla \phi_0(t\hb+(1-t)\hb_{/1})dt $ and $\bar{\nabla R} = \EE_0 \bar{\nabla\phi_0}$. Write $\bd_0 = \bar{\nabla\phi_0} - \bar{\nabla R} $:
\begin{align*}
    \norm{g_0(\hb) - g_0(\hb_{/1})}_{L_2}
    &= \norm{\bd_0^\top\bdelta_1}_{L_2}\\
    &=\sqrt{\EE \left[ \bdelta_1^\top\left(\EE_0\bd_0\bd_0^\top\right) \bdelta_1 \right]}\\
    &\leq \norm{\bdelta_1}_{L_4} \norm{\EE_0\bd_0\bd_0^\top}_{L_2}^{\frac12}.
\end{align*}
Write $\bxi(t) = t\hb+(1-t)\hb_{/1}$:
\begin{align*}
    \EE_0\bd_0\bd_0^\top
    &= \EE_0 \left(\int_0^1 \nabla \phi_0(\bxi(t)) - \nabla R(\bxi(t))  dt\right) \left(\int_0^1 \nabla \phi_0(\bxi(t)) - \nabla R(\bxi(t))  dt\right)^\top\\
    &\leq \EE_0 \int_0^1 (\nabla \phi_0(\bxi(t)) - \nabla R(\bxi(t))) (\nabla \phi_0(\bxi(t)) - \nabla R(\bxi(t)))^\top dt\\
    &=\int_0^1 \cov_0( \nabla \phi_0(\bxi(t)) )dt\\
    &\leq \int_0^1 \EE_0 \nabla \phi_0(\bxi(t))  \nabla \phi_0(\bxi(t))^\top dt\\
    \norm{ \| \EE_0\bd_0\bd_0^\top \| }_{L_2} 
    &\leq \int_0^1 \norm{ \| \EE_0 \nabla \phi_0(\bxi(t))  \nabla \phi_0(\bxi(t))^\top \| }_{L_2} dt\\
    &\leq \frac{C_{\phi1}^2}{n}.
\end{align*}
The last line uses Assumption \ref{assum: phi}. Combining with Lemma \ref{lem: loo param stability} we have
\[
   \norm{g_0(\hb_{S}) - g_0(\hb_{S\backslash i})}_{L_2}
   \leq \frac{C_2}{\sqrt{n}},
\]
where $C_2 = \nu^{-1}C_{\phi_1}C_{\ell 2}$.

\subsection{Proof of Theorem \ref{thm: sharpness}}\label{ssec: proof: thm: sharpness}

Let $\hb_n$ be the ridge estimator in Example \ref{ex: ridge}, and $\hb_{\alpha| n}$ be the same estimator but trained on only $\alpha n $ samples. Note that $\hb_{\alpha, n}\neq \hb_{\alpha n}$ as the scalings of $\bx$ also changes with n. Assume $\bx_i\sim N(\bzero,n^{-1}\bI_p), \beps\sim N(\bzero,\sigma^2 \bI_n)$, and $n^{-1}\|\bbeta^*\|_2^2 \leq \tau<\infty, \lambda \in [\lambda_1, \lambda_2]\subset (0,+\infty)$. Use square loss for both loss and test function $\ell = \phi = (y-z)^2$. Define 
\[
R_n(\alpha):=\EE (y_0 - \bx_0^\top\hb_{\alpha|n})^2
\]
and 
\[
R(\alpha)  = \lim_{n,p\to\infty} R_n(\alpha).
\]

\begin{proof}
We treat the bias and variance separately.

\paragraph{Bias.}

For $\alpha\in(0,1]$, let $\bX_\alpha\in\RR^{\lfloor\alpha n\rfloor\times p}$
have iid $N(0,n^{-1})$ entries and write
\[
\bS_\alpha=\bX_\alpha^\top \bX_\alpha.
\]
Define
\[
q_\alpha(\lambda)
=
\lim_{n,p\to\infty}
\frac1p \EE\tr(\bS_\alpha+\lambda \bI_p)^{-1}.
\]
For ridge regression, the Marchenko-Pastur equation \citep{Marcenko_1967} is 
\[
\lambda\gamma q_\alpha^2
+
(\lambda+\alpha-\gamma)q_\alpha
-1=0,
\]
so
\[
q_\alpha(\lambda)
=
\frac{
-(\lambda+\alpha-\gamma)
+
\sqrt{(\lambda+\alpha-\gamma)^2+4\lambda\gamma}
}{
2\lambda\gamma
}.
\]
Hence $q_\alpha$ is analytic jointly in $(\alpha,\lambda)$ in a
neighborhood of $\alpha=1$.

The prediction risk for high dimensional ridge regression was established in \citep{dobriban2018high}:
\[
R(\alpha)
=
\sigma^2
-\lambda^2\tau\,\partial_\lambda q_\alpha(\lambda)
+
\sigma^2\gamma
\left[
q_\alpha(\lambda)
+
\lambda\partial_\lambda q_\alpha(\lambda)
\right].\label{eq: R for ridge}\numberthis
\]
Thus $R$ is $\cC^2$ near $\alpha=1$.

Since the held-out observations in $I_k$ are independent from
$\hb_{/I_k}$, whose training sample size equals
$n-m=n(1-k^{-1})$ and having the same distribution as $\hb_{1-k^{-1}|n}$, we have
\[
 \EE \CV^{(k)}
=
R_n\!\left(1-\frac1k\right),
\qquad
 \EE \OO
=
R_n(1).
\]

Next we show that 
\[
R_n(\alpha) = R(\alpha) + O(\frac1n)
\label{eq: asymp R_n}\numberthis
\]

To prove this approximation, put $a_n=\lfloor\alpha n\rfloor/n$,
$\bA_\alpha=(\bS_\alpha+\lambda\bI_p)^{-1}$,
$t=p^{-1}\tr\bA_\alpha$, and $m=\EE t$, with primes denoting
$\lambda$ derivatives. Gaussian integration by parts,
$\EE[X_{ij}f]=n^{-1}\EE[\partial_{ij}f]$, and
$\bS_\alpha\bA_\alpha=\bI_p-\lambda\bA_\alpha$ give the exact identity
\[
\lambda\gamma_n m^2+(\lambda+a_n-\gamma_n)m-1
=\frac{m+\lambda m'}n-\lambda\gamma_n\var(t).
\label{eq: finite resolvent equation}\numberthis
\]
Indeed, apply integration by parts to
$p^{-1}\sum_{ij}X_{ij}(\bX_\alpha\bA_\alpha)_{ij}$;
the two derivative terms are
$-(np)^{-1}\EE\tr(\bS_\alpha\bA_\alpha^2)$ and
$-(np)^{-1}\EE[\tr(\bS_\alpha\bA_\alpha)\tr\bA_\alpha]$.
For $r=1,2$, Gaussian Poincar\'e and direct differentiation yield
\[
\var\!\left(p^{-1}\tr\bA_\alpha^r\right)
\le\frac{4r^2}{np^2}\EE\tr(\bS_\alpha\bA_\alpha^{2r+2})
=O(n^{-2}).
\]
Also $|m^{(j)}|\le j!\lambda^{-j-1}$ for $j\le2$.
Consequently the right side of
\eqref{eq: finite resolvent equation} and its $\lambda$ derivative
are $O(n^{-1})$ (use Cauchy--Schwarz for
$\partial_\lambda\var(t)=2\cov(t,t')$).
Let $q_n$ be the positive root of the corresponding quadratic
with right side zero. Its derivative with respect to its argument is
\[
2\lambda\gamma_n q_n+\lambda+a_n-\gamma_n
=\sqrt{(\lambda+a_n-\gamma_n)^2+4\lambda\gamma_n},
\]
which is bounded away from zero. Factoring the quadratic, and then
differentiating its equation, therefore gives
$m-q_n=O(n^{-1})$ and $m'-q_n'=O(n^{-1})$.
All bounds are uniform for $\alpha$ near $1$ and
$\lambda\in[\lambda_1,\lambda_2]$.
Finally, rotational invariance and conditioning on the training design give
\[
R_n(\alpha)=\sigma^2-\lambda^2\tau_n m'
+\sigma^2\gamma_n(m+\lambda m').
\]
The rate assumptions and smooth dependence of $q_n$ on $(a_n,\gamma_n)$
now imply \eqref{eq: asymp R_n} uniformly as claimed.
Therefore
\[
 \EE(\CV^{(K)}-\OO)
=
R\!\left(1-\frac1K\right)-R(1)
+
O(n^{-1}).
\]
Taylor expansion at $\alpha=1$ yields
\[
R\!\left(1-\frac1K\right)-R(1)
=
-\frac{R'(1)}{K}
+
\frac{R''(1)}{2K^2}
+
O(K^{-3}),
\]
hence
\[
\EE(\CV^{(K)}-\OO)
=
-\frac{R'(1)}{K}
+
O(K^{-2}+n^{-1}).
\]
If $R'(1)\neq0$, the remainder is
$o(k^{-1})$, and therefore
\[
\left| \EE(\CV^{(K)}-\OO)\right|=\Theta(k^{-1}).
\]

\paragraph{A useful representation of $\CV^{(K)}$.}

Let
\[
\bA=(\bX^\top \bX+\lambda \bI_p)^{-1},
\qquad
\bH=\bX \bA \bX^\top,
\qquad
\bM=\bI_n-\bH.
\]
For fold $I_k$, write
\[
\bH_{kk}=\bX_k\bA\bX_k^\top.
\]
The standard block-deletion identity for a linear smoother gives
\[
\by_k-\bX_k\hb_{/I_k}
=
(\bI_m-\bH_{kk})^{-1}(\bM\by)_k.
\]
Define
\[
\bQ_k=(\bI_m-\bH_{kk})^{-1},
\qquad
\bQ=\diag(\bQ_1,\ldots,\bQ_K),
\qquad
\bG=\bQ\bM.
\]
Then
\[
\CV^{(K)}=\frac1n\|\bG\by\|_2^2.
\label{eq: CV_K_useful_rep}\numberthis
\]

By Woodbury matrix inverse formula, 
\[
\bQ_k
=
\bI_m+\bX_k\bA_{-k}\bX_k^\top,
\qquad
\bA_{-k}
=
(\bX_{-k}^\top \bX_{-k}+\lambda \bI_p)^{-1}.
\]
Therefore
\[
\|\bQ_k\|_{\rm op}
\le
1+\lambda^{-1}\|\bX_k\|_{\rm op}^2
\le
1+\lambda^{-1}\|\bX\|_{\rm op}^2.
\]
Since $\bQ$ is block diagonal,
\[
\|\bQ\|_{\rm op}
=
\max_k\|\bQ_k\|_{\rm op} \leq 1+\lambda^{-1}\|\bX\|_{\rm op}^2.
\]
Moreover since $\|\bM\|_{\rm op}\le1$, 
\[
\|\bG\|_{\rm op}
\le
1+\lambda^{-1}\|\bX\|_{\rm op}^2.
\label{eq: sharpness: norm of G}\numberthis
\]
This bound is uniform in $K$.

From \eqref{eq: CV_K_useful_rep},
\[
\CV^{(K)}
=
\frac1n(\bX\bbeta^\star+\beps)^\top \bG^\top \bG(\bX\bbeta^\star+\beps).
\]
On the other hand,
\[
\hb-\bbeta^\star
=
-\lambda \bA\bbeta^\star+\bA\bX^\top\beps,
\]
so, with
\[
\bT=\bX \bA^2\bX^\top,
\]
\[
\OO
=
\sigma^2
+
\frac{\lambda^2}{n}(\bbeta^\star)^\top \bA^2\bbeta^\star
-
\frac{2\lambda}{n}
(\bbeta^\star)^\top \bA^2\bX^\top\beps
+
\frac1n\beps^\top \bT\beps.
\]
Hence
\[
\CV^{(K)}-\OO
=
C_\bX+2\ba_\bX^\top\beps+\beps^\top \bB_\bX\beps,
\]
where
\begin{align*}
    C_\bX &:= -\sigma^2 + \frac1n \|\bG\bX\bbeta^*\|^2 - \frac{\lambda^2}{n}\| (\bX^\top\bX+\lambda\bI_p)^{-1}\bbeta^* \|^2
    \\
    \bB_\bX
    &:=
    \frac1n(\bG^\top \bG-\bT),
    \\
    \ba_\bX&:=
    \frac1n
    \left(
    \bG^\top \bG\bX\bbeta^\star
    +
    \lambda \bX \bA^2\bbeta^\star
    \right).
\end{align*}

\paragraph{Uniform lower bound.}
Since $\beps|\bX\sim N(\bzero,\sigma^2\bI_n)$,
\[
\var(\CV^{(K)}-\OO\mid \bX)
=
4\sigma^2\|\ba_\bX\|_2^2
+
2\sigma^4\tr(\bB_\bX^2).
\label{eq: 3.1}\numberthis
\]
From \eqref{eq: 3.1},
\[
\var(\CV^{(K)}-\OO)
\ge
2\sigma^4 \EE\tr(\bB_\bX^2)
=
\frac{2\sigma^4}{n^2}
 \EE\tr\!\left\{(\bG^\top \bG-\bT)^2\right\}.
\label{eq: conditional variance lower bound}\numberthis
\]

Since $\bQ$ is block diagonal and
$\bM_{kk}=\bI_m-\bH_{kk}$, its $k$th diagonal block satisfies
\[
\bG_{kk}=\bQ_k\bM_{kk}
=(\bI_m-\bH_{kk})^{-1}(\bI_m-\bH_{kk})=\bI_m.
\]
Thus $G_{ii}=1$ for every $i\in I_k$, and the folds partition all observations.
Hence
\[
(\bG^\top \bG)_{ii}
=
\sum_{j=1}^nG_{ji}^2
\ge1.
\]
Also
\[
\|\bT\|_{\rm op}
=
\max_{s\ge0}\frac{s}{(s+\lambda)^2}
\le
\frac1{4\lambda}.
\]
Thus, if $\lambda1/4$,
\[
(\bG^\top \bG-\bT)_{ii}
\ge
1-\frac1{4\lambda}
=:d_0>0.
\]
Consequently,
\[
\tr\!\left\{(\bG^\top \bG-\bT)^2\right\}
\ge
\sum_{i=1}^n
(\bG^\top \bG-\bT)_{ii}^2
\ge
nd_0^2.
\]
Using \eqref{eq: conditional variance lower bound},
\[
\var(\CV^{(K)}-\OO)
\ge
\frac{2\sigma^4d_0^2}{n}.
\label{eq: cv variance lower bound}\numberthis
\]
This lower bound is also uniform in $K$.

By \eqref{eq: cv variance lower bound},
\[
\var(\CV^{(K)}-\OO)
\ge
\frac{C_0}{n},
\qquad
2\le K\le n.
\]
\end{proof}

\begin{remark}[When the leading bias vanishes]\label{rmk: R'(1)}
Write $\tau=\lim_{n\to\infty}n^{-1}\|\bbeta^\star\|_2^2$.
The risk formula in the proof is
\[
R(\alpha)=\sigma^2-\lambda^2\tau\,\partial_\lambda q_\alpha
+\sigma^2\gamma(q_\alpha+\lambda\partial_\lambda q_\alpha).
\]
Set
\[
a=\lambda+1-\gamma,\qquad
d=\sqrt{a^2+4\lambda\gamma},\qquad
q=\frac{d-a}{2\lambda\gamma}.
\]
Differentiating the Marchenko--Pastur equation gives
\[
\left.\partial_\alpha q_\alpha\right|_{\alpha=1}=-\frac qd,
\qquad
\left.\partial_\lambda\partial_\alpha q_\alpha\right|_{\alpha=1}
=\frac{q}{d^2}E,\qquad
E:=1+\gamma q+\frac{\lambda+1+\gamma}{d}.
\]
Therefore
\[
R'(1)=\frac{q}{d^2}
\left[(\sigma^2\gamma\lambda-\lambda^2\tau)E-\sigma^2\gamma d\right].
\label{eq: explicit risk derivative}\numberthis
\]
Equivalently,
\[\begin{aligned}
R'(1)=\frac{d-a}{2\lambda\gamma d^2}\Bigg[&
(\sigma^2\gamma\lambda-\lambda^2\tau)
\left(1+\frac{d-a}{2\lambda}+\frac{\lambda+1+\gamma}{d}\right)
-\sigma^2\gamma d\Bigg].
\end{aligned}
\]
Using the identity
\[
\lambda E-d=\frac{(\lambda+\gamma-1)(d+a)}{2d},
\]
and $q,d,E>0$, define
\[
\tau_{\mathrm{crit}}
=\frac{\sigma^2\gamma(\lambda+\gamma-1)(d+a)}{2\lambda^2dE}.
\]
Then \eqref{eq: explicit risk derivative} becomes
$R'(1)=\lambda^2qE d^{-2}(\tau_{\mathrm{crit}}-\tau)$.
Assuming $\sigma^2>0$, $\gamma>0$, and $\tau\ge0$, we obtain:
\begin{itemize}
\item If $\lambda+\gamma<1$, then $R'(1)<0$ for every $\tau\ge0$.
\item If $\lambda+\gamma=1$, then $R'(1)=0$ exactly when $\tau=0$;
otherwise $R'(1)<0$.
\item If $\lambda+\gamma>1$, then
\[
\begin{aligned}
R'(1)>0&\iff\tau<\tau_{\mathrm{crit}},\\
R'(1)=0&\iff\tau=\tau_{\mathrm{crit}},\\
R'(1)<0&\iff\tau>\tau_{\mathrm{crit}}.
\end{aligned}
\]
\end{itemize}
Thus $R'(1)=0$ requires an exact cancellation and is not the generic case.
Under the approximation assumptions in the proof, when $R'(1)\ne0$
and $k\to\infty$ with $k=o(n)$,
\[
\left|\EE(\CV^{(k)}-\OO)\right|=\Theta(k^{-1}).
\]
When $R'(1)=0$, the $k^{-1}$ term vanishes and instead
\[
\EE(\CV^{(k)}-\OO)=O(k^{-2}+n^{-1}).
\]
\end{remark}

\subsection{Proof of Lemma \ref{lem: subG and subE}}\label{ssec: proof: lem: subG and subE}

    \begin{itemize}
        \item $\forall \|\ba\|_2\leq 1, \bx_i^\top\ba =   \frac{1}{\sqrt{n}}\bz_i^\top\bSigma^\frac12\ba$ is a sum of independent  subGaussian random variables and is therefore sub-Gaussian with variance proxy $\frac{K^2}{n} \|\bSigma^\frac12\ba\|^2\leq \frac{C_\Sigma K^2}{n}$. By standard subGaussian moment bounds,$\forall q \leq 4\vee 4s,$
        \[
            \|\bx_i^\top\ba\|_{L_q} \leq \sqrt{\frac{C_\Sigma K^2 q}{n}}\leq 2K\sqrt{\frac{C_\Sigma (s\vee 1)}{n}}.
        \]
        Next, $\forall j\leq m, q\leq 16$,
        \[
        \|\bX_{j+1:n}\|\leq \|\bX\| = \sup_{\bu\in \mathbb{S}^{n-1}\\ \bv\in \mathbb{S}^{p-1}} |\bu^\top\bX\bv|
        \]
        For arbitrary $\bu\in \mathbb{S}^{n-1}, \bv\in \mathbb{S}^{p-1}$, 
        \begin{align*}
            \bu^\top\bX\bv = \sum_{i\in[n]}u_i \bx_i^\top\bv,
        \end{align*}
        where the summands are independent and centered  $u_i^2 \frac{C_\Sigma K^2}{n}$sub-Gaussian, therefore $\bu^\top\bX\bv $ is $\frac{C_{\Sigma}K^2}{n}-$subGaussian. Take two $\frac14-$ nets $\mathcal{N}_n\subset \mathbb{S}^{n-1}$ and $\mathcal{N}_p\subset \mathbb{S}^{p-1}$, with $|\mathcal{N}_n|\leq 3^{2n}$ and $|\mathcal{N}_p|\leq 3^{2p}$, the standard epsilon-net argument gives
        \begin{align*}
            \|\bX\|_{op} \leq 2 \max_{\bu\in \mathcal{N}_n, \bv\in \mathcal{N}_p} |\bu^\top\bX\bv|.
        \end{align*}
        Using a union bound over standard subGaussian tail probability yields
        \[
            \PP\left(\|\bX\|_{op}>C\sqrt{\frac{C_\Sigma K^2 (n+p+t)}{n}}\right)\leq 2{\rm e}^{-ct}, \quad \forall t\geq 0
        \]
        for some absolute constant $C>0$. Since $p/n \leq \gamma$, we have
        \[
            \PP\left(\|\bX\|_{op}>  CK\sqrt{C_\Sigma(1+\gamma)}+CK\sqrt{\frac{C_\Sigma}{n}t}\right)\leq 2{\rm e}^{-ct}, \quad \forall t\geq 0.
        \]
        integrating over the tail gives
        \[
            \norm{\|\bX\|_{op}}_{L_q} \leq CK\sqrt{C_\Sigma(1+\gamma)} + C'K\sqrt{\frac{C_\Sigma}{n}q}\leq CK\sqrt{C_\Sigma(1+\gamma)}+C'K\sqrt{\frac{16C_\Sigma}{n}}\leq  CK\sqrt{C_\Sigma(18+2\gamma)},
        \]
        for $q\leq 16$ and $n\geq 2$. The last inequality uses $\sqrt{a}+\sqrt{b}\leq \sqrt{2(a+b)}$ to simplify the expression.
        
        Finally, for the infinity norm, let $\ba_k^\top$ be the kth row of $\bA$ and we have $\|\ba_k\| = \|\bA \be_k\|\leq 1$. Hence, $(\bA\bx_i)_k  = \ba_k^\top\bx_i$ is $\frac{C_\Sigma K^2}{n}-$subGaussian. By standard concentration of subgaussian variables (not necessarily independent),
        \[
            \PP(\|\bA\bx_i\|_{\infty}>t)\leq \sum_{k\in[p]}\PP( |\ba_k^\top\bx_i|\geq t )\leq 2p {\rm e}^{-\frac{cnt^2}{C_\Sigma K^2}}. 
        \]
        Integrating over the tail gives
        \[
            \norm{\|\bA\bx_i\|_{\infty}}_{L_q} \leq CK\sqrt{\frac{C_\Sigma (\log(2p)+q)}{n}}.
        \]
        For $q\leq 16$ we have (after enlarging the absolute constant $C$)
        \[
            \norm{\|\bA\bx_i\|_{\infty}}_{L_q} \leq CK\sqrt{\frac{C_\Sigma}{n}} + CK\sqrt{\log(n)}.
        \]
        We conclude that all three conditions of Assumption \ref{assumB: x} are satisfied with $C_x = \max\{4C_\Sigma K^2(s\vee 1), CK\sqrt{C_\Sigma(18+2\gamma)}, C^2 K^2 C_\Sigma\}$.
        
        \item Fix $\ba\in\SS^{p-1}$ and let $\bb = \bSigma^{\frac12}\ba$. Then 
        \[
            \bx_i^\top\ba = \frac{1}{\sqrt{n}} \sum_{j=1}^p z_{ij}b_j,
        \]
        where the summands $z_{ij}b_j$ are zero-mean, independent, $K|b_k|-$sub-exponential. By lemma \ref{lem: bernstein moments},
        \[
            \norm{\bx_i^\top\ba}_{L_q} \leq \frac{CK}{\sqrt{n}}[\sqrt{\|\bb\|_2 + q \|\bb\|_{\infty}}]\leq \frac{CKq}{\sqrt{n}}\|\bb\|_2\leq \frac{\sqrt{C_\Sigma}CKq}{\sqrt{n}}.
        \]
        Since we only need $q\leq 4(s\vee1)$, we have
        \[
            \norm{\bx_i^\top\ba}_{L_q} \leq \frac{C}{\sqrt{n}}.
        \]
        
        To bound $\norm{\|\bX_{j:n}\|_{\rm op}}_{L_q}$, we only need to bound $\norm{\|\bX\|_{\rm op}}_{L_q}$ since the norm is non-increasing in $j$. Let $\bZ=(\bz_1,...,\bz_n)^\top$, then
        \[
            \|\bX\| = \frac{1}{\sqrt{n}}\|\bZ\bSigma^{\frac12}\|\leq \sqrt{\frac{C_\Sigma}{n}}\|\bZ\|.
        \]
        By Proposition 1.16 of \citet{dai2023quant}),
        \[
            \norm{\|\bZ\|_{\rm op}}\leq CKq(\sqrt{n}+\sqrt{p}),
        \]
        therefore 
        \[
            \norm{\|\bX_{j:n}\|_{\rm op}}_{L_q}\leq \norm{\|\bX\|_{\rm op}}_{L_q}\leq CKq\sqrt{C_\Sigma}(1+\sqrt{\gamma}).
        \]
        Finally, fix $\bA\in\RR^{p\times p}$ with $\|\bA\|=1$, we bound $\|\bA\bx_i\|_{\infty} = \frac{1}{\sqrt{n}}\|\bA\bSigma^{\frac12}\bz_i\|_\infty$. Define
\[
    \bB:=\bA\bSigma^{1/2},
\]
and let $\bb_k^\top:=\be_k^\top\bB$ denote the $k$th row of $\bB$.
Since $\|\bA\|_{\mathrm{op}}\leq 1$, we have
\[
    \|\bb_k\|_2
    =
    \|\be_k^\top\bA\bSigma^{1/2}\|_2
    \leq
    \|\be_k^\top\bA\|_2
    \|\bSigma^{1/2}\|_{\mathrm{op}}
    \leq
    \sqrt{C_\Sigma}.
\]
Consequently,
\[
    \|\bb_k\|_\infty\leq \|\bb_k\|_2\leq\sqrt{C_\Sigma}.
\]

For every $k\leq p$,
\[
    (\bA\bx_i)_k
    =
    \frac{1}{\sqrt n}\bb_k^\top\bz_i
    =
    \frac{1}{\sqrt n}
    \sum_{\ell=1}^p b_{k\ell}z_{i\ell}.
\]
The summands are independent and centered, and the homogeneity of the
$\psi_1$ norm gives
\[
    \|b_{k\ell}z_{i\ell}\|_{\psi_1}
    =
    |b_{k\ell}|\|z_{i\ell}\|_{\psi_1}
    \leq K|b_{k\ell}|.
\]
Therefore, Bernstein's inequality for sums of independent centered
sub-exponential random variables yields
\begin{align}
    \mathbb{P}\left(
        |(\bA\bx_i)_k|>t
    \right)
    &\leq
    2\exp\left[
        -c\min\left\{
            \frac{nt^2}{K^2\|\bb_k\|_2^2},
            \frac{\sqrt n\,t}{K\|\bb_k\|_\infty}
        \right\}
    \right]
    \nonumber\\
    &\leq
    2\exp\left[
        -c\min\left\{
            \frac{nt^2}{K^2C_\Sigma},
            \frac{\sqrt n\,t}{K\sqrt{C_\Sigma}}
        \right\}
    \right],
\end{align}

Equivalently, after adjusting the universal constant $C$, for every $v\geq 0$,
\[
    \mathbb{P}\left(
        |(\bA\bx_i)_k|
        >
        \frac{CK\sqrt{C_\Sigma}}{\sqrt n}
        \bigl(\sqrt v+v\bigr)
    \right)
    \leq 2e^{-v}.
    \label{eq: sub-exp-bernstein}\numberthis
\]
Indeed, if
\[
    t=
    \frac{CK\sqrt{C_\Sigma}}{\sqrt n}
    \bigl(\sqrt v+v\bigr),
\]
then
\[
    \frac{nt^2}{K^2C_\Sigma}\geq C^2v,
    \qquad
    \frac{\sqrt n\,t}{K\sqrt{C_\Sigma}}\geq Cv,
\]
for a sufficiently large universal constant $C$.

Let
\[
    M_i:=\|\bA\bx_i\|_\infty
    =
    \max_{1\leq k\leq p}|(\bA\bx_i)_k|
\]
and set
\[
    \ell_p:=\log(2p).
\]
Applying \eqref{eq: sub-exp-bernstein} with $v=u+\ell_p$ and using the union bound, we obtain, for every
$u\geq 0$,
\begin{align}
    &\mathbb{P}\left(
        M_i
        >
        \frac{CK\sqrt{C_\Sigma}}{\sqrt n}
        \left\{
            \sqrt{u+\ell_p}+u+\ell_p
        \right\}
    \right)
    \nonumber\\
    &\qquad\leq
    \sum_{k=1}^p
    \mathbb{P}\left(
        |(\bA\bx_i)_k|
        >
        \frac{CK\sqrt{C_\Sigma}}{\sqrt n}
        \left\{
            \sqrt{u+\ell_p}+u+\ell_p
        \right\}
    \right)
    \nonumber\\
    &\qquad\leq
    2p\exp\{-u-\ell_p\}
    =
    e^{-u}.
\end{align}
No independence among the coordinates of $\bA\bx_i$ is required for this
union-bound argument.

Using
\[
    \sqrt{u+\ell_p}\leq \sqrt u+\sqrt{\ell_p},
\]
we obtain
\[
    \mathbb{P}\left(
        M_i>a_0+a_1\sqrt u+a_2u
    \right)
    \leq e^{-u},
    \qquad u\geq 0,
\]
where
\[
    a_0
    :=
    \frac{CK\sqrt{C_\Sigma}}{\sqrt n}
    \bigl(\sqrt{\ell_p}+\ell_p\bigr),
    \qquad
    a_1=a_2
    :=
    \frac{CK\sqrt{C_\Sigma}}{\sqrt n}.
\]

We now convert the tail bound into an $L_q$ bound. Let
\[
    R_i:=(M_i-a_0)_+.
\]
For any $t\geq 0$, choose
\[
    u_t
    :=
    \min\left\{
        \frac{t^2}{4a_1^2},
        \frac{t}{2a_2}
    \right\}.
\]
Then
\[
    a_1\sqrt{u_t}\leq \frac{t}{2},
    \qquad
    a_2u_t\leq \frac{t}{2},
\]
and hence, 
\[
    \mathbb{P}(R_i>t)
    \leq
    \exp\left[
        -\min\left\{
            \frac{t^2}{4a_1^2},
            \frac{t}{2a_2}
        \right\}
    \right].
\]
Using the tail-integration identity
\[
    \mathbb{E}R_i^q
    =
    q\int_0^\infty
    t^{q-1}\mathbb{P}(R_i>t)\,dt
\]
and the inequality
\[
    e^{-\min\{x,y\}}\leq e^{-x}+e^{-y},
\]
we obtain
\begin{align}
    \mathbb{E}R_i^q
    &\leq
    q\int_0^\infty
    t^{q-1}
    \exp\left(-\frac{t^2}{4a_1^2}\right)\,dt
    +
    q\int_0^\infty
    t^{q-1}
    \exp\left(-\frac{t}{2a_2}\right)\,dt
    \nonumber\\
    &=
    q\,2^{q-1}a_1^q
    \Gamma\left(\frac q2\right)
    +
    q(2a_2)^q\Gamma(q).
\end{align}
The standard Gamma-function estimates
\[
    \Gamma(q/2)^{1/q}\leq C\sqrt q,
    \qquad
    \Gamma(q)^{1/q}\leq Cq
\]
therefore imply
\[
    \|R_i\|_{L_q}
    \leq
    C\bigl(a_1\sqrt q+a_2q\bigr).
\]
Since $M_i\leq a_0+R_i$, Minkowski's inequality gives
\begin{align}
    \|M_i\|_{L_q}
    &\leq
    a_0+\|R_i\|_{L_q}
    \nonumber\\
    &\leq
    \frac{CK\sqrt{C_\Sigma}}{\sqrt n}
    \left\{
        \sqrt{\ell_p}+\ell_p+\sqrt q+q
    \right\}
    \nonumber\\
    &\leq
    \frac{CK\sqrt{C_\Sigma}}{\sqrt n}
    \left\{
        \sqrt{q+\ell_p}+q+\ell_p
    \right\}.
\end{align}

Finally, if $1\leq q\leq 16$, then
\[
    \sqrt{q+\ell_p}+q+\ell_p
    \leq C\log(2p),
\]
after enlarging the universal constant. Consequently,
\[
    \left\|
        \|\bA\bx_i\|_\infty
    \right\|_{L_q}
    \leq
    \frac{C_K\sqrt{C_\Sigma}\log(2p)}{\sqrt n}.
\]

If $\bA$ is random but independent of $\bx_i$, the preceding proof may be
applied conditionally on $\bA$. Since all bounds are uniform over matrices
satisfying $\|\bA\|_{\mathrm{op}}\leq 1$, taking expectation over $\bA$
establishes the same conclusion.

    \end{itemize}
\qed
\subsection{Proof of Theorem \ref{thm: glm}}
\label{ssec: proof: thm: glm}

In order to provide a clear and concise proof of Theorem \ref{thm: glm}, the following lemmas are necessary.
\begin{lemma}\label{lem: glm O_p(1) derivatives}
    Under Assumptions \ref{assum: smoothness}, \ref{assum: cvx}, \ref{assumB: bounded y}, \ref{assumB: polynomial} and \ref{assumB: x}, the following inequalities hold:
    \begin{itemize}
        \item $\|\hb\|_2=O_{L_q}(\sqrt{n}), q\leq 4s$.
        \item $\|\bx_0^\top\hb_{j:n}\|=O_{L_q}(1), j\leq m, q\leq 4s$.
        \item $\phi_0(\hb), \dot{\phi_0}(\hb) = O_{L_q}(1), \ddot{\phi_0}(\hb)=O_{L_q}(1), q\leq 4$.
        \item $\dot{\ell_0}(\hb)=O_{L_q}(1), q\leq 16 (s\vee 2)$.
        \item $\dot{\ell_1}(\hb)=O_{L_q}(1), q\leq 16$.
    \end{itemize}
\end{lemma}
The proof of Lemma \ref{lem: glm O_p(1) derivatives} can be found in Appendix \ref{ssec: proof: lem: glm O_p(1) derivatives}. 

\begin{proof}[Proof of Theorem \ref{thm: glm}]
Recall the goal is to prove Assumptions \ref{assum: phi}, \ref{assum: ell} and \ref{assum: hessian} under the GLM setting.

\begin{itemize}
    \item \underline{Assumption \ref{assum: phi}}\\
    According to the formulation of GLM \eqref{eq: GLM},
    \begin{align*}
        \|\EE_0 \nabla^2\phi_0(\hb)\| &= \|\EE_0 \ddot{\phi_0}(\hb)\bx_0\bx_0^\top\|\\
        &=\sup_{\ba\in\mathbb{S}^{p-1}} \EE_0 \ddot{\phi_0}(\hb) (\bx_0^\top\ba)^2 \label{eq: lem: glm: A3-1}\numberthis\\
        &\leq \sqrt{\EE_0 \ddot{\phi_0}^2(\hb)} \sqrt{\sup_{\ba\in\mathbb{S}^{p-1}}\EE_0 (\bx_0^\top\ba)^4 }.
    \end{align*}
    Therefore $\forall q\leq 4$, 
    $$\norm{\|\EE_0 \nabla^2\phi_0(\hb)\|_{\rm op}}_{L_q}\leq \sup_{\ba\in\mathbb{S}^{p-1}} \|\bx_0^\top\ba\|_{L_4}^2 \norm{\sqrt{\EE_0 \ddot{\phi_0}^2(\hb)} }_{L_q}.$$ By Assumption \ref{assumB: x}, 
    \[
        \sup_{\ba\in\mathbb{S}^{p-1}} \|\bx_0^\top\ba\|_{L_4}^2\leq \frac{C_x}{n}.
    \]
    Next, we claim that 
    \[
    \norm{\sqrt{\EE_0 \ddot{\phi_0}^2(\hb)} }_{L_q}\leq \|\ddphi_0(\hb)\|_{L_{q\vee 2}}\label{eq: lem: glm: 1}\numberthis
    \]. In fact, for $q<2$ the $L_q$ norm is bounded by $L_2$ norm from above, and so we only need to show \eqref{eq: lem: glm: 1} holds for $q>2$. Notice that
    \begin{align*}
        \EE \left(\sqrt{\EE_0 \ddot{\phi_0}^2(\hb)}\right)^q
        &= 
        \EE \left(\EE_0 \ddot{\phi_0}^2(\hb)\right)^{\frac{q}{2}}\\
        \text{(Jensen) }&\leq \EE\EE_0 \ddot{\phi_0}^q(\hb)\\
        &= \|\ddphi_0(\hb)\|_{L_q}^q.
    \end{align*}
    We then have
    \begin{align*}
        \norm{\|\EE_0 \nabla^2\phi_0(\hb)\|_{\rm op}}_{L_q} &\leq \frac{C_x}{n}\|\ddphi_0(\hb)\|_{L_{q\vee 2}}\\
        &\leq \frac{C_x}{n} \left( 1+ \|y_0^s\|_{L_{q\vee 2}}+\|(\bx_0^\top\hb)^s\|_{L_{q\vee 2}} \right)\\
        &=\sqrt{\frac{C_x}{n}} \left( 1+ \|y_0\|_{L_{s(q\vee 2)}}^s+\|\bx_0^\top\hb\|_{L_{s(q\vee 2)}}^s \right).
    \end{align*}
    the second line uses Assumption \ref{assumB: polynomial} and triangle inequality. Next, since $\bx_0$ and $\hb$ are independent, by Assumption \ref{assumB: x}, $\forall 2\leq q\leq 4$,
    \[
    \|\bx_0^\top\hb\|_{L_q} = \left(\EE(\bx_0^\top\hb)^q\right)^{\frac{1}{q}} = \left(\EE \EE_0 (\bx_0^\top\hb)^q\right)^{\frac1q} \leq \frac{C_x}{n}\norm{\|\hb\|_2}_{L_q}.
    \]
    Lemma \ref{lem: glm O_p(1) derivatives} gives $\norm{\|\hb\|_2}_{L_q}=O(\sqrt{n})$, so that $\|\bx_0^\top\hb\|_{L_q} = O(1)$. And by Assumption \ref{assumB: bounded y}, $\|y_0\|_{L_{s(q\vee 2)}}=O(1)$.  Therefore we have
    \begin{align*}
        \norm{\|\EE_0 \nabla^2\phi_0(\hb)\|_{\rm op}}_{L_q}
        \leq 
        \frac{C_x}{n}(1+O(1)+O(1))=O(\frac1n).
    \end{align*}
    Next, bounding $\norm{\|\EE_0\nabla\phi_0(\hb)\nabla\phi_0(\hb)^\top\|_{\rm op}}_{L_q}$ is similar since 
    \[
        \EE_0\nabla\phi_0(\hb)\nabla\phi_0(\hb)^\top = \EE_0 \dphi_0^2(\hb)\bx_0\bx_0^\top.
    \]
    Compared with \eqref{eq: lem: glm: A3-1} the only difference is replacing $\ddphi_0(\hb)$ with $\dphi_0^2(\hb)$. Since both are $O_{L_q}(1)$ according to Lemma \ref{lem: glm O_p(1) derivatives}, we have the same bound for $\norm{\|\EE_0\nabla\phi_0(\hb)\nabla\phi_0(\hb)^\top\|_{\rm op}}_{L_q}$, namely, 
    \[
        \norm{\|\EE_0\nabla\phi_0(\hb)\nabla\phi_0(\hb)^\top\|_{\rm op}}_{L_q}=O(\frac1n).
    \]
    Finally, 
    \begin{align*}
        \var_0(\phi_0(\hb))\leq \EE_0 \phi_0^2(\hb).
    \end{align*}
    $\forall 1\leq q\leq 2$, 
    \[
        \norm{\var_0(\phi_0(\hb))}_{L_q} 
        \leq 
        \norm{ \EE_0 \phi_0^2(\hb) }_{L_q}
        \leq \|\phi_0(\hb)\|_{L_{2q}}^2.
    \]
    Again using Lemma \ref{lem: glm O_p(1) derivatives} yields
    \[
        \norm{\var_0(\phi_0(\hb))}_{L_q} = O(1).
    \]
    \item \underline{Assumption \ref{assum: ell}}

    An essential difference between Assumption \ref{assum: ell} and \ref{assum: phi} is that \ref{assum: phi} deals with out-of-sample loss, such as $\phi_0(\hb)$, but Assumption \ref{assum: ell} concerns in-sample loss, such as $\dl_1(\hb)$, in which case the dependence between $\hb$ and $(y_1,\bx_1)$ poses an extra layer of difficulty. However, this dependence is too weak to change the scaling of the quantities concerned, so we adopt a decoupling trick and separate such weak dependency.
    For example, to bound $\norm{\|\EE_1\nabla\ell_1(\hb)\nabla\ell_1(\hb)^\top\|_{\rm op}}_{L_q}$, we first replace $\hb$ with $\hb_{/1}$, which is independent with $(y_1,\bx_1)$, and mimic the proof of Assumption \ref{assum: phi}. We then bound the error from this replacement separately. To be specific, $\forall q\leq 2$,
    \begin{align*}
        \|\EE_1\nabla\ell_1(\hb)\nabla\ell_1(\hb)^\top\| = \EE_1\dl_1^2(\hb)\bx_1\bx_1^\top \leq \sqrt{\EE_1\dl_1^4(\hb)} \sqrt{\sup_{\ba\in\mathbb{S}^{p-1]}}\EE (\bx_1^\top\ba)^4}.
    \end{align*}
    \begin{align*}
        \norm{\|\EE_1\nabla\ell_1(\hb)\nabla\ell_1(\hb)^\top\|_{\rm op}}_{L_q}
        &\leq 
        \frac{C_x}{n} \|\dl_1(\hb)|_{L_{2q}}^2\\
        &\leq \frac{3C_x}{n}(1+\|y_1\|_{L_{2sq}}^{2s} + \|\bx_1^\top\hb\|_{L_{2sq}}^{2s}).
    \end{align*}
    We can bound $\|y_1\|_{L_{2sq}}$ by Assumption \ref{assumB: bounded y} as before, but $\bx_1^\top\hb$ is different because $\bx_1$ is no longer independent with $\hb$. This is where we decouple $\hb$ from $\bx_1$ using a leave-one-out argument:
    \[
        \hb = \hb_{/1} + (\hb - \hb_{/1})
    \]
    and 
    \[
        \|\bx_1^\top\hb\|_{L_{2sq}} 
        \leq 
        \|\bx_1^\top\hb_{/1}\|_{L_{2sq}}
        + 
        \|\bx_1^\top(\hb - \hb_{/1})\|_{L_{2sq}}.
    \]
    The first term can be bounded in the same way as $\bx_0^\top\hb$ since $\bx_1$ is now independent with $\hb_{/1}$. So we have
    \[
        \|\bx_1^\top\hb_{/1}\|_{L_{2sq}} = O(1).
    \]
    Next we bound the replacement error $ \|\bx_1^\top(\hb - \hb_{/1})\|_{L_{2sq}}$. Denote $\hb - \hb_{/1}$ by $\bdelta_1$, and we have
    \[
        \bdelta_1 = \bar{\bH}^{-1}\dl_1(\hb_{/1})\bx_1
    \]
    according to Lemma \ref{lem: loo param stability}. We then have
    \begin{align*}
        \|\bdelta_1\| &\leq \nu^{-1} |\dl_1(\hb_{/1})| \|\bx_1\|\\
        \|\bx_1^\top\bdelta_1\|_{L_{2sq}} 
        &\leq \|\|\bx_1\|_2\|_{L_{4sq}} \|\|\bdelta_1\|_2\|_{L_{4sq}} \\
        &\leq C_x^2 \nu^{-1}\|\dl_1(\hb_{/1})\|_{L_{8sq}}
        &=O(1).
    \end{align*}
    The last line uses Lemma \ref{lem: glm O_p(1) derivatives} to bound $\|\dl_1(\hb_{/1})\|_{L_{8sq}}$. We conclude that
    \[
        \norm{\|\EE_1\nabla\ell_1(\hb)\nabla\ell_1(\hb)^\top\|_{\rm op}}_{L_q}
        \leq \frac{3C_x}{n}(1+O(1)+O(1))=O(\frac1n).
    \]
    Next, $\forall q\leq 8$,
    \begin{align*}
        \norm{\|\nabla\ell_1(\hb)\|_2}_{L_q}
        &= 
        \norm{\|\dl_1(\hb)\bx_1\|_2}_{L_q}\\
        &\leq \|\dl_1(\hb)\|_{L_{2q}} \|\|\bx_1\|_2\|_{L_{2q}}\\
        &=O(1).
    \end{align*}
    The last line uses Lemma \ref{lem: glm O_p(1) derivatives} and Assumption \ref{assumB: x}.

    \item \underline{Assumption \ref{assum: hessian}}.

    Recall the goal is to bound $\norm{\|\bDelta_{H,j}(t)\tbdelta_j\|_2}_{L_q} = O(\frac{1}{\sqrt{n}})$, where $\bDelta_{H,j}(t):=\bH_{j+1:n}(\hb_{j+1:n}+t\bdelta_j) - \bH_{j+1:n}(\hb_{j+1:n})$, and $\tbdelta_j = \bH_{j+1:n}(\hb_{j+1:n})^{-1}\nabla \ell_j(\hb_{j:n})$. For the sake of notational brevity we only prove $j=1$ case, since for $2\leq j\leq m$ the proof is identical. 
    
    Notice that for GLM,
    \[
        \bH_{2:n}(\bbeta) = \bX_{2:n}^\top\ddL_{2:n}(\bbeta)\bX_{2:n} + \lambda \nabla^2 r(\bbeta),
    \]
    where $\ddL_{2:n}(\bbeta) = \diag\{\ddl_i(\bbeta)\}_{j\geq 2}$. Since the subscripts $2:n$ and $/1$ are equivalent by our definition, we have
    \begin{align*}
        \|\bDelta_{H,1}(t)\tbdelta_1\|
        &= \norm{\left[ \bX_{/1}^\top\bD_{\ddl}\bX_{/1} + \lambda \bD_{\ddr} \right] \bH_{/1}^{-1}(\hb_{/1})\dl_1(\hb)\bx_1}\\
        &\leq \norm{\bX_{/1}^\top\bD_{\ddl}\bX_{/1}\bH_{/1}^{-1}(\hb_{/1})\dl_1(\hb)\bx_1}+\lambda \norm{\bD_{\ddr}\bH_{/1}^{-1}(\hb_{/1})\dl_1(\hb)\bx_1},\label{eq: thm: glm: A5: 1}\numberthis
    \end{align*}
    where $\bD_{\ddl} := \ddL_{/1}(\hb + t\bdelta_1) - \ddL_{/1}(\hb_{/1})$ and $\bD_{\ddr}:=\nabla^2 r(\hb + t\bdelta_1) - \nabla^2 r(\hb_{/1})$. For the first term, notice that
    \begin{align*}
        \norm{\bX_{/1}^\top\bD_{\ddl}\bX_{/1}\bH_{/1}^{-1}(\hb_{/1})\dl_1(\hb)\bx_1}
        &\leq \norm{\bD_{\ddl}}_{\rm Fr} \norm{\bX_{/1}} |\dl_1(\hb)|\norm{\bX_{/1}\bH_{/1}^{-1}(\hb_{/1})\bx_1}_{\infty}.
    \end{align*}
    $\forall q\leq 4$, by Cauchy-Schwartz,
    \begin{align*}
    \norm{\norm{\bX_{/1}^\top\bD_{\ddl}\bX_{/1}\bH_{/1}^{-1}(\hb_{/1})\dl_1(\hb)\bx_1}}_{L_q}
        &\leq \norm{\norm{\bD_{\ddl}}_{\rm Fr}}_{L_4q}\norm{\norm{\bX_{/1}}}_{L_4q}\norm{\dl_1(\hb)}_{L_4q}\norm{\norm{\bX_{/1}\bH_{/1}^{-1}(\hb_{/1})\bx_1}_{\infty}}_{L_4q}.
    \end{align*}
    First we show that $\norm{\bD_{\ddl}}_{\rm Fr}$ and $\norm{\bD_{\ddr}}_{\rm Fr}$ are $O_{L_q}(1)$. Write
    \[
        \bA = \sum_{i\geq 2}\bar{\dddl}_i\bx_i\bx_i^\top = \bX_{/1}^\top \bar{\dddot{\bL}_{/1}} \bX_{/1}
    \]
    where $\bar{\dddl}_i = \int_0^1 \dddl_i(t\hb + (1-t)\hb_{/1}) dt$ and $\bar{\dddot{\bL}}_{/1} = \diag[\bar{\dddl}_i]_{i\geq 2}$. By Assumption \ref{assumB: polynomial}, $\|\bar{\dddot{\bL}}_{/1}\|\leq C$. We thus have
    \begin{align*}
        \|\bD_{\ddl}\|_{\rm Fr} 
        &= t \sqrt{\sum_{i\geq 2} \bar{\dddl}_i^2 (\bx_i^\top\bdelta_1)^2}\\
        &= t \sqrt{\bdelta_1^\top\bA\bdelta_1}\\
        &\leq \|\bdelta_1\|\|\bA\|^{\frac12}\\
        &\leq C\|\bdelta_1\|\|\bX_{/1}\|,\\
        \norm{\norm{\bD_{\ddl}}_{\rm Fr}}_{L_{4q}}
        &\leq C \norm{\|\bdelta_1\|_2}_{L_{8q}}\norm{\|\bX_{/1}\|_{\rm op}}_{L_{8q}}.
    \end{align*}
    Since we have already validated Assumption \ref{assum: ell}, Lemma \ref{lem: loo param stability} holds and $\|\bdelta_1\|=O_{L_{q'}}(1)$ for large enough $q'$.  By Assumption \ref{assumB: x}, $\|\bX_{/1}\| = O_{L_{q'}}(1)$ as well, so $\norm{\|\bD_{\ddl}\|_{\rm Fr}}_{L_{4q}} = O(1)$. Similarly $\norm{\|\bD_{\ddr}\|_{\rm Fr}}_{L_{4q}} = O(1)$.
    
    Second, $\norm{\norm{\bX_{/1}}}_{L_4q}=O(1)$ according to Assumption \ref{assumB: x}, and $\norm{\dl_1(\hb)}_{L_4q}=O(1)$ by Lemma \ref{lem: glm O_p(1) derivatives}. Finally, 
    \begin{align*}
        \norm{\norm{\bX_{/1}\bH_{/1}^{-1}(\hb_{/1})\bx_1}_{\infty}}_{L_4q}
        & = \left( \EE\| \bX_{/1}\bH_{/1}^{-1}(\hb_{/1})\bx_1 \|_{\infty}^{4q} \right)^{\frac{1}{4q}}\\
        &= \left( \EE \EE_1\| \bX_{/1}\bH_{/1}^{-1}(\hb_{/1})\bx_1 \|_{\infty}^{4q} \right)^{\frac{1}{4q}}\\
        &\leq \sqrt{\frac{C_x}{n}} \left( \EE\| \bX_{/1}\bH_{/1}^{-1}(\hb_{/1}) \|_2^{4q} \right)^{\frac{1}{4q}}\polylog(n)\\
        &\leq \sqrt{\frac{C_x}{n\nu^2}} \norm{\|\bX_{/1}\|_{\rm op}}_{L_{4q}}\polylog(n)\\
        &\leq \sqrt{\frac{C_x^3}{n\nu^2}} \polylog(n)\\
        &= \tO(\frac1n).
    \end{align*}
    The second term in \eqref{eq: thm: glm: A5: 1} can bounded similarly:
    \begin{align*}
        \norm{\bD_{\ddr} \bH_{/1}^{-1}(\hb_{/1})\dl_1(\hb)\bx_1}
        &\leq 
        \norm{\bD_{\ddr}}_{\rm Fr} 
        |\dl_1(\hb)|
        \norm{\bH_{/1}^{-1}(\hb_{/1})\bx_1}_{\infty},\\
        \norm{\norm{\bD_{\ddr} \bH_{/1}^{-1}(\hb_{/1})\dl_1(\hb)\bx_1}}_{L_q}
        &\leq 
        \norm{ \norm{\bD_{\ddr}}_{\rm Fr} }_{L_{2q}} \norm{\dl_1(\hb)}_{L_{4q}} 
        \norm{\norm{\bH_{/1}^{-1}(\hb_{/1})\bx_1}_{\infty}}_{L_{4q}}\\
        &\leq C_{lr} \nu^{-1} \norm{\dl_1(\hb)}_{L_{4q}} \norm{\|\bx_1\|_2}_{L_{4q}} \sqrt{\frac{C_x}{n}}\polylog(n)\\
        &=\tO(\frac{1}{\sqrt{n}}).
    \end{align*}
    Inserting back to \eqref{eq: thm: glm: A5: 1} we have
    \[
        \|\bDelta_{H,1}(t)\tbdelta_1\| = \tO_{L_q}(\frac{1}{\sqrt{n}} ).
    \]
\end{itemize}
    
\end{proof}

\subsection{Proof of Lemma \ref{lem: glm O_p(1) derivatives}}\label{ssec: proof: lem: glm O_p(1) derivatives}
First we bound $\|\|\hb_{j:n}\|_2\|_{L_q}$ for $j\leq \lceil\frac{n}{2}\rceil+1, q<4s$, where $s$ is the degree of the dominating polynomial for $\ell$ and $\phi$ in Assumption \ref{assumB: polynomial}.  Notice that, by the strong convexity of $L_n$ and the fact that $\nabla L_{j:n}(\hb_{j:n})=0$, 
\[
    L_{j:n}(0)\geq L_{j:n}(\hb_{j:n}) + \frac{\nu}{2}\|\hb_{j:n}\|^2.
\]
This implies that 
\[
    \|\hb_{j:n}\|^2\leq \frac{2}{\nu}L_{j:n}(0)=\frac{2}{\nu}\sum_{i\geq j}\ell(y_i,0) \overset{(a)}{\leq}\frac{2}{\nu}( n+\sum_{i\in[n]}|y_i|^s ),
\]
where (a) uses Assumption \ref{assumB: polynomial} and the fact that $\ell\geq 0$. We then have
\begin{align*}
    \|\|\hb_{j:n}\|_2\|_{L_q} 
    &\leq \sqrt{\frac{2}{\nu}}(\sqrt{n}+\norm{\sqrt{\sum_{i\in[n]}|y_i|^s}}_{L_q}).
\end{align*}
Here, for $q\geq 2$,
\begin{align*}
    \EE (\sum_{i=1}^n|y_i|^s)^{\frac{q}{2}}
    &\leq n^{\frac{q}{2}-1}\sum_{i=1}^n \EE |y_i|^{\frac{sq}{2}}\leq n^{\frac{q}{2}}C_y^{\frac{sq}{2}}\\
    \norm{\sqrt{\sum_{i\in[n]}|y_i|^s}}_{L_q})
    &= 
    (\EE (\sum_{i=1}^n|y_i|^s)^{\frac{q}{2}})^{\frac{1}{q}}\leq C_y^{\frac{s}{2}}\sqrt{n}.
\end{align*}
For $q<2$ we can use the fact that $\|\cdot\|_{L_q}\leq \|\cdot\|_{L_2}$ so that the same bound applies to all $q>0$ (provided the moments exist).
We thus have that, for all $j\leq n, q\leq 4s$,
\begin{align*}
    \|\|\hb_{j:n}\|_2\|_{L_q} \leq \sqrt{\frac{2n}{\nu}}(1+ C_y^{\frac{s}{2}})=C\sqrt{n}.
\end{align*}
It follows that, $\forall t\in[0,1]$, by Jensen's inequality,
\begin{align*}
    \norm{\|\bxi_j(t)\|_2}_{L_q} 
    &= \norm{\|t\hb_{j+1:n} + (1-t)\hb_{j:n}\|_2}_{L_q}\\
    &\leq t\norm{\| \hb_{j+1:n} \|_2}_{L_q} + (1-t)\norm{\|\hb_{j:n} \|_2}_{L_q}\\
    &\leq C\sqrt{n}\label{eq: hb norm}\numberthis.
\end{align*}

Next we bound $\norm{\bx_0^\top\bxi_j(t)}_{L_q}$ for $j\leq n, q\leq 4s$. 
\begin{align*}
    \norm{\bx_0^\top\bxi_j(t)}_{L_q} 
    &= (\EE (\bx_0^\top\bxi_j(t))^q)^{\frac{1}{q}}\\
    &= (\EE \EE_0 (\bx_0^\top\bxi_j(t))^q)^{\frac{1}{q}}\\
    &\leq \sqrt{\frac{C_x}{n}} \norm{\|\bxi_j(t)\|_2}_{L_q}\\
    &\leq C\sqrt{C_x}.
\end{align*}
where the third line uses Assumption \ref{assumB: x} and the last line uses \eqref{eq: hb norm} which we just proved.

Next we bound $\norm{ \phi_0(\bxi_j(t)) }_{L_q}$, $\norm{ \dphi_0(\bxi_j(t)) }_{L_q}$, $\norm{ \ddphi_0(\bxi_j(t)) }_{L_q}$ and $\norm{ \dl_0(\bxi_j(t)) }_{L_q}$. Since the proofs are identical, we only present the proof for $\norm{ \phi_0(\bxi_j(t)) }_{L_q}$ below. Different requirements of $q$ are also properly accounted for in the assumptions. By Assumption \ref{assumB: polynomial},
\begin{align*}
    \norm{ \phi_0(\bxi_j(t)) }_{L_q}
    &\leq
    1 + \norm{y_0}_{L_{sq}}^s + \norm{\bx_0^\top\bxi_j(t)}_{L_{sq}}^s\\
    &\leq 1+ C_y^s +  C\sqrt{C_x}\\
    &=O(1).
\end{align*}

Finally we bound $\norm{ \dl_j(\bxi_j(t)) }_{L_q}$. 
\begin{align*}
    \norm{ \dl_j(\bxi_j(t)) }_{L_q}
    &\leq 1 + \norm{y_j}_{L_{sq}}^s + \norm{\bx_j^\top\bxi_j(t)}_{L_{sq}}^s.
\end{align*}
The difficulty is that both $\dl_j$ and $\bx_j(t)$ depend on $(\bx_j, y_j)$ and thus are not independent. 
\begin{align*}
    \bx_j^\top\bxi_j(t) = \bx_j^\top \hb_{j+1:n} + t \bx_j^\top \bdelta_j
\end{align*}
where $\bdelta_j = \hb_{j:n} - \hb_{j+1:n} = \bar{\bH}_{j:n}^{-1}\dl_j(\hb_{j+1:n})\bx_j$ by \eqref{eq: bdelta_j alternative}. It follows that
\begin{align*}
    \norm{\bx_j^\top\bxi_j(t)}_{L_{sq}}
    \leq \norm{\bx_j^\top \hb_{j+1:n}}_{L_{sq}} + t\norm{\bx_j^\top \bdelta_j}_{L_{sq}},
\end{align*}
in which
\begin{align*}
    \norm{\bx_j^\top \hb_{j+1:n}}_{L_{sq}} = \norm{\bx_0^\top \hb_{j+1:n}}_{L_{sq}}\leq C\sqrt{C_x},
\end{align*}
and
\begin{align*}
    \norm{\bx_j^\top \bdelta_j}_{L_{sq}}
    &= \norm{\bx_j^\top\bar{\bH}_{j:n}^{-1}\dl_j(\hb_{j+1:n})\bx_j}_{L_{sq}}\\
    &\leq\nu^{-1} \norm{\dl_j(\hb_{j+1:n})}_{L_{2sq}} \norm{\bx_j}_{L_{2sq}}^2\\
    & = O(1),
\end{align*}
where in the last line we used the fact that $\norm{\dl_j(\hb_{j+1:n})}_{L_{2sq}}  = \norm{\dl_0(\hb_{j+1:n})}_{L_{2sq}} = O(1) $ which we just proved, and $\norm{\bx_j}_{L_{2sq}} = O(1)$ by Assumption \ref{assumB: x}. \qed
\bibliographystyle{plainnat}
\bibliography{references}

\section{Auxiliary Lemmata}
\begin{lemma}[Efron-Stein Inequality]\label{lem: efron-stein}
    Suppose $X_1,\cdots, X_n, X_1', \cdots, X_n'$ are independent with $X_i$ and $X_i'$ having same distributions for all $i$, and $f: \RR^n\to \RR$ is a integrable function. Let $\bX:=(X_1,\cdots, X_n)$ and $\bX^{(i)}$ be the same as $\bX$ except for replacing $X_i$ with $X_i'$. Then 
    \[
        \var(f(X)) \leq \frac12 \sum_{i=1}^n \EE [f(X) - f(X^{(i)})]^2.
    \]
\end{lemma}
A proof can be found in \citet{boucheron2013concentration}.
\begin{lemma}[Bernstein Moments]\label{lem: bernstein moments}
Let $Z_1,...,Z_n$ be independent, centered, $K$-sub-exponential random variables, i.e.
\[
    \EE e^{\lambda Z_i}\leq e^{K^2\lambda^2}, \forall |\lambda|\leq \frac1K, 1\leq i\leq n,
\]
then $\forall q\geq 1$,
\[
    \norm{\sum_{i=1}^n Z_i}_{L_q} \leq CK (q+\sqrt{nq})
\]
for some absolute constant $C>0$.
\end{lemma}
\begin{proof}
    By standard Bernstein ineuality,
    \[
        \PP(|\sum_{i=1}^n Z_i|>t) \leq 2\exp{(-c\min\{ \frac{t^2}{nK^2} , \frac{t}{K}\})}.
    \]
    integrating over the tail yields:
    \begin{align*}
        \EE |\sum_{i=1}^n Z_i|^q 
        &= q \int_0^\infty t^{q-1} \PP(|\sum_{i=1}^n Z_i|>t)  dt\\
        &\leq 2q \int_0^\infty t^{q-1}  \exp{(-c\min\{ \frac{t^2}{nK^2} , \frac{t}{K}\})} dt\\
        &\leq 2q [\int_0^\infty t^{q-1}\exp{(-\frac{ct^2}{nK^2})}dt + \int_0^\infty t^{q-1}\exp{(-\frac{ct}{K})} dt ]\\
        &\leq 2q[ \frac12 K^q (\frac{n}{c})^{\frac{q}{2}}\Gamma(\frac{q}{2}) + (\frac{K}{c})^q\Gamma(q) ].
    \end{align*}
    It then follows that
    \begin{align*}
        \norm{\sum_{i=1}^n Z_i}_{L_q} 
        &\leq [q^{\frac1q } K\sqrt{\frac{n}{c}}\Gamma^{\frac1q}(\frac{q}{2}) + \frac{K}{c} \Gamma^{\frac1q}(q)]\\
        &\leq C[K\sqrt{nq} + Kq],
    \end{align*}
    using the fact that $q^{\frac1q}\leq e^{\frac1e},\Gamma^{\frac1q}(\frac{q}{2})\leq C \sqrt{q}$ and $\Gamma^{\frac1q}(q)\leq Cq$.
\end{proof}
\begin{lemma}[$L_q$ bounds for subexponentail random matrices]\label{lem: lq bd subexp matrices}
    Suppose $\bZ\in\RR{n\times p}$ have independent, centered, $K-$subexponential random variables (using the definition of \citet{vershynin2018high}), then
    \[
        \norm{\bZ}_{L_q} \leq C K q (\sqrt{n}+\sqrt{p}).
    \]
\end{lemma}
\begin{proof}
    See Theorem 1.1 of \citet{dai2023quant} and Proposition 1.16 of \citet{adamczak2024norms}.
\end{proof}
\begin{lemma}\label{lem: ridge}
    Under the setting of Example \ref{ex: ridge}, assume $\forall n, \frac1n \|\bbeta^*\|_2^2 \leq C_b$ and $p/n:=\gamma_n\leq C_\gamma$, 
    then the ridge estimator satisfies
    \[
        \frac1n\|\hb^{(ridge)} - \bbeta^*\|_2 = O_{L_q}(1).
    \]
\end{lemma}
\begin{proof}
    Let $\bH:=\bX^\top\bX+\lambda\II_p$ be the Hessian.  Notice that 
    \begin{align*}
        \hb^{(ridge)}- \bbeta^* &= -\lambda\bH^{-1}\bbeta^*
        +
        \bH^{-1}\bX^\top\bepsilon,\\
        \norm{\frac1n \| \hb^{(ridge)}- \bbeta^* \|^2}_{L_q}
        &\leq
        2\norm{\frac1n \|\lambda\bH^{-1}\bbeta^*\|^2 }_{L_q} + 2\norm{\frac1n \|\bH^{-1}\bX^\top\bepsilon\|^2}_{L_q}
    \end{align*}
    For the first term, since the problem is $\lambda$-strongly convex, $\|\bH^{-1}\|_{\rm op}\leq \lambda^{-1}$ so
    \[
        \frac1n \|\lambda\bH^{-1}\bbeta^*\|_2\leq \frac1n \|\bbeta^*\|_2\leq C_b.
    \]
    The above inequality is deterministic so it also applies to all moments.
    For the second term, notice that
    \begin{align*}
        \bH^{-1}\bX^\top\bepsilon| \bX\sim N(0,\bSigma_X),
    \end{align*}
    where $\bSigma_X = \sigma^2 \bH^{-1}\bX^\top\bX\bH^{-1}$.
    Suppose $\bX$ has singular values $\sigma_1\geq\cdots\geq\sigma_p\geq 0$, then $\bSigma_X$ has singular values $\frac{\sigma^2\sigma_j^2}{(\sigma_j^2+\lambda)^2}$. 
    \[
        \sup_{s\geq 0} \frac{s^2}{(s^2+\lambda)^2} = \frac{1}{4\lambda},
    \]
    maximized at $s^2 = \lambda$. Thus, uniformly over all possible values of $\bX$, we have
    \[
        \|\bSigma_X\|\leq \frac{\sigma^2}{4\lambda}.
    \]
    Conditional on $\bX$, $\bH^{-1}\bX^\top\bepsilon \sim \bSigma_X^{\frac12}\bg$ with $\bg\sim N(0,\II_p)$. 
    \begin{align*}
        \frac1n \|\bH^{-1}\bX^\top\bepsilon\|^2
        &= \frac1n \bg^\top\bSigma_X\bg\\
        &\leq \frac1n \|\bg\|^2 \|\bSigma_X\|\\
        &\leq \frac{\sigma^2}{4\lambda} \frac1n \|\bg\|^2.
    \end{align*}
    We thus have
    \begin{align*}
        \EE\left[\left(\frac1n \|\bH^{-1}\bX^\top\bepsilon\|^2\right)^q|\bX\right]
        &\leq \EE\left[ \left(\frac{\sigma^2}{4\lambda n} \|\bg\|^2\right)^q  |\bX\right]\\
        &\leq \left(\frac{\sigma^2}{4\lambda n}\right)^q \EE \|\bg\|^{2q}.
    \end{align*}
    Since $\|\bg\|^2\sim \chi_p^2$, 
    \[
        \EE \|\bg\|^{2q} = 2^q\frac{\Gamma(q+\frac{p}{2})}{\Gamma(\frac{p}{2})}\leq C_q (2p)^q,
    \]
    where $C_q$ depends only on $q$. Therefore
    \begin{align*}
        \EE\left[\left(\frac1n \|\bH^{-1}\bX^\top\bepsilon\|^2\right)^q|\bX\right]
        &\leq C_q (\frac{\sigma^2\gamma_n}{\lambda})^q \leq C_q  (\frac{\sigma^2C_\gamma}{\lambda})^q.
    \end{align*}
    Since it is true for all $\bX$, the unconditional moments have the same bounds. Combining the two terms we have
    \[
        \norm{\frac1n \| \hb^{(ridge)}- \bbeta^* \|^2}_{L_q}
        \leq 2C_b + 2 C_q^{\frac1q}\sigma^2C_\gamma \lambda^{-1}.
    \]
\end{proof}

\section{Details of the neural network experiment}\label{app: nn}

This appendix gives the details of the experiment in Section~\ref{ssec: NN} and additional results.

\subsection{Setting}

\paragraph{Model.}
For input dimension $d$ and width $h$, the network $f(\bx;\boldsymbol{\theta})=\mathbf{w}_2^\top\mathrm{ReLU}(\mathbf{W}_1^\top\bx)$, $\boldsymbol{\theta}=(\mathbf{W}_1,\mathbf{w}_2)$, has no bias terms and $p=h(d+1)$ parameters, and the observations $\bz_i=(y_i,\bx_i)$, $i\in[n]$, are independent. We take $h=5$, $\sigma=0.1$ and $d\in\{40,80,160,320,640\}$, so that $p$ ranges from $205$ to $3205$, and set $n=2p$, so that the aspect ratio is $\gamma=p/n=1/2$ and there are twice as many observations as parameters. The resulting sample sizes $n\in\{410,810,1610,3210,6410\}$ form a geometric sequence, as in the ridge and logistic experiments. The fitted network has the same architecture as the true network $f(\cdot;\boldsymbol\theta^*)$, so the model is well specified. The training loss and the test function are both the squared error, $\ell(\bz,\boldsymbol{\theta})=\phi(\bz,\boldsymbol{\theta})=(y-f(\bx;\boldsymbol{\theta}))^2$, and we write $R(\boldsymbol{\theta}):=\EE\,\ell(\bz_0,\boldsymbol{\theta})=\sigma^2+\EE\bigl[(f(\bx_0;\boldsymbol{\theta}^*)-f(\bx_0;\boldsymbol{\theta}))^2\bigr]$ for the prediction risk of a fixed parameter.

\paragraph{True network.}
For each $d$, the weights of the true network are drawn once, with independent entries $(\mathbf{W}_1^*)_{ab}\sim N(0,1/d)$ and $(\mathbf{w}_2^*)_b\sim N(0,1/h)$, and held fixed across replicates, fold rules and optimizers. The scaling $1/d$ keeps each hidden unit's input $\mathbf{w}_{1,b}^{*\top}\bx$ of order one, playing the role of the scaling in Example~\ref{ex: ridge}. The size of the signal, $\var_{\bx} f(\bx;\boldsymbol\theta^*)$, has expectation $\tfrac12-\tfrac1{2\pi}\approx0.34$ over the draw of the weights at every $d$, but a single draw depends on only $h=5$ output weights and does not average out, as $\|\bbeta^*\|^2/p$ does in the ridge and logistic experiments; for the five draws here it ranges from $0.19$ to $0.49$. Since the risk, and with it the error of cross-validation, grows with the size of the signal, such variation would change them along with $n$. We therefore rescale $\mathbf w_2^*$ after the draw so that $\var_{\bx} f(\bx;\boldsymbol\theta^*)=\tfrac12-\tfrac1{2\pi}$ exactly at every $d$, computing the variance in closed form from the Gaussian moments of the ReLU.

\paragraph{Fitting rule.}
Here the estimator is the output of an algorithm rather than the minimizer in \eqref{eq: rerm}. For a training sample $S\subseteq\cD$ and algorithmic randomness $\omega$, let $\hat{\boldsymbol{\theta}}(S,\omega)$ denote the fitted parameter. The randomness $\omega$ consists of the random initial point $\boldsymbol{\theta}_0$ of the training, with $(\mathbf{W}_1^{0})_{ab}\sim N(0,1/d)$ and $(\mathbf{w}_2^{0})_b\sim N(0,1/h)$, and, for stochastic gradient descent, also of the random order of the minibatches. For GD, $\omega$ is just the initial point. For a fixed $\omega$, $S\mapsto\hat{\boldsymbol{\theta}}(S,\omega)$ is a deterministic map. Each fit starts from $\boldsymbol{\theta}_0$ and minimizes the training loss
\[
    \hat R_S(\boldsymbol{\theta}) := \frac{1}{|S|}\sum_{i\in S}\ell(\bz_i,\boldsymbol{\theta})
\]
with step size $\eta=0.05$ and no explicit penalty, either by full-batch gradient descent (GD), $\boldsymbol{\theta}_{t+1}=\boldsymbol{\theta}_t-\eta\nabla\hat R_S(\boldsymbol{\theta}_t)$, or by minibatch stochastic gradient descent (SGD), $\boldsymbol{\theta}_{t+1}=\boldsymbol{\theta}_t-\eta\nabla\hat R_{B_t}(\boldsymbol{\theta}_t)$. An epoch is one sweep through $S$. For SGD, the minibatches $B_t\subseteq S$ have size $16$ and are drawn without replacement within each epoch, the last minibatch of an epoch holding the remaining observations, so an epoch consists of $\lceil|S|/16\rceil$ updates. For GD, an epoch is a single update. The fit is $\hat{\boldsymbol{\theta}}(S,\omega)=\boldsymbol{\theta}_\tau$, where $\tau$ is the first update at which the training loss reaches a target,
\[
    \tau=\min\bigl\{t:\hat R_S(\boldsymbol{\theta}_t)\le (c\sigma)^2\bigr\},
\]
subject to a cap of $20000$ updates for GD, which equals $20000$ epochs since each update uses the whole sample, and of $2000$ epochs for SGD, that is $2000\lceil|S|/16\rceil$ updates. For GD the training loss is checked after every update. For SGD it is checked every $20$ updates, or once per epoch when an epoch has fewer than $20$ updates. We take $c=2$, so every fit stops once its training mean squared error falls to $(c\sigma)^2=0.04$, four times the noise variance, well above the training error that a fit close to the true network would reach.

This stopping rule fits every sample to the same level relative to the noise, at every $d$, as a fixed $\lambda$ does for the full-data fit of ridge regression, whose training error also converges to a fixed value as $n$ and $p$ grow at fixed $\gamma$. It is not, however, the counterpart of a fixed $\lambda$ across training sizes. For ridge regression at a fixed $\lambda$, the training error decreases as the aspect ratio increases, so a fit on $n(1-1/k)$ observations attains a given training error at a different penalty than the full-data fit. The stopping rule therefore adapts the amount of regularization to the training size. \citet{patil5failures} study cross-validation for early-stopped gradient descent in high-dimensional least squares, which is the linear analogue of this setting.

\paragraph{Cross-validation, the target and the bias estimate.}
Folds $I_1,\ldots,I_k$ are formed by a uniformly random partition of $[n]$. For a draw $\omega$ of the algorithmic randomness, the full-data fit and all $k$ foldwise fits start from the same initial parameter $\boldsymbol{\theta}_0$ and, for SGD, use the same seed for the minibatch order. The cross-validation estimate and its target are
\begin{align*}
    \CV^{(k)}(\omega, \cD) &:= \frac1k\sum_{i=1}^k\frac1{|I_i|}\sum_{j\in I_i}\ell\bigl(\bz_j,\hat{\boldsymbol{\theta}}(\cD_{/I_i},\omega)\bigr),\\
    \OO(\omega, \cD) &:= \EE\Bigl[\ell\bigl(\bz_0,\hat{\boldsymbol{\theta}}(\cD,\omega)\bigr)\,\Big|\,\cD,\omega\Bigr]
    = R\bigl(\hat{\boldsymbol{\theta}}(\cD,\omega)\bigr),
\end{align*}
where the expectation is over the test observation $\bz_0$; when $k$ divides $n$, $\CV^{(k)}$ is the average of the losses of all $n$ observations. Given $\omega$, the map $S\mapsto\hat{\boldsymbol{\theta}}(S,\omega)$ is deterministic, so the foldwise fits and the full-data fit apply the same fitting rule to different samples, as the regularized estimators $\hb$ and $\hb_{/I}$ do, and $\OO(\omega)$ is the target \eqref{eq:OO} for that rule. The stopping time is a function of the training sample and $\omega$, so it requires no separate treatment. For SGD, only the seed of the minibatch order is shared: the minibatches themselves differ, because the samples differ in size.

Unlike in the ridge and logistic experiments, risks have no closed form here. We draw, for each replicate, $n'=10n$ fresh observations $\bz'_1,\ldots,\bz'_{n'}$ and evaluate every fit of that replicate on them:
\[
    \widehat{\OO}:=\frac{1}{n'}\sum_{q=1}^{n'}\ell\bigl(\bz'_q,\hat{\boldsymbol{\theta}}(\cD,\omega)\bigr),
    \qquad
    \hat R_i:=\frac{1}{n'}\sum_{q=1}^{n'}\ell\bigl(\bz'_q,\hat{\boldsymbol{\theta}}(\cD_{/I_i},\omega)\bigr),
    \qquad
    \tilde D:=\frac1k\sum_{i=1}^k\bigl(\hat R_i-\widehat{\OO}\bigr).
\]
Given the foldwise fit, the held-out observations of fold $i$ are fresh, so the $i$th term of $\CV^{(k)}$ has conditional expectation $R(\hat{\boldsymbol\theta}(\cD_{/I_i},\omega))$, which $\hat R_i$ also estimates without bias. Hence $\EE\,\tilde D=\EE\bigl(\CV^{(k)}-\widehat{\OO}\bigr)$, the bias of cross-validation. As in the logistic experiment, $\tilde D$ estimates the bias from the risks of the foldwise fits, which removes the noise of the held-out losses in $\CV^{(k)}$; and because all fits of a replicate are evaluated on the same test observations, most of the Monte Carlo error of $\hat R_i$ and $\widehat{\OO}$ cancels in their difference.

\paragraph{Folds and replicates.}
As in the ridge and logistic experiments, we take $k\asymp n^a$ with $a\in\{0,0.25,0.5,0.75\}$, here $k=4$, $k=\lceil n^{0.25}\rceil$, $k=\lceil n^{0.5}\rceil$ and $k=\lceil n^{0.75}\rceil$. Table~\ref{tab: nn folds} lists the resulting values. For each optimizer, value of $n$ and fold rule, we draw $M=100$ replicates, indexed by $l=1,\ldots,M$. Each replicate has a new training sample $\cD_l$, a new partition, a new draw $\omega_l$ of the algorithmic randomness and a new test sample, and yields $\tilde D_l$ and
\[
    \hat\Delta_l := \CV^{(k)}(\omega_l,\cD_l)-\widehat{\OO}(\omega_l,\cD_l),
\]
the error of a single run of $k$-fold cross-validation. The true network $f(\cdot;\boldsymbol\theta^*)$ is the same in every replicate at a given $d$. The error $\hat\Delta_l$ has three sources of randomness: the training sample, that is, the inputs $\bx_i$ and the noise $\epsilon_i$, the partition, and the algorithmic randomness $\omega$. Each replicate draws all three anew, so the bias and variance below are taken over all three. The variance therefore also contains the variability due to the initial point and, for SGD, the minibatch order, which has no counterpart for the deterministic estimators of the ridge and logistic experiments.

Both optimizers use the same training samples, partitions, draws and test samples. A fit diverges if its training loss becomes non-finite or exceeds $10^6$, and a replicate is excluded if any of its fits diverges. Fits that reach the cap are kept.
No fit reached the cap, and divergence removed one of the $2000$ replicates for SGD and none for GD.

\begin{table}[t]
\centering
\small
\setlength{\tabcolsep}{6pt}
\begin{tabular}{rrr|cccc}
\hline
$d$ & $p$ & $n$ & $k=4$ & $\lceil n^{0.25}\rceil$ & $\lceil n^{0.5}\rceil$ & $\lceil n^{0.75}\rceil$\\
\hline
40  & 205  & 410  & 4 & 5 & 21 & 92\\
80  & 405  & 810  & 4 & 6 & 29 & 152\\
160 & 805  & 1610 & 4 & 7 & 41 & 255\\
320 & 1605 & 3210 & 4 & 8 & 57 & 427\\
640 & 3205 & 6410 & 4 & 9 & 81 & 717\\
\hline
\end{tabular}
\caption{Sample sizes and numbers of folds for the two-layer network experiment, with $h=5$, $p=h(d+1)$ and $n=2p$, so that $\gamma=1/2$.}
\label{tab: nn folds}
\end{table}

\subsection{Estimation of the slopes}
If the conclusions of Theorem~\ref{thm: main} carry over to this setting, we expect, as for ridge and logistic regression,
\[
    [\EE(\CV-\OO)]^2\simeq k^{-2},\qquad \var(\CV-\OO)\simeq n^{-1}.
\]
Within each fold rule, $k$ is a function of $n$, so both rates can be read against $n$. For $k=\lceil n^a\rceil$, $k^{-2}\simeq n^{-2a}$, so the slope of the squared bias against $\log n$ should be $-2a$, that is $0$, $-0.5$, $-1$ and $-1.5$ for the four fold rules, and the slope of the variance against $\log n$ should be $-1$ regardless of $k$. Plotting against $n$, as for ridge and logistic regression, also covers the rule $k=4$, for which $k$ does not change. Over the five values of $n$ used here, the rounding in $\lceil n^a\rceil$ makes $k$ grow slightly more slowly than $n^a$: the least squares slope of $\log k$ on $\log n$ is $0.21$, $0.49$ and $0.75$ for $a=0.25$, $0.5$ and $0.75$, so the squared bias slopes suggested by the theory are, more precisely, $-0.43$, $-0.98$ and $-1.49$. For each optimizer and fold rule, the slopes are obtained as follows.
\begin{enumerate}
    \item \emph{One replicate.} For a given $n$, draw a training sample $\cD_l$ of size $n$, a random partition into $k$ folds, a draw $\omega_l$ of the algorithmic randomness and $10n$ test observations. Fit the $k$ foldwise networks and the full-data network from the same start, compute $\CV^{(k)}$, $\widehat{\OO}$ and $\hat R_1,\ldots,\hat R_k$, and record $\hat\Delta_l$ and $\tilde D_l$.
    \item \emph{Replicates.} Repeat step 1 for $l=1,\ldots,M$, with $M=100$, at each of the five values of $n$. Each replicate has its own training sample, partition, initial point and test sample, so the replicates at each $n$ are independent.
    \item \emph{Bias and variance.} For each $n$, compute
    \[
        \widehat{\mathrm{bias}}(n)=\frac1M\sum_{l=1}^M\tilde D_l,
        \qquad
        \widehat{\mathrm{var}}(n)=\frac1{M-1}\sum_{l=1}^M\bigl(\hat\Delta_l-\bar\Delta\bigr)^2,
        \qquad
        \bar\Delta=\frac1M\sum_{l=1}^M\hat\Delta_l.
    \]
    \item \emph{Slopes.} Fit by least squares, over the five values of $n$, the lines
    \[
        \log\widehat{\mathrm{bias}}(n)^2=\alpha_{\mathrm{bias}}+\beta_{\mathrm{bias}}\log n,
        \qquad
        \log\widehat{\mathrm{var}}(n)=\alpha_{\mathrm{var}}+\beta_{\mathrm{var}}\log n,
    \]
    and report the slopes $\hat\beta_{\mathrm{bias}}$ and $\hat\beta_{\mathrm{var}}$.
    \item \emph{Confidence intervals.} Bootstrap: at each $n$, draw $M$ replicates with replacement from the $M$ replicates, keeping $\hat\Delta_l$ and $\tilde D_l$ of a replicate together, recompute steps 3 and 4 on these bootstrap samples, and repeat $2000$ times. The $2.5\%$ and $97.5\%$ quantiles of the $2000$ bootstrap slopes give the $95\%$ interval.
\end{enumerate}
The bias estimate in step 3 has standard error $\mathrm{sd}(\tilde D)/\sqrt M$. The bias decreases as $k$ grows, so for the fold rules with the largest $k$ it can be close to this standard error, and the logarithm of its square, and its slope, are then poorly determined.

\subsection{Additional results}

\begin{figure}[t]
\centering
\nnbvpanels{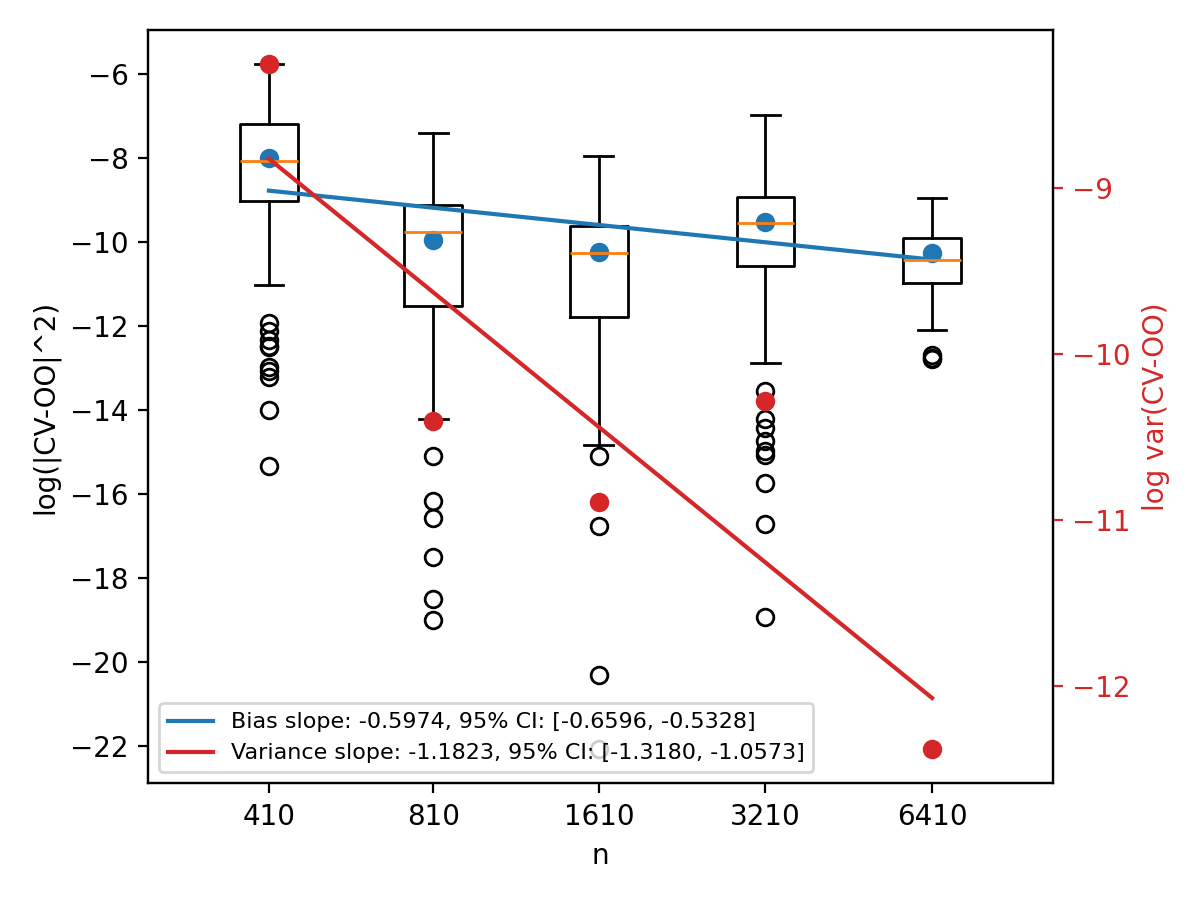}
\caption{As Figure~\ref{fig: nn rates sgd2}, for full-batch gradient descent.}
\label{fig: nn rates}
\end{figure}

\begin{table}[t]
\centering
\small
\setlength{\tabcolsep}{6pt}
\begin{tabular}{r|cc|cc}
\hline
 & \multicolumn{2}{c|}{training MSE} & \multicolumn{2}{c}{$\widehat{\OO}$}\\
$n$ & GD & SGD & GD & SGD\\
\hline
410  & 0.040 & 0.039 & 0.098 & 0.093\\
810  & 0.040 & 0.039 & 0.062 & 0.058\\
1610 & 0.040 & 0.037 & 0.065 & 0.055\\
3210 & 0.040 & 0.040 & 0.117 & 0.105\\
6410 & 0.040 & 0.039 & 0.073 & 0.060\\
\hline
\end{tabular}
\caption{Training MSE of the full-data fit and estimated risk $\widehat{\OO}$, averaged over the $100$ replicates at each $n$. The true network has $\var_{\bx} f(\bx;\boldsymbol\theta^*)=\tfrac12-\tfrac1{2\pi}$ at every $n$.}
\label{tab: nn risk}
\end{table}

Figure~\ref{fig: nn rates} shows the results for GD, and Table~\ref{tab: nn risk} reports the training error and the risk of the full-data fit for each $n$.

The two estimates of the bias agree: at every $n$ and for every fold rule, the average of $\tilde D_l$ and the average of $\hat\Delta_l$ are within two standard errors of each other, for example $0.0245$ and $0.0256$ for GD with $k=4$ at $n=410$. The estimate from $\tilde D_l$ is far more precise, with standard errors up to $30$ times smaller for the largest $k$.

\emph{Bias.} The bias is positive, so cross-validation overestimates the risk of the full-data fit, as expected when each foldwise fit is trained on only $n(1-1/k)$ observations. For GD, it is at least $2.6$ standard errors from zero for every fold rule and $n$, and the squared bias follows the rates suggested by the theory. For $k=4$, the slope is $-0.09$, close to $0$; the bias stays between $0.011$ and $0.025$ and does not vanish. For $k=\lceil n^{0.5}\rceil$ and $k=\lceil n^{0.75}\rceil$, the slopes are $-1.11$ and $-1.65$, and their intervals contain the targets $-0.98$ and $-1.49$. Only for $k=\lceil n^{0.25}\rceil$ is the slope, $-0.60$, steeper than the target $-0.43$. For SGD, the squared bias decreases faster than the theory suggests, already for $k=4$, with slope $-0.38$, and for $k=\lceil n^{0.25}\rceil$, with slope $-0.89$. A likely reason is that the amount of training changes with $n$: the full-data fit reaches the training-loss target after about $35$ epochs at $n=410$ but after fewer than $2$ epochs at $n=6410$, so the implicit regularization of SGD changes with the sample size. For $k=\lceil n^{0.5}\rceil$ and $k=\lceil n^{0.75}\rceil$, the SGD bias is within about two standard errors of zero at most values of $n$, and these slopes are not informative.

\emph{Share of the bias.} The squared bias is the main part of the error when $k$ is fixed, and a minor part when $k$ grows with $n$. For $k=4$, its share of the mean squared error rises from $0.64$ at $n=410$ to $0.93$ at $n=6410$ for GD, and from $0.60$ to $0.95$ for SGD. For $k=\lceil n^{0.5}\rceil$ it is at most $0.12$, and for $k=\lceil n^{0.75}\rceil$ below $0.01$.

\emph{Variance.} For GD, the variance decreases at close to the rate $n^{-1}$ when $k$ grows with $n$: the slopes are $-1.18$, $-1.04$ and $-0.97$, and the intervals for $k=\lceil n^{0.5}\rceil$ and $k=\lceil n^{0.75}\rceil$ contain $-1$. For $k=4$ the slope is flatter, $-0.76$. For SGD, the slopes are $-1.16$, $-1.05$ and $-0.87$ for the first three fold rules, with intervals that contain $-1$, and $-0.77$ for $k=\lceil n^{0.75}\rceil$, flatter than $-1$.

\emph{Training error and risk.} The stopping rule fixes the training error of the full-data fit at about $0.04$ at every $n$ (Table~\ref{tab: nn risk}). With the signal rescaled, the risk shows no trend in $n$: the slope of $\log\widehat{\OO}$ on $\log n$ over all replicates is $0.01$ $[-0.01,\,0.04]$ for GD and $-0.04$ $[-0.06,\,-0.01]$ for SGD, with standard errors of the mean of $\widehat{\OO}$ below $2\%$. The risk is not constant, however: it is about $1.6$ to $1.9$ times larger at $n=3210$ than at the neighboring values of $n$, and GD needs about $1100$ epochs there, against about $300$ at $n=810$ and $n=6410$. Rescaling fixes the size of the signal, but the true network of each $d$ can still be harder or easier to learn.

\subsection{Limitations}
The network experiment falls outside our theory, and we view it as evidence on whether the training-size mechanism extends beyond convex estimators rather than as a verification of the theorems. Several features of the setting have no counterpart in our analysis. The fitting rule is random. The foldwise fits and the full-data fit share their starting point, but because the objective is nonconvex they may still reach different solutions, and the variance of $\hat\Delta_l$ includes this algorithmic variability, which has no counterpart for the strongly convex estimators of Section~\ref{sec:prblm-state}. The implicit regularization of early stopping depends on the step size and, for SGD, on the batch size as well as on $c$, and stopping at a training-loss target changes the regularization with the training size. The risks entering $\tilde D$ are estimated on $10n$ test observations rather than computed exactly as in the logistic experiment. The true network is drawn once for each $d$; rescaling fixes the size of its signal, but other features of the draw, such as how the signal is spread over the hidden units, still differ between values of $n$. Each trend line rests on five values of $n$. We also consider a single width and a single aspect ratio, $\gamma=1/2$. Leave-one-out cross-validation is omitted because each replicate would require $n+1$ network fits.
\end{document}

%% file: custom_symbols.tex
\providecommand{\norm}[1]{\left\lVert#1\right\rVert}

\renewcommand{\hat}{\widehat}
\renewcommand{\bar}{\overline}

\newcommand{\bfm}[1]{\ensuremath{\mathbf{#1}}}

\def\ba{\bfm a}   \def\bA{\bfm A}   
\def\bb{\bfm b}   \def\bB{\bfm B}   
      \def\cC{{\cal  C}}
\def\bd{\bfm d}   \def\bD{\bfm D}   \def\cD{{\cal  D}}
\def\be{\bfm e}     \def\EE{\mathbb{E}} 
     
\def\bg{\bfm g}   \def\bG{\bfm G}   
   \def\bH{\bfm H}   
   \def\bI{\bfm I}  \def\II{\mathbb{I}}

   \def\bL{\bfm L}   
   \def\bM{\bfm M}

     \def\PP{\mathbb{P}} 
   \def\bQ{\bfm Q}   
     \def\RR{\mathbb{R}} 
   \def\bS{\bfm S}  \def\SS{\mathbb{S}} 
   \def\bT{\bfm T}   
\def\bu{\bfm u}   \def\bU{\bfm U}   
\def\bv{\bfm v}      \def\CV{{\cal  V}}
      
\def\bx{\bfm x}   \def\bX{\bfm X}   
\def\by{\bfm y}      
\def\bz{\bfm z}   \def\bZ{\bfm Z}   

\def\bzero{\bfm 0}

\def\beps{\mbox{\boldmath$\eps$}}
\def\polylog{{\rm PolyLog}}

\def\CV{{\rm CV}}

\def\OO{{\rm OO}}

\def\dphi{\dot{\phi}}
\def\ddphi{\ddot{\phi}}
\def \dl{\dot{\ell}}
\def \ddl{\ddot{\ell}}
\def \dddl{\dddot{\ell}}
\def \ddL{\ddot{\mathbf{L}}}

\def \ddr{\ddot{r}}

\newcommand{\bfsym}[1]{\ensuremath{\boldsymbol{#1}}}

\def\bbeta{\bfsym \beta}               
             
\def\bdelta{\bfsym {\delta}}           \def\bDelta {\bfsym {\Delta}}

\def\beps{\bfsym \varepsilon}          \def\bepsilon{\bfsym \varepsilon}
             \def\bSigma{\bfsym \Sigma}

\def\bxi{\bfsym {\xi}}

\def\hb{\hat{\bfsym \beta}}

\def\tbdelta{\tilde{\bdelta}}

\DeclareMathOperator{\argmin}{argmin}

\DeclareMathOperator{\cov}{\rm cov}

\DeclareMathOperator{\diag}{diag}

\DeclareMathOperator{\var}{\rm var}

\DeclareMathOperator{\tr}{tr}

\newcommand\numberthis{\addtocounter{equation}{1}\tag{\theequation}}

\newcommand{\tO}{\tilde{O}}

%% file: references.bib
@article{austern2020asymptotics,
  title={Asymptotics of cross-validation},
  author={Austern, Morgane and Zhou, Wenda},
  journal={arXiv preprint arXiv:2001.11111},
  year={2020}
}

@article{rad2018scalable,
  title={A scalable estimate of the out-of-sample prediction error via approximate leave-one-out cross-validation},
  pages={965--996},
  author={Rahnama Rad, Kamiar and Maleki, Arian},
  journal={Journal of the Royal Statistical Society Series B: Statistical Methodology},
  year={2020},
  volume={82},
  number={4}
}

@inproceedings{rad2020error,
  title={Error bounds in estimating the out-of-sample prediction error using leave-one-out cross validation in high-dimensions},
  author={Rahnama Rad, Kamiar and Zhou, Wenda and Maleki, Arian},
  booktitle={International Conference on Artificial Intelligence and Statistics},
  pages={4067--4077},
  year={2020},
  organization={PMLR}
}

@article{xu2021consistent,
  title={Consistent risk estimation in moderately high-dimensional linear regression},
  author={Xu, Ji and Maleki, Arian and Rahnama Rad, Kamiar  and Hsu, Daniel},
  journal={IEEE Transactions on Information Theory},
  volume={67},
  number={9},
  pages={5997--6030},
  year={2021},
  publisher={IEEE}
}

@book{boucheron2013concentration,
  title={Concentration inequalities: A nonasymptotic theory of independence},
  author={Boucheron, St{\'e}phane and Lugosi, G{\'a}bor and Massart, Pascal},
  year={2013},
  publisher={Oxford university press}
}

@book{vershynin2018high,
  title={High-dimensional probability: An introduction with applications in data science},
  author={Vershynin, Roman},
  volume={47},
  year={2018},
  publisher={Cambridge university press}
}

@article{stone1974,
  title = {Cross-Validatory Choice and Assessment of Statistical Predictions},
  author = {Stone, Mervyn},
  journal = {Journal of the Royal Statistical Society},
  volume = {36},
  number = {2},
  pages = {111-147},
  year = {1974}
}

@inproceedings{luo2023iterative,
  title={Iterative approximate cross-validation},
  author={Luo, Yuetian and Ren, Zhimei and Barber, Rina},
  booktitle={International Conference on Machine Learning},
  pages={23083--23102},
  year={2023},
  organization={PMLR}
}

@InProceedings{patil2022,
        title = 	 { Estimating {F}unctionals of the {O}ut-of-{S}ample {E}rror {D}istribution in {H}igh-{D}imensional {R}idge {R}egression },
        author =       {Patil, Pratik and Rinaldo, Alessandro and Tibshirani, Ryan},
        booktitle = 	 {Proceedings of The 25th International Conference on Artificial Intelligence and Statistics},
        pages = 	 {6087--6120},
        year = 	 {2022},
        volume = 	 {151},
        series = 	 {Proceedings of Machine Learning Research},
        publisher =    {PMLR}
}

@InProceedings{patil5failures,
  title={Failures and Successes of Cross-Validation for Early-Stopped Gradient Descent in High-Dimensional Least Squares},
  author={Patil, Pratik and Wu, Yuchen and Tibshirani, Ryan},
  booktitle = 	 {Proceedings of The 27th International Conference on Artificial Intelligence and Statistics},
  pages = 	 {2260--2268},
  year = 	 {2024},
  editor = 	 {Dasgupta, Sanjoy and Mandt, Stephan and Li, Yingzhen},
  volume = 	 {238},
  series = 	 {Proceedings of Machine Learning Research},
  month = 	 {02--04 May},
  publisher =    {PMLR}
}

@article{beirami2017optimal,
  title={On optimal generalizability in parametric learning},
  author={Beirami, Ahmad and Razaviyayn, Meisam and Shahrampour, Shahin and Tarokh, Vahid},
  journal={Advances in Neural Information Processing Systems},
  volume={30},
  year={2017}
}

@article{bellec2023out,
  title={Out-of-sample error estimation for M-estimators with convex penalty},
  author={Bellec, Pierre C},
  journal={Information and Inference: A Journal of the IMA},
  volume={12},
  number={4},
  pages={2782--2817},
  year={2023},
  publisher={Oxford University Press}
}

@inproceedings{patil2021uniform,
  title={Uniform consistency of cross-validation estimators for high-dimensional ridge regression},
  author={Patil, Pratik and Wei, Yuting and Rinaldo, Alessandro and Tibshirani, Ryan},
  booktitle={International Conference on Artificial Intelligence and Statistics},
  pages={3178--3186},
  year={2021},
  organization={PMLR}
}

@article{bayle2020cross,
  title={Cross-validation confidence intervals for test error},
  author={Bayle, Pierre and Bayle, Alexandre and Janson, Lucas and Mackey, Lester},
  journal={Advances in Neural Information Processing Systems},
  volume={33},
  pages={16339--16350},
  year={2020}
}

@inproceedings{stephenson2020approximate,
  title={Approximate cross-validation in high dimensions with guarantees},
  author={Stephenson, William and Broderick, Tamara},
  booktitle={International Conference on Artificial Intelligence and Statistics},
  pages={2424--2434},
  year={2020},
  organization={PMLR}
}

@article{auddy2024alo,
author = {Auddy, Arnab and Zou, Haolin and Rad, Kamiar Rahnama and Maleki, Arian},
title = {Approximate Leave-One-Out Cross Validation for Regression With L1 Regularizers},
year = {2024},
issue_date = {Nov. 2024},
publisher = {IEEE Press},
volume = {70},
number = {11},
issn = {0018-9448},
journal = {IEEE Trans. Inf. Theor.},
month = nov,
pages = {8040–8071},
numpages = {32}
}

@article{dobriban2018high,
  title={High-dimensional asymptotics of prediction: Ridge regression and classification},
  author={Dobriban, Edgar and Wager, Stefan},
  journal={The Annals of Statistics},
  volume={46},
  number={1},
  pages={247--279},
  year={2018},
  publisher={JSTOR}
}

@article{burman88,
 author = {Prabir Burman},
 journal = {Biometrika},
 number = {3},
 pages = {503--514},
 publisher = {[Oxford University Press, Biometrika Trust]},
 title = {A Comparative Study of Ordinary Cross-Validation, v-Fold Cross-Validation and the Repeated Learning-Testing Methods},
 volume = {76},
 year = {1989}
}

@inproceedings{zou2025consistency,
    title={Consistency of Leave-one-out Cross Validation for Penalized Regression in High Dimensions},
    author={Haolin Zou and Arian Maleki and Arnab Auddy and Kamiar Rahnama Rad},
    booktitle={The 28th International Conference on Artificial Intelligence and Statistics},
    year={2025}
}

@article{shao93linear,
    ISSN = {01621459, 1537274X},
    URL = {http://www.jstor.org/stable/2290328},
    author = {Jun Shao},
    journal = {Journal of the American Statistical Association},
    number = {422},
    pages = {486--494},
    publisher = {[American Statistical Association, Taylor & Francis, Ltd.]},
    title = {Linear Model Selection by Cross-Validation},
    urldate = {2025-05-13},
    volume = {88},
    year = {1993}
}

@article{arlot10survey_CV,
    author = {Sylvain Arlot and Alain Celisse},
    title = {{A survey of cross-validation procedures for model selection}},
    volume = {4},
    journal = {Statistics Surveys},
    number = {none},
    publisher = {Amer. Statist. Assoc., the Bernoulli Soc., the Inst. Math. Statist., and the Statist. Soc. Canada},
    pages = {40 -- 79},
    year = {2010}
}

@article{nobel2024randalo,
  title={RandALO: Out-of-sample risk estimation in no time flat},
  author={Nobel, Parth T and LeJeune, Daniel and Cand{\`e}s, Emmanuel J},
  journal={arXiv preprint arXiv:2409.09781},
  year={2024}
}

@book{wainwright19HDS, 
place={Cambridge}, 
series={Cambridge Series in Statistical and Probabilistic Mathematics}, 
title={High-Dimensional Statistics: A Non-Asymptotic Viewpoint}, 
publisher={Cambridge University Press}, 
author={Wainwright, Martin J.}, 
year={2019}, 
collection={Cambridge Series in Statistical and Probabilistic Mathematics}
}

@article{nadeau2003mljinference,
  title     = {{Inference for the Generalization Error}},
  author    = {Nadeau, Claude and Bengio, Yoshua},
  journal   = {Machine Learning},
  year      = {2003},
  pages     = {239-281},
  volume    = {52}
}

@article{bengio2003no,
author = {Bengio, Yoshua and Grandvalet, Yves},
year = {2003},
month = {11},
pages = {},
title = {No Unbiased Estimator of the Variance of K-Fold Cross-Validation},
volume = {5},
journal = {CIRANO, CIRANO Working Papers}
}

@InProceedings{aghbalou23bias,
  title = 	 {On the bias of K-fold cross validation with stable learners},
  author =       {Aghbalou, Anass and Sabourin, Anne and Portier, Fran\c{c}ois},
  booktitle = 	 {Proceedings of The 26th International Conference on Artificial Intelligence and Statistics},
  pages = 	 {3775--3794},
  year = 	 {2023},
  editor = 	 {Ruiz, Francisco and Dy, Jennifer and van de Meent, Jan-Willem},
  volume = 	 {206},
  series = 	 {Proceedings of Machine Learning Research},
  month = 	 {25--27 Apr},
  publisher =    {PMLR}
}

@ARTICLE{dai2023quant,
       author = {{Dai}, Guozheng and {Su}, Zhonggen and {Wang}, Hanchao},
        title = "{Quantitative estimates of the spectral norm of random matrices with independent columns}",
      journal = {arXiv e-prints},
         year = 2023,
        month = jul,
        pages = {arXiv:2307.03069}
}

@article{adamczak2024norms,
  title={Norms of structured random matrices},
  author={Adamczak, Rados{\l}aw and Prochno, Joscha and Strzelecka, Marta and Strzelecki, Micha{\l}},
  journal={Mathematische Annalen},
  volume={388},
  number={4},
  pages={3463--3527},
  year={2024},
  publisher={Springer}
}

@article{Marcenko_1967,
    year = {1967},
    month = {apr},
    publisher = {},
    volume = {1},
    number = {4},
    pages = {457},
    author = {V A Marčenko and L A Pastur},
    title = {DISTRIBUTION OF EIGENVALUES FOR SOME SETS OF RANDOM MATRICES},
    journal = {Mathematics of the USSR-Sbornik}
}

@article{bates2024cross,
  title={Cross-validation: what does it estimate and how well does it do it?},
  author={Bates, Stephen and Hastie, Trevor and Tibshirani, Robert},
  journal={Journal of the American Statistical Association},
  volume={119},
  number={546},
  pages={1434--1445},
  year={2024},
  publisher={Taylor \& Francis}
}
